\documentclass[11pt]{amsart}
\usepackage{hyperref}
\usepackage{xcolor}
\definecolor{mylinkcolor}{rgb}{0.5,0.0,0.0}
\definecolor{myurlcolor}{rgb}{0.0,0.0,0.75}
\hypersetup{colorlinks=true,urlcolor=myurlcolor,citecolor=myurlcolor,linkcolor=mylinkcolor,linktoc=page,breaklinks=true}
\usepackage{fullpage}
\usepackage{amsmath,amssymb,mathtools,bbm}
\usepackage{booktabs,array}
\usepackage{enumerate}
\usepackage{nicefrac}
\usepackage{verbatim}
\usepackage[T1]{fontenc}
\usepackage{mathscinet}
\usepackage{longtable}
\usepackage{graphicx}
\usepackage{tikz}

\newtheorem{theorem}{Theorem}
\newtheorem{lemma}[theorem]{Lemma}
\newtheorem{proposition}[theorem]{Proposition}
\newtheorem{corollary}[theorem]{Corollary}
\theoremstyle{definition}
\newtheorem*{remark}{Remark}
\newtheorem*{remarks}{Remarks}
\newtheorem{definition}[theorem]{Definition}
\numberwithin{theorem}{section}
\numberwithin{equation}{section}
\numberwithin{figure}{section}
\numberwithin{table}{section}
\makeatletter
\let\c@table\c@figure
\let\ftype@table\ftype@figure
\makeatother

\newcommand{\A}{\mathbb{A}}
\newcommand{\C}{\mathbb{C}}
\newcommand{\R}{\mathbb{R}}
\newcommand{\Q}{\mathbb{Q}}
\newcommand{\Z}{\mathbb{Z}}
\newcommand{\F}{\mathbb{F}}
\newcommand{\N}{\mathbb{N}}
\newcommand{\ab}{\mathrm{ab}}
\newcommand{\tor}{\mathrm{tor}}
\newcommand{\calS}{\mathcal{S}}
\newcommand{\calR}{\mathcal{R}}
\DeclareMathOperator{\sech}{sech}
\DeclareMathOperator{\GL}{GL}

\DeclareMathOperator{\ssp}{sp}
\DeclareMathOperator{\Aut}{Aut}
\DeclareMathOperator{\Gal}{Gal}
\DeclareMathOperator{\Frob}{Frob}
\DeclareMathOperator{\Sw}{Sw}
\DeclareMathOperator{\Res}{Res}
\DeclareMathOperator{\Ind}{Ind}
\DeclareMathOperator{\Stab}{Stab}
\DeclareMathOperator{\sgn}{sgn}
\DeclareMathOperator{\Jac}{Jac}
\DeclareMathOperator{\Li}{Li}
\DeclareMathOperator{\Nm}{Nm}
\DeclareMathOperator{\disc}{disc}
\DeclareMathOperator{\End}{End}
\DeclareMathOperator{\Hom}{Hom}
\DeclareMathOperator{\rank}{rank}

\newcommand{\arxiv}[1]{arXiv:\,\href{https://arxiv.org/abs/#1}{#1}}

\begin{document}
\title{$L$-functions from nothing}
\author{Andrew R. Booker}
\address{School of Mathematics, University of Bristol, Woodland Road, Bristol, BS8 1UG, UK}
\email{andrew.booker@bristol.ac.uk}
\author{Andrew V. Sutherland}
\address{Department of Mathematics, Massachusetts Institute of Technology, 77 Massachusetts Avenue, Cambridge, MA 02139, USA}
\email{drew@math.mit.edu}
\date{}
\begin{abstract}
We make several improvements to the method of Farmer, Koutsoliotas,
and Lemurell \cite{FKL} for enumerating $L$-functions associated to
abelian surfaces over $\Q$ of small conductor. Subject to standard
conjectures, we provide a complete enumeration for all conductors
$N\le1500$, and partial results for some $N$ as large as $3125$.
\end{abstract}
\maketitle

\section{Introduction}\label{sec:intro}
In \cite{FKL}, Farmer, Koutsoliotas, and Lemurell introduced a novel
method of enumerating Hasse--Weil $L$-functions associated to abelian
surfaces over $\Q$ of small conductor, based on their (conjectured)
analytic properties. We make several improvements to this method
that allow us to reach a much wider range of conductors, obtaining the
following main results.

\begin{theorem}\label{thm:main}
Assuming modularity of abelian surfaces and the Generalized Riemann
Hypothesis (GRH) for $\GL(4)\times\GL(4)$ Rankin--Selberg $L$-functions,
there are exactly $1059$ isogeny classes of abelian surfaces over $\Q$
of conductor $\le1500$, of which
\begin{enumerate}
\item[\rm (i)] $818$ arise from products of elliptic curves over $\Q$;
\item[\rm (ii)] $28$ arise from weight $2$ newforms with quadratic coefficients;
\item[\rm (iii)] $7$ arise from the Weil restriction of an elliptic curve over a
quadratic field that is not a $\Q$-curve;
\item[\rm (iv)] $206$ arise from generic abelian surfaces, of which exactly $193$
include a Jacobian.
\end{enumerate}
\end{theorem}

\noindent
Here a surface $A$ is \emph{generic} if
$\End(A_{\overline{\Q}})=\Z$.
A complete tabulation of the $241$ isogeny classes of conductor $\le1500$
that do not arise from products of elliptic curves is given in
Section~\ref{sec:tabulation}.

\begin{theorem}\label{thm:aux}\
\begin{enumerate}
\item[\rm (i)]
There are exactly three isogeny classes of modular abelian surfaces
over $\Q$ of conductor dividing $2^{11}$, represented by
$\href{https://www.lmfdb.org/EllipticCurve/Q/32a1/}{X_0(32)}\times\href{https://www.lmfdb.org/EllipticCurve/Q/32a1/}{X_0(32)}$, $\href{https://www.lmfdb.org/EllipticCurve/Q/32a1/}{X_0(32)}\times\href{https://www.lmfdb.org/EllipticCurve/Q/64a1/}{\mathtt{64a1}}$,
and $\href{https://www.lmfdb.org/ModularForm/GL2/Q/holomorphic/16/2/e/a/}{\mathtt{16.2.e.a}}$.

\item[\rm (ii)]
There is exactly one isogeny class of modular abelian surfaces over $\Q$ of conductor dividing $3^6$, represented by $\href{https://www.lmfdb.org/EllipticCurve/Q/27a1/}{X_0(27)}\times\href{https://www.lmfdb.org/EllipticCurve/Q/27a1/}{X_0(27)}$. Assuming GRH, there is exactly one isogeny class of modular abelian surfaces over $\Q$ of conductor $3^7$, represented by the Jacobian of the genus $2$ curve $y^2+(x^3+1)y=-1\;(\href{https://www.lmfdb.org/Genus2Curve/Q/2187/a/6561/1}{\mathtt{2187.a.6561.1}})$.

\item[\rm (iii)]
There is exactly one isogeny class of modular abelian surfaces over
$\Q$ of conductor dividing $5^5$, represented by the Jacobian of
the genus $2$ curve $y^2+y=x^5\;(\href{https://www.lmfdb.org/Genus2Curve/Q/3125/a/3125/1}{\mathtt{3125.a.3125.1}})$.

\item[\rm (iv)]
There are exactly two isogeny classes of modular abelian surfaces
over $\Q$ with good reduction outside of $\{7\}$,
represented by $\href{https://www.lmfdb.org/EllipticCurve/Q/49a1/}{X_0(49)}\times\href{https://www.lmfdb.org/EllipticCurve/Q/49a1/}{X_0(49)}$ and
$\href{https://www.lmfdb.org/ModularForm/GL2/Q/holomorphic/49/2/c/a/}{\mathtt{49.2.c.a}}$.
\end{enumerate}
\end{theorem}

\begin{remarks}\
\begin{enumerate}
\item By Faltings' resolution of the Shafarevich conjecture, there are
finitely many isomorphism classes of abelian surfaces over $\Q$ of a
given conductor. However, in contrast to the case of elliptic curves,
where we have the Eichler--Shimura map, no efficient enumeration method
is known, and this problem appears to be very difficult in practice. To
our knowledge (from private communication with David Yuen, see \cite{PSY}
for published results), previous tabulations of abelian surfaces are
only complete up to conductor $251$, even conditionally.\footnote{There
are $13$ isogeny classes of conductor $\le251$, of which only one
is generic. For comparison, the Antwerp IV tables \cite{AntwerpIV}
from 1972 classified all $281$ isogeny classes of elliptic curves of
conductor $\le200$.} (To be clear, we point this out not to criticize
the results obtained by tabulating Siegel modular forms, but rather to
highlight how difficult they are to work with!)

\item Although Theorem~\ref{thm:main} assumes modularity (see
Definition~\ref{def:modular}), it also provides evidence for it, since
none of the known abelian surfaces of conductor $\le1500$ were found not
to be modular. Conversely, our computations revealed several gaps in
earlier tabulations of abelian surfaces of small conductor. We filled
these with a targeted search through Jacobians and Prym varieties,
as described in \S\ref{sec:search}.

Modularity is known for many abelian surfaces over $\Q$ thanks
to recent work of Boxer--Calegari--Gee--Pilloni \cite{BCGP},
Caraiani--Newton \cite{Caraiani-Newton}, and Freitas--Le~Hung--Siksek
\cite{Freitas-LeHung-Siksek}. This includes all of the nongeneric
isogeny classes in Theorem~\ref{thm:main} (lines (i)--(iii)), and at
least $32$ of the $206$ generic classes.

It was noted in \cite[\S10.3]{BCGP} (see also
\cite{Calegari,Brumer-Kramer-corrigendum})
that the modularity conjecture for abelian surfaces is not a bijective
correspondence, i.e.\ not every degree $4$ $L$-function with integral
coefficients and a functional equation of the shape satisfied by abelian
surface $L$-functions arises from an abelian surface. The counterexamples
come from abelian fourfolds with quaternionic multiplication, and it
transpires in this case that $L^2$ is a Hasse--Weil $L$-function but $L$
itself is not. Theorem~\ref{thm:main} shows that this phenomenon does
not occur among conductors $\le1500$.

\item We used the Rankin--Selberg method to prove completeness of
our tabulation. In practice this may require assuming modularity of a
particular abelian surface and GRH for Rankin--Selberg $L$-functions,
though many cases are unconditional. In particular, all nongeneric
isogeny classes of modular abelian surfaces of conductor $\le1500$
are accounted for by lines (i)--(iii) of Theorem~\ref{thm:main},
and are distinguished among all isogeny classes of modular abelian
surfaces in the same conductor range by their Dirichlet coefficients
$(a_1,\ldots,a_{13})$.

Our unconditional results are not as comprehensive for generic modular
abelian surfaces, but we show that for those of conductor $\le1500$,
there are at most $206$ possibilities for the Dirichlet coefficients
$(a_1,\ldots,a_{1000})$, and in each case we find a surface with matching
data from line (iv).\footnote{We lack complete algorithms to determine
the local invariants at bad primes in some cases (at $2$ for Jacobians,
and at primes dividing the discriminant of a genus $3$ curve for Prym
varieties), so we occasionally need to assume the Hasse--Weil conjecture
for the given surface to determine its conductor and coefficients
$(a_1,\ldots,a_{1000})$.}

\item Theorem~\ref{thm:aux}(iv) follows from a result of
Verhoek \cite[Theorem~1.3]{Verhoek} assuming GRH for Dedekind zeta-functions.
Verhoek's result does not require modularity, and it
is likely that the GRH assumption could be removed for abelian surfaces.
We thank Pip Goodman for bringing this to our attention.

\item Theorem~\ref{thm:aux}(i) complements work of Visser \cite[Ch.~6]{Visser}
enumerating genus $2$ curves whose Jacobians have good reduction outside
of $\{2\}$. It implies that Visser's list is complete up to conductor
$2^{11}$.

\item The genus $2$ curve appearing in Theorem~\ref{thm:aux}(iii) is of the type
considered by Weil in \cite{Weil}, and was one of the first examples for which
the Hasse--Weil conjecture was established.
\end{enumerate}
\end{remarks}

\subsection*{Acknowledgements}
We benefited from conversations with many people, including Jennifer Balakrishnan, Matthew Bisatt, Raymond van Bommel, Frank Calegari, Aly Deines, Tim Dokchitser, Noam Elkies, Pip Goodman, C\'eline Maistret, Ross Paterson, Manami Roy, Abhishek Saha, Jane Shi, Jeroen Sijsling, John Voight, and David Yuen.
This project began in October 2022, and by September 2025 we had found abelian surfaces matching all but two of the $L$-function prefixes. The remaining two, of conductors $969$ and $1274$, were found with the help of the AI systems Claude Fable 5 (Anthropic) and GPT 6 Astra (OpenAI), which we also used to optimize some of our code. We used Claude Fable 5.2 and GPT 6.2 Astra to assist with editing and proofreading the final version of this manuscript.
We thank Google for generously providing the Google Cloud Platform computing resources used for our main computations.

\subsection{Summary of the FKL method}
We begin by recalling the method from \cite{FKL}.
Let $L(A,s)=\sum_{n=1}^\infty a_nn^{-s}$ be the Hasse--Weil $L$-function
associated to an abelian variety $A/\Q$ of dimension $g$. Here and
throughout the paper we use the arithmetic normalization, meaning
the coefficients $a_n$ are integers, and the conjectured functional
equation relates $L(A,s)$ and $L(A,2-s)$. Precisely, defining
$\Lambda(A,s)=\Gamma_\C(s)^gL(A,s)$, where $\Gamma_\C(s)\coloneqq2(2\pi)^{-s}\Gamma(s)$,
the Hasse--Weil conjecture asserts that $\Lambda(A,s)$ continues to an entire
function of finite order and satisfies
\begin{equation}\label{hasse-weil}
\Lambda(A,s)=\epsilon N^{1-s}\Lambda(A,2-s),
\end{equation}
where $N\in\N$ is the conductor of $A$ and $\epsilon\in\{\pm1\}$ is its
root number. Recall also that $L(A,s)$ has an Euler product factorization of the
form
\[
L(A,s)=\prod_p\frac1{L_p(A,p^{-s})},
\]
where $L_p(A,T)\in\Z[T]$ is a polynomial of degree $\le2g$, with
equality if and only if $p\nmid N$; we call $L_p(A,T)$ the
\emph{$L$-polynomial of $A$ at $p$}.

Assuming the Hasse--Weil conjecture, for a given $s_0\in\C$ and entire
test function $h(s)$ with at most polynomial growth in vertical strips,
we can apply the Cauchy integral formula to obtain
\[
\Lambda(A,s_0)h(s_0)=\frac1{2\pi i}\int_{\downarrow\uparrow}
\frac{N^{\frac12(s-s_0)}\Lambda(A,s)h(s)}{s-s_0}\,ds,
\]
where $\downarrow\uparrow$ denotes a contour consisting of two vertical lines that
enclose both $s_0$ and the critical strip
$\{s\in\C:\Re(s)\in[\frac12,\frac32]\}$.
Applying the functional equation and expanding $L(A,s)$ as a Dirichlet
series, we obtain
\[
\Lambda(A,s_0)h(s_0)=\sum_{n=1}^\infty\frac{a_n}{n^{s_0}} G_1\!\left(\frac{n}{\sqrt{N}};h\right)
+\epsilon N^{1-s_0}\sum_{n=1}^\infty\frac{a_n}{n^{2-s_0}} G_2\!\left(\frac{n}{\sqrt{N}};h\right),
\]
where
\begin{align*}
G_1(y;h)&=\frac1{2\pi i}\int_\uparrow\frac{\Gamma_\C(s+s_0)^gh(s+s_0)}{s} y^{-s}\,ds,\\
G_2(y;h)&=\frac1{2\pi i}\int_\uparrow\frac{\Gamma_\C(s+2-s_0)^gh(s_0-s)}{s} y^{-s}\,ds.
\end{align*}
This is called an \emph{approximate functional equation}.

In the FKL method, the authors fix a choice of $s_0$ and compare the
approximate functional equations for two different test functions,
$h_1$ and $h_2$, to obtain a linear relation for $(a_n)$:
\begin{align*}
&\frac1{h_1(s_0)}\sum_{n=1}^\infty a_n\left(\frac1{n^{s_0}}
G_1\!\left(\frac{n}{\sqrt{N}};h_1\right)
+\frac{\epsilon N^{1-s_0}}{n^{2-s_0}}
G_2\!\left(\frac{n}{\sqrt{N}};h_1\right)\right)\\
&=\frac1{h_2(s_0)}\sum_{n=1}^\infty a_n\left(\frac1{n^{s_0}}
G_1\!\left(\frac{n}{\sqrt{N}};h_2\right)
+\frac{\epsilon N^{1-s_0}}{n^{2-s_0}}
G_2\!\left(\frac{n}{\sqrt{N}};h_2\right)\right).
\end{align*}
Next they isolate $a_2$ in this relation and apply Weil's bound
$|a_n|\le d_{2g}(n)\sqrt{n}$ for all $n>2$ to derive upper and lower
bounds on $a_2$.  They take the intersection of such bounding intervals
for several linear relations and hope that it is the empty set, which
proves that no $L$-function with the given conductor and root number
can exist.

When the intersection is not empty, they branch over all possible
values of $a_2$, making use of the fact that $a_2$ must be an integer,
so there are finitely many cases to consider.  For each case they also
use multiplicativity to replace $a_{2n}$ by $a_2a_n$ for each odd $n$,
reducing the number of variables in the system. Then they recursively
apply this procedure to try to constrain $a_3$, etc., pruning any branches
of the tree with an empty interval.

For $g=2$ and small $N$ they found empirically that many branches
get pruned, and the algorithm either rules out the existence of an
$L$-function, determines a unique choice for $a_1,\ldots,a_{100}$,
or sometimes multiple choices, at exactly the conductors where more
than one $L$-function was expected. However, the method seemed to hit a
barrier around $N\approx500$, beyond which branches were rarely pruned
and the number of cases exploded.

\subsection{Modifications}
To understand why the original method struggles with large conductor and
how to modify it to alleviate the problem, we highlight a few areas for
improvement:
\begin{enumerate}
\item {\bf The approximate functional equation is a red herring.}
The classical approximate functional equation includes a pole
at $s_0$ specifically for the purpose of getting an expression for
$\Lambda(A,s_0)$. However, dividing by $h(s_0)$ and comparing the relations
for two different choices of $h$ effectively cancels the pole.
We might as well take this as the starting point and consider
simpler relations of the form
\begin{equation}\label{afe}
\frac1{2\pi i}\int_{\downarrow\uparrow}
N^{\frac12(s-1)}\Lambda(A,s)h(s)\,ds=0.
\end{equation}
This has practical benefits as well: with a pole, the inverse Mellin transforms
$G_1$ and $G_2$ are more complicated to compute and less likely
to yield known special functions. By contrast, the analogues of
$G_1$ and $G_2$ for \eqref{afe}
with $h=1$ and $g=2$ are essentially the classical Bessel function $K_0$.

\item {\bf It is not clear which test functions to choose.}
There are uncountably many choices for $h(s)$, leading to uncountably
many relations, but that is misleading; making a tiny change in the
parameters produces a relation that looks very close to the original
one. To truly understand how constraining our equations are, we need to
account for numerical stability. Moreover, the authors of \cite{FKL}
chose test functions in an \emph{ad hoc} fashion, but the set of all
test functions has a vector space structure that we should exploit. (The
idea of taking linear combinations was suggested in \cite[\S7]{FKL}
but apparently not pursued.)

We address both of these issues by choosing a natural basis and
reframing it as a linear programming problem:
after truncating the infinite series and bounding the truncation error,
our constraints are all of the form
$\left|\sum_{n=1}^M c_i(n)a_n\right|\le b_i$,
plus Weil's bound on individual $a_n$.
For a given prime power $q$, we can use off-the-shelf linear programming
solvers to work out optimal upper and lower bounds for $a_q$ given all
of these constraints.

There is also a formulation as a lattice-point enumeration, which
lends itself to a different approach via the LLL algorithm \cite{LLL}.
These approaches turn out to complement each other well, and we describe
them both in \S\ref{sec:LPandLLL}.

\item {\bf Rigorous numerical computation is important.}
The authors of \cite{FKL} made no claims of
numerical rigor in their calculations. This becomes increasingly
problematic when we try to go further, since our systems of equations
become more and more ill conditioned. We correct this by proving rigorous
truncation bounds (see \S\ref{sec:bounds}) and using interval arithmetic with
\texttt{Arb} \cite{Arb} and \texttt{MPFI} \cite{MPFI}.

\item {\bf There are more functional equations available.}
The authors of \cite{FKL} used only the functional equation
\eqref{hasse-weil} for $L(A,s)$.
We (conjecturally) obtain many more functional equations by twisting,
e.g.\ $L(A\times\chi,s)$ for Dirichlet characters $\chi$.
For this reason, we take \emph{modularity} as our base assumption rather
than the Hasse--Weil conjecture.

In \S\ref{sec:twisting} we present a heuristic argument predicting
that for $g=2$ the algorithm will eventually become numerically stable
with character twists, but not without, and moreover that $g=2$ with
twists should be about as hard as $g=1$ without twists. In the latter
setting there is a very recent result of Dimitrov \cite{Dimitrov}
that characterizes the solutions: all $L$-functions with integral
coefficients satisfying Hasse's bound and the expected functional
equation of an elliptic curve $L$-function are in fact elliptic curve
$L$-functions. Hence it is reasonable to expect the algorithm to
eventually succeed in characterizing the solutions for $g=2$ as well,
provided we include relations from twisted functional equations.

\item {\bf We can make better use of local information at ramified
primes.}
Our interpretation of ``$L$-functions from nothing'' is that we
cannot use any \emph{global} information about abelian varieties\footnote{An
example is the classification of all possible mod $2$ representations
for a particular conductor, which would determine the parity of $a_n$
for all $n$ coprime to $2N$. This is an interesting thing to try (see
\S\ref{sec:future}), but it would no longer qualify as ``from nothing''.},
but we are allowed to impose arbitrary \emph{local} constraints describing
what kind of $L$-functions we are looking for.
The Euler factors of an abelian variety $L$-function
are more tightly constrained at ramified primes,
and making use of that helps to prune the tree;
see \S\ref{sec:modular}, and in particular, Proposition~\ref{prop:swan}.
\end{enumerate}

\subsection{Equations vs.~unknowns}\label{sec:eqvvar}
Consider the case $g=1$ with the single functional equation
\eqref{hasse-weil}. In a sense that is only one relation, but we can take
``twists'' of it in the $t$ aspect, i.e.\ shifts $L(A,s+it)$.

As we move up the critical line $\{1+it:t\in\R\}$, each interval of width
$2\pi$ contains about $\log{N}$ zeros. The random matrix theory philosophy
posits that each zero packet corresponds to a distinct random matrix,
so we should expect $\sim\frac{T}{2\pi}$ different relations for $t\in[0,T]$.
However, this comes at a cost, since for large $t$ it increases
the analytic conductor to roughly $N(\frac{t}{2\pi})^2$.

Considering the $\sim\frac{T}{2\pi}$ twists up to height $T$ and taking
the shortest possible relation (of length about the square root of the
analytic conductor) for each one, we get about $\frac{T\sqrt{N}}{2\pi}$
unknowns and $\frac{T}{2\pi}$ equations, so the system is underdetermined
by a constant factor $\sim\sqrt{N}$.  This explains why it gets harder
as $N$ grows, since the system becomes more and more underdetermined.

However, this analysis assumed that we treat \emph{all} $a_n$ as
unknowns. If we make use of the Euler product then we only need to
know $a_p$ for primes $p$, meaning that the number of unknowns reduces by
a log factor, thanks to the prime number theorem. As a result, the system
will become overdetermined for large enough $T$, so we can expect it
to be numerically stable (solving by least squares, say). This has the
disadvantage of being nonlinear, but the authors of \cite{FKL} showed
how to deal with that effectively with their recursive procedure.

\subsection{Test functions}
The above analysis was based on a crude heuristic,
but we can arrive at the same
conclusion in another way by considering the test functions $h(s)$ in
\eqref{afe}. Although we can insert any test function, there are some obvious
countable bases for them, e.g.\ by expanding $h(s)$ in a Taylor series
around the central point $s=1$.

Defining $\Lambda_k(A,s) = (s-1)^k\Lambda(A,s)$ for $k\ge0$,
we have
\[
\Lambda_k(A,s) = (-1)^k\epsilon N^{1-s}\Lambda_k(A,2-s),
\]
which in turn implies the linear relation
\[
\sum_{n=1}^\infty\frac{a_n}{n}F_k\!\left(\frac{n}{\sqrt{N}}\right) = 0
\quad\text{whenever }
(-1)^k\epsilon = -1,
\]
where $F_k(x) = \frac1{2\pi i}\int_{\Re(s)=1}(s-1)^k\Gamma_\C(s)^g x^{1-s}\,ds$.
In fact this statement for all $k\ge0$ of the correct parity is equivalent
to the functional equation, so in a sense this generates
\emph{every} linear relation.

This is not the best basis, however, because $F_k$ and $F_{k+2}$ turn
out to be nearly linearly dependent for large $k$.
We can get a better basis by
orthogonalizing with respect to the natural inner product
$\langle u,v\rangle = \int_0^\infty u(x)v(x)\frac{dx}{x}$.
Letting $(f_k)$ denote the result of the Gram--Schmidt process
applied to $(F_k)$,
for $g=1$ we get a classical family of orthogonal polynomials,
the generalized Laguerre polynomials:
$f_k(x)=(-1)^k\frac{4\pi x}{\sqrt{k+1}}L_k^{(1)}(4\pi x)e^{-2\pi x}$.
For $g=2$ it is more complicated, but in Proposition~\ref{prop:testfunctions}
we work out the orthogonalization explicitly in terms of Bessel functions:
\[
f_k(x)=(-1)^k\sqrt{\frac{4(2k+3)}{(k+1)(k+2)}}\sum_{\nu=0}^k\frac{(k+\nu+2)!}{(\nu+1)!^2(k-\nu)!}
\frac{(-2\pi\sqrt{x})^{\nu+2}}{\nu!}K_\nu\bigl(4\pi\sqrt{x}\bigr).
\]

\begin{figure}
\includegraphics[width=\textwidth]{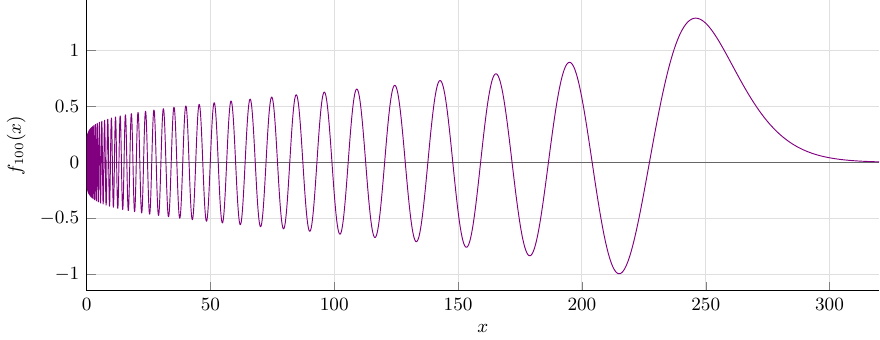}
\caption{$f_{100}(x)$ for $g=2$}\label{fig:f100}
\end{figure}

It turns out that the mass of $f_k(x)$ is concentrated mostly up to
$(\frac{k}{\pi g})^g$, as illustrated in Figure~\ref{fig:f100}
for $g=2$. Thus the $k$th relation
has length about $\sqrt{N}(\frac{k}{\pi g})^g$.
For $g=1$ this means that the equations vs.~unknowns analysis
for $f_k$ agrees with the heuristic from random matrix theory,
up to a constant factor.

\subsection{Twisting}\label{sec:twisting}
As observed above, using the $k$th test function $f_k$ effectively
increases the analytic conductor by a factor of $(\frac{k}{\pi g})^{2g}$.
For $g=2$ this means that we obtain only $O(\sqrt{M}/N^{1/4})$ equations
for $M$ unknowns. Thus we can expect the FKL system to become more
unstable when $N$ is large, and increasing $M$ only makes things worse.
It does not follow that the FKL method cannot succeed without
twists (in fact our numerical results in \S\ref{sec:results} suggest
otherwise), but the instability makes it increasingly difficult. This may
explain why the authors of \cite{FKL} hit a barrier around $N\approx500$.

However, by including character twists in the mix we can recover the
same expected performance as $g=1$ without twists. Let $\varpi(q)$
be the number of primitive Dirichlet characters of conductor $q$. Then
there are $\varpi(q)$ twists for each $q$, and these have conductor
$Nq^4$ when $(N,q)=1$.  Combining with the archimedean aspect, each
conjugate pair of characters leads to one linear relation of length
about $\sqrt{N}(\frac{qk}{2\pi})^2$.

Using all $q\le Q\coloneqq2\pi\sqrt{M}N^{-1/4}$ and $a_n$ for $n\le M$,
the number of equations we can generate is approximately
\[
\sum_{q\le Q}\frac12\varpi(q)\frac{Q}{q}
\sim \frac{Q^2}{2\zeta(2)^2} = \frac{72}{\pi^2}\frac{M}{\sqrt{N}}.
\]
Thus we see that the system is again underdetermined by a constant
factor proportional to $\sqrt{N}$.

This analysis assumed that $q$ is coprime to $N$, and is therefore only
accurate when $N$ is prime. However, as we show in \S\ref{sec:modular},
in particular Proposition~\ref{prop:twistedFE}, the conductor of
$L(A\times\chi,s)$ increases by less than $q^4$ when $(q,N)>1$.
This significantly improves the handling of composite $N$, so it turns
out that prime conductors are the most difficult.

Since the system of equations in our algorithm is overdetermined only by
a log factor, we expect its running time to be exponential, and this is
borne out by the timings in \S\ref{sec:runningtime}. Using higher-rank
twists, e.g.\ by all classical modular forms of small analytic conductor,
it would be possible to write down an overdetermined system of polynomial
size in $N$. However, such a system would be so large that it would be
useless in practice. Thus, this is an example where an exponential-time
algorithm is likely to be faster than its polynomial-time counterpart
in all cases that we can hope to compute in practice.

\subsection{Proving completeness}
Running the FKL algorithm can only constrain the possible prefixes
$a_1,\ldots,a_M$ of a given finite length. It does not prove that
a putative prefix extends indefinitely or that the extension remains
unique, but by assuming modularity (or verifying it in specific cases),
we can use the Rankin--Selberg method to prove both of these. As noted
above, in practice this often requires assuming GRH for Rankin--Selberg
$L$-functions.

In more detail, Proposition~\ref{prop:RS} gives an inequality that must hold for
any two modular abelian varieties whose Rankin--Selberg $L$-function does
not have a pole. We can take $\sigma=\frac32$ if we are content to assume
GRH for Rankin--Selberg $L$-functions, or $\sigma=2$ unconditionally. In
practice we will know some coefficients $a_n$ for $n<M$, and we entertain
the possibility that there are two nonisogenous abelian surfaces $A$ and
$B$ with the same initial prefix. The crucial point is that if we take
the test function $G$ to be supported on $[0,\log{M}]$, the left-hand
side of Proposition~\ref{prop:RS} can be worked out from knowledge of $a_n$
for $n<M$ (plus possibly extra information about the $L$-factors at
$p\mid N$, for which we can iterate over all possible choices). For $n=p^k$,
we have, in the notation of \S\ref{sec:completeness},
$c_n(A,B)=c_n(A)c_n(B)+nw_n(A)w_n(B)$,
so if the initial prefixes are the same and $L(A,s)$, $L(B,s)$ have the
same Euler factors at ramified primes then the left-hand side
of Proposition~\ref{prop:RS} will have nonnegative terms.

Suppose we find some test function $G$ satisfying the hypotheses of
Proposition~\ref{prop:RS} (we explain how to choose $G$ in Section~\ref{sec:G}),
for which the left-hand side exceeds the right-hand side. Then the only
way to avoid a contradiction is if the Rankin--Selberg $L$-function
$L(A\boxtimes B,s)$ has a pole, which in turn happens if and only if
there is some automorphic $L$-function that divides both $L(A,s)$
and $L(B,s)$. We have a precompiled list of all possible products
of $L$-functions that can occur (obtained by enumerating the relevant
classical modular forms), and in practice we will know enough coefficients
to distinguish all of those possibilities. If our prefix is not on
the list of product $L$-functions then we get the conclusion that
$L(A,s)=L(B,s)$ and both are irreducible. In other words, there is
at most one possible modular abelian surface with the given prefix,
up to isogeny.  In the reducible case, modularity comes for free, so
we have completely characterized the solutions. In the generic case we
only get that there is at most one solution, and to prove at least one
we either need to assume modularity or verify it.

\subsection{Future work}\label{sec:future}
We offer a few suggestions for further improvements:
\begin{enumerate}
\item
Given that our algorithm has exponential running time, it is unlikely
that we could extend the tabulation in Theorem~\ref{thm:main} much beyond
$1500$ without a new idea. The most promising idea for making
progress is to enumerate all possible mod-$\ell$ representations
that an abelian surface of a given conductor $N$ can have,
which could be derived from an enumeration of the possible $\ell$-torsion
fields. This would determine the congruence class of $a_n\pmod{\ell}$ for
$n$ coprime to $\ell N$, which would in turn help to prune every level of the tree.
Moreover, the additional work to identify the mod-$\ell$ representation
could be fed into the Faltings--Serre method, which would give an alternative
to the Rankin--Selberg method that does not require modularity.
For $\ell=2$ this should be feasible for some conductors above $1500$
using existing tabulations. See \cite{BPPTVY} for previous work in
this direction.

\item
When $\chi\pmod{p^e}$ is a Dirichlet character of prime power conductor
that properly divides $N$, we are ignorant of the precise functional
equation satisfied by $L(A\times\chi,s)$ except when $\chi$ is quadratic.
As explained in \S\ref{sec:quadratic}, we can in principle describe the
functional equation for any $\chi$ by enumerating all possible local
representations, and when $p>2$ or $v_p(N)\le3$ this should be feasible using
existing results in the literature. We managed to avoid having to do this
for $N\le1500$, but it might bring some larger conductors within reach,
such as $13^3$.

\item
Theorem~\ref{thm:main} could be improved by removing the conditional
hypotheses for more isogeny classes. Despite the progress of
\cite{BCGP}, modularity remains unknown for many of the generic isogeny
classes of small conductor, including the smallest generic conductor,
$\href{https://www.lmfdb.org/Genus2Curve/Q/249/a/}{249}$.  In particular,
our results are GRH-free for all $N\le664$, so proving modularity
for $19$ additional generic isogeny classes would make Theorem~\ref{thm:main}
unconditional in that range.

It should be possible to increase the GRH-free range with improvements to
the LLL-based algorithm for extending prefixes; our current implementation
runs \texttt{fplll} \cite{fplll} single-threaded, and is slow when
extending beyond about $5000$ coefficients. Moreover, the bound in
Proposition~\ref{prop:RS} can be improved by a more detailed analysis of
the local representations, in combination with (2) above.  The twisted
functional equations constrain the local representation of $A$ at $p$,
which can give larger divisors of $L_p(A\boxtimes B,T)$, from twists
by characters of higher order, and smaller bounds for $s_p(A\boxtimes
B)$, via Mackey's formula. Our preliminary calculations suggest that
this would remove GRH for about $30$ more isogeny classes, including
in Theorem~\ref{thm:aux}(ii).

\item
Although we have focused only on the isogeny classes in this paper, it
would be preferable to complete the characterization of abelian surfaces
up to isomorphism, building on the partial progress in \cite{vBCCK}.
\end{enumerate}

\subsection{Contents of later sections}
We conclude the introduction with an outline of the remainder of the paper.
\begin{enumerate}
\item In \S\ref{sec:modular} we define our notion of
modular abelian varieties and prove several key results about them,
including the constraints on ramified Euler factors
(Proposition~\ref{prop:swan}), the functional equations for twists by Dirichlet
characters (Proposition~\ref{prop:twistedFE}), and an explicit inequality for
carrying out the Rankin--Selberg method (Proposition~\ref{prop:RS}).
\item In \S\ref{sec:testfunctions} we describe in detail the
construction of the test functions $f_k$
(Proposition~\ref{prop:testfunctions}), and prove various
auxiliary results, such as rigorous numerical quadrature
formulas (Lemma~\ref{lem:quadrature}) and truncation bounds
(Lemma~\ref{lem:decreasing}).
\item In \S\ref{sec:LPandLLL} we explain how to use linear programming
and lattice-point enumeration to optimize the choice of the
test function $h(s)$.
\item In \S\ref{sec:search} we describe an efficient method
to search for an abelian surface given partial information about its
$L$-function, and show that $13$ of the generic isogeny classes do not
contain a Jacobian (Proposition~\ref{prop:notjacobian}).
\item Finally, in \S\ref{sec:results} we present
the numerical results from our implementation, leading to a proof of
our main theorems, and including an analysis of the running time.
\end{enumerate}

\section{Modular abelian varieties}\label{sec:modular}
\begin{definition}\label{def:modular}
Let $A/\Q$ be an abelian variety of dimension $g$, and for each place $v$
let $\rho_{A,v}$ denote the Weil--Deligne representation associated to $A$
at $v$. We call $A$ \emph{modular} if there is an isobaric automorphic
representation $\pi=\bigotimes_v\pi_v$ of $\GL_{2g}(\A_\Q)$ such that
$\rho_{A,v}$ is associated to $\pi_v\otimes|{\det}|_v^{-1/2}$ via the
local Langlands correspondence \cite{Langlands,Harris-Taylor,Henniart} for every
place $v$. In particular, $L(A,s)=L(s-\frac12,\pi)$.
\end{definition}

\begin{remarks}\
\begin{enumerate}
\item
Various other (often incompatible) definitions of modular abelian
variety have been given in the literature. For surfaces over $\Q$,
our definition is equivalent to the one in \cite[Def.~1.8.25]{BCGP},
and is more inclusive than some past definitions (e.g.\ it applies to
nongeneric surfaces that are not treated by the paramodular conjecture
\cite{Brumer-Kramer-corrigendum}).
\item
Requiring compatibility of the local representations at every place,
rather than just an equality of global $L$-functions, is what permits
functorial operations on $\pi$, such as the twists and Rankin--Selberg
convolutions in Propositions~\ref{prop:twistedFE} and~\ref{prop:RS}. Over
$\Q$, an equality of global $L$-functions determines the local
representations at unramified primes, and is expected to determine them
at the ramified primes as well, via local--global compatibility for the
Galois representations attached to $\pi$; this is known in many cases
with $g\le2$ (see e.g.\ \cite{Carayol} and \cite[Remark~1.8.20]{BCGP}),
but not in general. Over other number fields, it does not even determine
the local factors at all unramified primes, since the global $L$-function
cannot distinguish primes of the same norm.
\item
An isogeny $A\to B$ over $\Q$ induces an isomorphism of the rational
$\ell$-adic Tate modules of $A$ and $B$ as Galois representations, and hence
$\rho_{A,p}\cong\rho_{B,p}$ for every prime $p$. Thus modularity depends only
on the isogeny class of $A$ over $\Q$, and it is meaningful to speak of
isogeny classes of modular abelian varieties.
\end{enumerate}
\end{remarks}

\begin{proposition}\label{prop:swan}
Let $A/\Q$ be an abelian variety of dimension $g$ and conductor $N$, and let
$p$ be a prime number. Let $L\in\Z[T]$ be the $L$-polynomial of $A$
at $p$, and let $d_0$ be the number of roots of $L$ with absolute value
$1$, counting multiplicity. Set $d=\deg{L}$, $r=2g-d-d_0$, and
$s=v_p(N)+d-2g$.
Then
\begin{equation}\label{sbounds}
r\equiv0\pmod2,\quad
r\ge0,\quad s\ge0,\quad\text{and}\quad p>r+1\implies s=0.
\end{equation}
Moreover, $A$ is semistable at $p$ if and only if $r=0$, and in
this case the local root number of $A$ at $p$ is the sign of the leading
coefficient of $L$.
\end{proposition}
\begin{remark}
The integer $s$ is called the \emph{Swan conductor} of $A$ at $p$,
denoted $s_p(A)$.
\end{remark}
\begin{proof}
We first recall the construction of the Weil--Deligne representation
associated to $A$ at $p$. See \cite{Rohrlich} for essential background
and terminology.

Let $(G_i)_{i\ge0}$ be the ramification filtration of
$G=\Gal(\overline{\Q}_p/\Q_p)$, with
$G_0=\Gal(\overline{\Q}_p/\Q_p^{\mathrm{unr}})$ the inertia
group and $G_1=\Gal(\overline{\Q}_p/\Q_p^{\mathrm{tame}})$
the wild inertia group.
For a prime $\ell\ne p$, let $T_\ell(A)$ be the
$\ell$-adic Tate module of $A$,
write $V_\ell=T_\ell(A)\otimes_{\Z_\ell}\Q_\ell$, let
$\rho_\ell:G\to\Aut(V_\ell)$ be the associated $\ell$-adic
Galois representation, and
$\rho_\ell^\vee:G\to\Aut(V_\ell^\ast)$ its contragredient.
We fix an embedding $\iota:\Q_\ell\to\C$
and extend scalars to obtain a homomorphism
$\rho_{\ell,\iota}^\vee:G\to\Aut(V_\ell^\ast\otimes_\iota\C)$.

Let $W$ be the Weil--Deligne group of $\overline{\Q}_p/\Q_p$,
and let $\rho:W\to\GL_{2g}(\C)$ be the complex Weil--Deligne
representation associated to $\rho_{\ell,\iota}^\vee$
via \cite[\S4, Proposition]{Rohrlich}.
(By \cite[Corollary~1.15]{Sabitova}, the isomorphism class of
$\rho$ is independent of $\ell$ and $\iota$, so we suppress
them from the notation.)
Then by \cite[Proposition~1.10]{Sabitova} we have
\[
\rho\cong\rho_\ab\oplus(\rho_\tor\otimes\omega^{-1}\otimes\ssp(2)),
\]
where $\omega$ is the cyclotomic character,
$\ssp(2)$ is the $2$-dimensional special representation,
$\rho_\ab$ is the representation associated to
an abelian variety of potentially good reduction
(in particular $\rho_\ab\otimes\omega^{\frac12}$ is symplectic
with finite image of inertia),
and $\rho_\tor$ is a self-dual Artin representation.

The dimensions of the inertia-invariant subspaces of $\rho_\ab$
and $\rho_\tor$ can be determined from the $L$-factor:
\[
\dim\rho_\ab^{G_0}=d-d_0,
\quad
\dim\rho_\tor^{G_0}=d_0.
\]
In particular, since $\rho_\ab$ is essentially symplectic, $d-d_0$ is even,
whence $r\equiv0\pmod2$. Also,
\[
d+d_0=\dim\rho_\ab^{G_0}+2\dim\rho_\tor^{G_0}
\le\dim\rho_\ab+2\dim\rho_\tor
=\dim\rho=2g,
\]
so $r\ge0$.
Restricting to wild inertia, since $\omega$ is unramified
and $\ssp(2)$ is tamely ramified, we have
\[
\Res_{G_1}\rho_{\ell,\iota}^\vee\cong
\Res_{G_1}\rho\cong\Res_{G_1}(\rho_\ab\oplus\rho_\tor\otimes\omega^{-1}\otimes\ssp(2))
\cong\Res_{G_1}(\rho_\ab\oplus\rho_\tor\oplus\rho_\tor),
\]
so
\[
\dim_{\Q_\ell}\rho_\ell^{G_1}=\dim_{\Q_\ell}(\rho_\ell^\vee)^{G_1}
=\dim_\C(\rho_{\ell,\iota}^\vee)^{G_1}
=\dim_\C\rho_\ab^{G_1}+2\dim_\C\rho_\tor^{G_1}
\ge d+d_0.
\]

It follows that $T_\ell(A)^{G_1}$ is a $\Z_\ell$-submodule
of $T_\ell(A)$ of rank $\ge d+d_0$. Since
$\ell v\in T_\ell(A)^{G_1}\implies v\in T_\ell(A)^{G_1}$,
its reduction mod $\ell$ injects into $A[\ell]^{G_1}$, so
\[
\dim_{\F_\ell}A[\ell]^{G_1}\ge\rank_{\Z_\ell}T_\ell(A)^{G_1}\ge d+d_0.
\]
Considering the map
\[
G_1\to\rho_\ell(G_1)\to\Stab_{\Aut(A[\ell])}(A[\ell]^{G_1})
\to\Aut(A[\ell]/A[\ell]^{G_1}),
\]
the second arrow is injective on $\rho_\ell(G_1)$, since its kernel is a
pro-$\ell$ group and $\rho_\ell(G_1)$ is a finite $p$-group
(cf.\ \cite[\S2, Corollary~2]{Serre-Tate}). Since $\#\rho_\ell(G_1)$ is
prime to $\ell$, by Maschke's theorem $A[\ell]^{G_1}$ has a $G_1$-stable
complement in $A[\ell]$, so the third arrow is also injective on the image
of $G_1$. Hence
\[
\#\rho_\ell(G_1)\mid\#\Aut(A[\ell]/A[\ell]^{G_1})\mid\#\GL_r(\F_\ell).
\]
If $A$ is wildly ramified at $p$ then $p\mid\#\rho_\ell(G_1)$.
Choosing $\ell$ to be a primitive root mod $p$, it follows that
$p\le r+1$.

By the Artin conductor formula \cite[(10.1)]{Rohrlich}, the conductor
exponent $a(\pi)$ of a Weil--Deligne representation $\pi$ splits
as the $L$-factor defect plus the Swan conductor, where the latter
is the contribution from wild inertia:
\[
a(\pi)=(\dim\pi-\dim(\ker N_\pi)^{G_0})+\Sw(\pi),
\]
where $N_\pi$ is the monodromy operator of $\pi$.
In particular, $s=v_p(N)-(2g-d)=\Sw(\rho)\ge0$.

Finally,
\begin{align*}
A\text{ is semistable at }p
&\iff\rho_\ab\text{ and }\rho_\tor\text{ are unramified}\\
&\iff\dim\rho_\ab+2\dim\rho_\tor=\dim\rho_\ab^{G_0}+2\dim\rho_\tor^{G_0}\\
&\iff2g=d+d_0.
\end{align*}
If this holds then,
denoting the root number by $\epsilon$, we have
\[
\epsilon(\rho)=\epsilon(\rho_\ab)\,
\epsilon(\rho_\tor\otimes\omega^{-1}\otimes\ssp(2))
=\det\bigl(-\rho_\tor(\Frob_p)\bigr),
\]
and $L$ has leading coefficient
$p^{\frac12\dim\rho_\ab}\det\bigl(-\rho_\tor(\Frob_p)\bigr)
=p^{\frac12\dim\rho_\ab}\epsilon(\rho)$.
\end{proof}

\begin{proposition}\label{prop:twistedFE}
Let $A/\Q$ be a modular abelian variety of dimension $g$ and
conductor $N$ with $L$-function $L(A,s)=\sum_{n=1}^\infty a_nn^{-s}$
and local root numbers $\epsilon_p$ for each prime $p\mid N$.
Let $\chi$ be a primitive Dirichlet character of
conductor $q$ with Gauss sum $\tau(\chi)=\sum_{a=1}^q\chi(a)e^{2\pi ia/q}$.
Set $N_1=\gcd(N,q)$, $N_2=N/N_1$, and assume that
$\gcd(N_1,N_2)=1$. Define
\begin{equation}\label{eq:twistdef}
\Lambda(A\times\chi,s)
=\Gamma_\C(s)^g\sum_{n=1}^\infty\frac{a_n\chi(n)}{n^s}.
\end{equation}
Then $\Lambda(A\times\chi,s)$ continues to an entire function and
satisfies the functional equation
\begin{equation}\label{eq:twistedFE}
\Lambda(A\times\chi,s)=\chi(N_2)(-\tau(\chi)^2/q)^g\prod_{p\mid N_2}\epsilon_p
\cdot(N_2q^{2g})^{1-s}\Lambda(A\times\overline{\chi},2-s).
\end{equation}
\end{proposition}
\begin{proof}
Write $\chi=\prod_{p\mid q}\chi_p$, where $\chi_p$ is a primitive
Dirichlet character modulo $p^{v_p(q)}$, and let
$\omega:\A_\Q^\times/\Q^\times\to\C^\times$ be the id\`ele
class character associated to $\chi$. Then we can write
$\omega=\bigotimes_v\omega_v$,
where, for a prime $v$,
\[
\omega_v(v^nu)=\prod_{p\mid q}
\begin{cases}
\overline{\chi_{p}(u)} & \text{if }p=v,\\
\chi_{p}(v^n) & \text{otherwise},
\end{cases}
\quad\text{for }n\in\Z,\,u\in\Z_v^\times,
\]
and
\[
\omega_\infty(u)=
\begin{cases}
\sgn(u)&\text{if }\chi(-1)=-1,\\
1&\text{if }\chi(-1)=1,
\end{cases}
\quad\text{for }u\in\R^\times.
\]

Let $\pi=\bigotimes_v\pi_v$ be the isobaric automorphic representation of
$\GL_{2g}(\A_\Q)$ associated to $A$, so that
\[
\Lambda(A\times\chi,s)=\Lambda(s-\tfrac12,\pi\otimes\omega)
=\prod_vL(s-\tfrac12,\pi_v\otimes\omega_v).
\]
(This includes the statement that $L(s,\pi_p\otimes\omega_p)=1$ for
$p\mid q$, which follows from the assumption that
$v_p(q)\ge v_p(N)$ for such primes.)
Since $L(s,\pi_\infty\otimes\omega_\infty)=\Gamma_\C(s+\frac12)^g$,
$\Lambda(s,\pi\otimes\omega)$ cannot have $\Gamma_\R(s)\zeta(s)$ as a factor,
so it must be entire. Hence the proposition is equivalent to the equality
\[
\epsilon(s,\pi\otimes\omega)
=\chi(N_2)(-\tau(\chi)^2/q)^g(N_2q^{2g})^{\frac12-s}
\prod_{p\mid N_2}\epsilon_p,
\]
where
$\epsilon(s,\pi\otimes\omega)=\frac{\Lambda(s,\pi\otimes\omega)}{\Lambda(1-s,\tilde{\pi}\otimes\omega^{-1})}$ is the global $\epsilon$-factor.

Let $\psi=\bigotimes_v\psi_v:\A_\Q\to\C$ be the standard choice of additive
character, so that $\psi_\infty(x)=e^{2\pi ix}$, and for primes $p$,
\[
\psi_p|_{\Z_p}=1
\quad\text{and}\quad
\psi_p(x)=e^{-2\pi ix}
\text{ for }x\in\Z[1/p].
\]
For $p\mid N_2$, $\omega_p$ is unramified, and by
Definition~\ref{def:modular}, $\pi_p$ has conductor exponent $v_p(N_2)$
and root number $\epsilon_p$, so
\[
\epsilon(s,\pi_p\otimes\omega_p,\psi_p)=\epsilon(s,\pi_p,\psi_p)\omega_p(p)^{v_p(N_2)}
=\epsilon_p\bigl(\omega_p(p)p^{\frac12-s}\bigr)^{v_p(N_2)}.
\]
For $p\mid q$, since $v_p(q)\ge v_p(N)$ and $\pi$ has trivial
central character, \cite[Theorem~1.1]{Assing} implies
\[
\epsilon(s,\pi_p\otimes\omega_p,\psi_p)=\epsilon(s,\omega_p,\psi_p)^{2g}
=\bigl(\tau(\chi_p)(\omega_p(p)p^{-s})^{v_p(q)}\bigr)^{2g}.
\]
At $\infty$ we have
\[
\epsilon(s,\pi_\infty\otimes\omega_\infty,\psi_\infty)=(-1)^g,
\]
and
$\epsilon(s,\pi_v\otimes\omega_v,\psi_v)=1$ for all other places $v$.

Thus,
\begin{align*}
\epsilon(s,\pi\otimes\omega)&=\prod_v\epsilon(s,\pi_v\otimes\omega_v,\psi_v)\\
&=(-1)^g(N_2q^{2g})^{\frac12-s}
\prod_{p\mid N_2}(\epsilon_p\omega_p(p^{v_p(N_2)}))
\cdot\Biggl(\prod_{p\mid
q}\frac{\tau(\chi_p)}{p^{\frac12v_p(q)}}\omega_p(p^{v_p(q)})\Biggr)^{2g}\\
&=(-1)^g\chi(N_2)(N_2q^{2g})^{\frac12-s}
\prod_{p\mid N_2}\epsilon_p
\cdot\Biggl(\prod_{p\mid q}
\Biggl(
\frac{\tau(\chi_p)}{p^{\frac12v_p(q)}}\prod_{\substack{p'\mid q\\p'\ne p}}
\chi_{p'}(p^{v_p(q)})\Biggr)
\Biggr)^{2g}\\
&=\chi(N_2)(-\tau(\chi)^2/q)^g(N_2q^{2g})^{\frac12-s}
\prod_{p\mid N_2}\epsilon_p.
\end{align*}
\end{proof}

\subsection{Quadratic twists}\label{sec:quadratic}
When $N$ is squarefree or twice a squarefree number,
Proposition~\ref{prop:twistedFE} determines the twisted functional equation
for all Dirichlet characters, once we specify the local root numbers
$\epsilon_p$ (which can also constrain the Euler factors at $p$, by
Proposition~\ref{prop:swan}). When neither $N$ nor $N/2$ is squarefree, we
miss some characters, which means we have fewer constraints on $a_n$,
making it harder to solve the system.  The situation is particularly
bad when $N$ has small prime factors of high multiplicity, e.g.\
$N=2025=3^4\cdot5^2$.

One solution is to specify more information about the local representation
at $p$ than just its root number. For $g=2$ and conductor exponent $f\le3$,
the ramified part of the local Weil--Deligne representation has dimension at
most $2$, so this boils down to representation theory of $\GL_2(\Q_p)$, and
one can work out all of the twisted functional equations using the formulas in
\cite[\S3]{Cesnavicius-Neururer-Saha}. For $p>2$ there is no restriction on
$f$: every irreducible constituent of the local representation is induced from
a character of a tamely ramified extension of $\Q_p$, so the possible
conductors and $L$-factors of the twists can be enumerated using Mackey's
formula, and their root numbers computed using \cite{Deligne}. A disadvantage of this approach
is that there are many cases to divide into, so it requires
careful bookkeeping.

Instead we opt to twist by quadratic characters ramified at a
prime $p\mid N$.
Let $A'$ be the quadratic twist of $A$ by a fundamental discriminant $\Delta$ with
$|\Delta|=p^e$. Since $A'$ is again an abelian variety, we can apply
Propositions~\ref{prop:swan} and \ref{prop:twistedFE} to it, and thus work
out the functional equation for $\Lambda(A'\times\chi,s)$ for characters
$\chi$ of conductor coprime to $p$, provided that we specify
the local conductor exponent, $L$-factor, and root number of $A'$ at $p$.
Writing
\[
L(A',s)=\sum_{n=1}^\infty\frac{a_n'}{n^s},
\]
we have $a_n'=a_n\left(\frac{\Delta}{n}\right)$ when $p\nmid n$, so
this functional equation again gives a constraint on $a_n$.

Let $d,d_0,s$ be as in Proposition~\ref{prop:swan} and write
$d',d_0',s'$ for the corresponding data of $A'$ at $p$.
In this situation, we have the following improvement to
Proposition~\ref{prop:swan}:
\begin{lemma}\label{lem:swan2}
With notation as above, let
$t=s-(e-1)(d'+d_0')$, $t'=s'-(e-1)(d+d_0)$, and
$\delta=2g-(d+d_0+d'+d_0')$. Then
\[
\delta\ge0,\quad
0\le t\le \delta(e-1)+\max\{0,t'-2(e-1)\},
\quad\text{and}\quad
0\le t'\le \delta(e-1)+\max\{0,t-2(e-1)\}.
\]
Moreover, if $p>\delta+1$ then $t=t'=0$.
\end{lemma}
\begin{remark}
When $p>2$ we have $e=1$, in which case the lemma reduces to
\[
\delta\ge0,\quad s=s'\ge0,
\quad\text{and}\quad
p>\delta+1\implies s=0.
\]
\end{remark}
\begin{proof}
Recalling the setup of Proposition~\ref{prop:swan}, let
$\rho_A$ and $\rho_{A'}$ be the Weil--Deligne representations associated
to $A$ and $A'$ at $p$, and let $\chi$ be the quadratic character
such that $\rho_{A'}\cong\rho_A\otimes\chi$. We have
$\rho_{A'}\cong\rho_{A',\ab}\oplus(\rho_{A',\tor}\otimes\omega^{-1}\otimes\ssp(2))$,
and since
$\rho_{A',\ab}$ and $\rho_{A',\tor}$ are semisimple
Weil representations, we can split $\rho_{A'}$ as
$\sigma'\oplus\tau'$, where
$\sigma'\cong\rho_{A',\ab}^{G_0}\oplus(\rho_{A',\tor}^{G_0}\otimes\omega^{-1}\otimes\ssp(2))$
is the semistable part of $\rho_{A'}$, of dimension $d'+d_0'$, and
$\tau'$ is a representation of dimension $2g-d'-d_0'$.
Let $\sigma=\sigma'\otimes\chi$ and $\tau=\tau'\otimes\chi$ be the quadratic
twists of $\sigma'$ and $\tau'$. Then since $\chi$ is ramified,
$\rho_{A',\ab}^{G_0}\otimes\chi$ and
$\rho_{A',\tor}^{G_0}\otimes\chi$ have
no inertia invariants, so we must have
\[
\tau\supseteq
\rho_{A,\ab}^{G_0}\oplus(\rho_{A,\tor}^{G_0}\otimes\omega^{-1}\otimes\ssp(2)).
\]
Therefore
\[
d+d_0=\dim\rho_{A,\ab}^{G_0}+2\dim\rho_{A,\tor}^{G_0}
\le\dim\tau=2g-d'-d_0',
\]
whence $\delta\ge0$.

Considering Swan conductors, we have
\begin{align*}
\Sw(\chi)&=e-1,\quad
\Sw(\sigma')=0,\quad
\Sw(\tau')=s'-\Sw(\sigma')=s',\\
\Sw(\sigma)&=(\dim\sigma)\Sw(\chi)=(d'+d_0')(e-1),\quad
\Sw(\tau)=s-\Sw(\sigma)=t.
\end{align*}
Thus $t\ge0$. Next, $\Res_{G_1}\rho_A$ is symplectic, and
$\Res_{G_1}\sigma$ is a sum of copies of the self-dual character
$\Res_{G_1}\chi$, of even multiplicity since $\dim\sigma=d'+d_0'$ is even,
so its complement $\Res_{G_1}\tau$ is also symplectic. Applying
\cite[Proposition~2.9]{Bisatt-Paterson}
to the symplectic representations $\Res_{G_1}\tau$ and
$\Res_{G_1}(\chi\oplus\chi)$, we obtain
\begin{align*}
2s'&=\Sw(\tau\otimes(\chi\oplus\chi))
\le2\Sw(\tau)+2(\dim\tau)\Sw(\chi)
-2\min\{\Sw(\tau),2\Sw(\chi)\}\\
&=2t+2(2g-d'-d_0')(e-1)-2\min\{t,2(e-1)\}.
\end{align*}
Dividing by $2$ and subtracting $(d+d_0)(e-1)$, this becomes
\[
t'\le \delta(e-1)+\max\{0,t-2(e-1)\}.
\]

Next suppose $p>\delta+1$. If $p=2$ then this implies
$\delta=0$, so that
$\tau\cong\rho_{A,\ab}^{G_0}\oplus(\rho_{A,\tor}^{G_0}\otimes\omega^{-1}\otimes\ssp(2))$
is the semistable part of $\rho_A$; hence inertia acts trivially on $\tau$,
and $t=\Sw(\tau)=0$.
If $p>2$ then $e=1$, so $\chi$ is tamely ramified, and thus
$\dim\sigma^{G_1}=\dim(\sigma')^{G_1}\ge d'+d_0'$. It follows that
\[
\dim\rho_{A,\ab}^{G_1}+2\dim\rho_{A,\tor}^{G_1}
\ge d+d_0+d'+d_0',
\]
and as in the proof of Proposition~\ref{prop:swan}, this is only compatible
with $p>\delta+1$ when $s=0$.

The remaining conclusions follow by swapping the roles of $A$ and $A'$.
\end{proof}

\subsection{Certifying completeness}\label{sec:completeness}
Throughout this section we take
$A$ and $B$ to be modular abelian varieties of dimensions
$g_A,g_B$, conductors $N_A,N_B$, corresponding
automorphic representations $\pi_A,\pi_B$, and $L$-functions
\[
L(A,s)=\prod_p\frac1{L_p(A,p^{-s})},
\quad
L(B,s)=\prod_p\frac1{L_p(B,p^{-s})}.
\]
We define
\[
L(A\boxtimes B,s)=L(s-1,\pi_A\boxtimes\pi_B),
\]
where $L(s,\pi_A\boxtimes\pi_B)$ is the Rankin--Selberg $L$-function
associated to the pair $(\pi_A,\pi_B)$. Then we have
\[
L(A\boxtimes B,s)=\prod_p\frac1{L_p(A\boxtimes B,p^{-s})},
\]
where $L_p(A\boxtimes B,T)\in\Z[T]$ is a polynomial of degree $\le4g_Ag_B$, with
equality when $p\nmid N_AN_B$.
Moreover, if we define
\[
\Lambda(A\boxtimes B,s)=(\Gamma_\C(s-1)\Gamma_\C(s))^{g_Ag_B}
L(A\boxtimes B,s),
\]
then $\Lambda(A\boxtimes B,s)$ continues to an entire function, apart
from poles of order at most $g_Ag_B$ at $s=1,2$, and satisfies the
functional equation
\[
\Lambda(A\boxtimes B,s)=N_{A\boxtimes B}^{\frac32-s}\Lambda(A\boxtimes B,3-s),
\]
where $N_{A\boxtimes B}$ denotes the conductor.
(The root number is always $1$, by \cite{Lapid}.)

For $X$ any of $A$, $B$, and $A\boxtimes B$, define
\[
d_p(X)=\deg L_p(X,T),
\quad
f_p(X)=v_p(N_X),
\]
and let
\[
s_p(A\boxtimes B)=f_p(A\boxtimes B)+d_p(A\boxtimes B)-4g_Ag_B
\]
denote the Swan conductor of $A\boxtimes B$ at $p$.

Let $\alpha_i(p)$ and $\beta_j(p)$ denote the Satake parameters of $A$ and $B$
at a prime $p$, so that
\[
L_p(A,T)=\prod_{i=1}^{d_p(A)}(1-\alpha_i(p)T),
\quad
L_p(B,T)=\prod_{j=1}^{d_p(B)}(1-\beta_j(p)T).
\]
We introduce the \emph{semistable Rankin--Selberg $L$-factor}
\[
L_p(A,B,T)\coloneqq\prod_{i=1}^{d_p(A)}\prod_{j=1}^{d_p(B)}
(1-\alpha_i(p)\beta_j(p)T)\begin{cases}
1-p\alpha_i(p)\beta_j(p)T&\text{if }|\alpha_i(p)|=|\beta_j(p)|=1,\\
1&\text{otherwise},
\end{cases}
\]
with degree $d_p(A,B)=\deg L_p(A,B,T)$.
Set
\[
L(A,B,s)=\prod_p\frac1{L_p(A,B,p^{-s})},
\]
and define coefficients $c_n(A,B)$ by
\[
\sum_{n=1}^\infty \frac{\Lambda(n)c_n(A,B)}{n^s}
=-\frac{{L}'}{L}(A,B,s),
\quad\text{with }c_n(A,B)=0
\text{ whenever }\Lambda(n)=0.
\]
Then we have $c_n(A,B)=c_n(A)c_n(B)+nw_n(A)w_n(B)$, where
\[
c_{p^k}(A)=\sum_i\alpha_i(p)^k,\quad
c_{p^k}(B)=\sum_j\beta_j(p)^k,\quad
w_{p^k}(A)=\sum_{|\alpha_i(p)|=1}\alpha_i(p)^k,\quad
w_{p^k}(B)=\sum_{|\beta_j(p)|=1}\beta_j(p)^k.
\]

\begin{lemma}\label{sABbound}
Let $p$ be a prime number. Then:
\begin{itemize}
\item $L_p(A,B,T)$ divides $L_p(A\boxtimes B,T)$ in $\Z[T]$.
\item If either $A$ or $B$ is semistable at $p$ then
$L_p(A\boxtimes B,T)=L_p(A,B,T)$.
\item We have
\[
s_p(A\boxtimes B)
\le 2g_As_p(B) + 2g_Bs_p(A)-\max\{2,p-1\}\min\{s_p(A),s_p(B)\},
\]
with equality when $s_p(A)s_p(B)=0$.
\end{itemize}
\end{lemma}
\begin{proof}
Recalling the setup from the proof of Proposition~\ref{prop:swan}, let
\[
\rho_A\cong\rho_{A,\ab}\oplus(\rho_{A,\tor}\otimes\omega^{-1}\otimes\ssp(2))
\quad\text{and}\quad
\rho_B\cong\rho_{B,\ab}\oplus(\rho_{B,\tor}\otimes\omega^{-1}\otimes\ssp(2))
\]
be the Weil--Deligne representations associated to $A$ and $B$ at $p$.
Then $L_p(A\boxtimes B,T)$ is the $L$-factor polynomial of
$\rho_A\otimes\rho_B$.

For any Weil representations $\pi_1$ and $\pi_2$, we have
$(\pi_1\otimes\pi_2)^{G_0}\supseteq\pi_1^{G_0}\otimes\pi_2^{G_0}$.
Applying this with
$\pi_1\in\{\rho_{A,\ab},\rho_{A,\tor}\}$,
$\pi_2\in\{\rho_{B,\ab},\rho_{B,\tor}\}$,
we see that
$\prod_{i=1}^{d_p(A)}\prod_{j=1}^{d_p(B)}(1-\alpha_i(p)\beta_j(p)T)$
divides $L_p(A\boxtimes B,T)$. The extra factors
of $1-p\alpha_i(p)\beta_j(p)T$ come from the isomorphism
\[
\ssp(2)\otimes\ssp(2)
\cong\ssp(3)\oplus(\omega\otimes\ssp(1))
\]
applied to the toral parts
($\pi_1=\rho_{A,\tor}$, $\pi_2=\rho_{B,\tor}$).

If either $\pi_1$ or $\pi_2$ is unramified then
$(\pi_1\otimes\pi_2)^{G_0}=\pi_1^{G_0}\otimes\pi_2^{G_0}$, and
this implies the equality
$L_p(A\boxtimes B,T)=L_p(A,B,T)$
when one of $A$, $B$ is semistable.

The inequality is \cite[Theorem~1.2]{Bisatt-Paterson}, refining
\cite[Theorem~B.7]{Bushnell-Henniart} when $p>3$.
The fact that equality holds if $s_p(A)s_p(B)=0$ is a straightforward
application of the Artin conductor formula: if $s_p(A)=0$ then
$\Res_{G_1}\rho_A\otimes\rho_B
\cong\Res_{G_1}\mathbbm{1}^{\oplus2g_A}\otimes\rho_B
\cong\Res_{G_1}\rho_B^{\oplus2g_A}$,
so $s_p(A\boxtimes B)=2g_As_p(B)$.
\end{proof}

\begin{proposition}\label{prop:RS}
Assume that
$L(A\boxtimes B,s)$ is entire and has no zeros in the region
$\{s\in\C:\Re(s)>\sigma\}$ for some $\sigma\ge\frac32$.
Let $G:[0,\infty)\to\R$ be continuous of compact
support, with a nonnegative cosine transform.
Then
\begin{align*}
&\sum_{n=1}^\infty\frac{\Lambda(n)c_n(A,B)G(\log{n})}{n^\sigma}
\le\frac12G(0)\sum_{p\mid N_AN_B}f_p(A,B)\log{p}\\
&+g_Ag_B\left(\bigl(\psi(\sigma-1)+\psi(\sigma)-2\log(2\pi)\bigr)G(0)
+\int_0^\infty\frac{e^{(1-\sigma)x}(G(0)-G(x))}{\tanh(x/2)}\,dx\right),
\end{align*}
where $\psi(z)\coloneqq\frac{\Gamma'}{\Gamma}(z)$
and
\begin{align*}
f_p(A,B)&\coloneqq
4g_Ag_B - d_p(A,B) + 2g_As_p(B)+2g_Bs_p(A)
- \max\{2,p-1\}\min\{s_p(A),s_p(B)\}.
\end{align*}
\end{proposition}
\begin{remarks}\
\begin{enumerate}
\item
The hypotheses on $G$ do not imply convergence of the integral
$\int_0^\infty\frac{e^{(1-\sigma)x}(G(0)-G(x))}{\tanh(x/2)}\,dx$.
However, since $G$ has nonnegative cosine transform,
the integrand is nonnegative, so we may interpret the right-hand side
as $\infty$ whenever the integral diverges.
\item
The proof goes through with the semistable Rankin--Selberg
$L$-factor $L_p(A,B,T)$ replaced by any divisor of $L_p(A\boxtimes
B,T)$ in $\R[T]$. For instance, we can use the simpler naive
$L$-factor defined in \cite[Thm.~1.1]{Booker-Krishnamurthy-Lee},
$\prod_{i=1}^{d_p(A)}\prod_{j=1}^{d_p(B)}(1-\alpha_i(p)\beta_j(p)T)$.
This has the effect of replacing $c_n(A,B)$ and $d_p(A,B)$ by
$c_n(A)c_n(B)$ and $d_p(A)d_p(B)$, respectively, and is useful
when the roots $\alpha_i(p)$, $\beta_j(p)$ of absolute value $1$ cannot
be determined.
\end{enumerate}
\end{remarks}
\begin{proof}
Define coefficients $c_n(A\boxtimes B)$ so that
\[
\sum_{n=1}^\infty \frac{\Lambda(n)c_n(A\boxtimes B)}{n^s}
=-\frac{L'}{L}(A\boxtimes B,s),
\quad\text{with }c_n(A\boxtimes B)=0\text{ whenever }\Lambda(n)=0,
\]
and write the zeros of $\Lambda(A\boxtimes B,s)$ in the form $\frac32+i\gamma$,
where we allow $\gamma$ to be complex (so GRH need not hold).
Applying the formulas in \cite[Example~1.4(2)]{Booker} and a standard
approximation argument, we derive the following general explicit formula:
for any even, continuous function $g:\R\to\R$ of compact support and
Fourier transform $h(z)=\int_\R g(x)e^{izx}\,dx$ such that
$h(z)\ll(1+|z|)^{-1-\delta}$ for $|\Im(z)|\le\frac12+\delta$
and some fixed $\delta>0$, we have
\begin{align*}
\frac12\sum_\gamma h(\gamma)
&=g_Ag_B\int_0^\infty \frac{e^{-x/2}}{\tanh(x/2)}(g(0)-g(x))\,dx\\
&+g(0)\left(\frac12\log{N_{A\boxtimes B}}
+g_Ag_B\left[\frac{\Gamma_\C'}{\Gamma_\C}\!\left(\frac12\right)
+\frac{\Gamma_\C'}{\Gamma_\C}\!\left(\frac32\right)\right]
\right)
-\sum_{n=1}^\infty\frac{\Lambda(n)c_n(A\boxtimes B)}{n^{3/2}}g(\log{n}),
\end{align*}
where $\frac32+i\gamma$ runs through the zeros of $\Lambda(A\boxtimes B,s)$,
repeated with multiplicity.

The functional equation implies that the $\gamma$'s are either
real or come in complex-conjugate pairs. Since $g$ is real-valued and even,
$h(\bar\gamma)=\overline{h(\gamma)}$,
so the left-hand side is real. By our
hypothesis on the zeros, we have
$|\Im(\gamma)|\le\sigma-\frac32$. Hence if we choose
$g$ such that $\Re(h(z))\ge0$ for $z$ with $|\Im(z)|\le\sigma-\frac32$
then the left-hand side is nonnegative, so that
\begin{equation}\label{GHineq}
\begin{aligned}
\sum_{n=1}^\infty\frac{\Lambda(n)c_n(A\boxtimes B)}{n^{3/2}}g(\log{n})
&\le g_Ag_B\int_0^\infty \frac{e^{-x/2}}{\tanh(x/2)}(g(0)-g(x))\,dx\\
&+g(0)\left(\frac12\log{N_{A\boxtimes B}}
+g_Ag_B\left[\frac{\Gamma_\C'}{\Gamma_\C}\!\left(\frac12\right)
+\frac{\Gamma_\C'}{\Gamma_\C}\!\left(\frac32\right)\right]
\right).
\end{aligned}
\end{equation}

For $a\ge0$, define
\[
G_a(x) = G(|x|)e^{-a|x|}
\quad\text{for }x\in\R,
\]
and let
\begin{equation}\label{Hadef}
H_a(z)=\int_\R G_a(x)e^{izx}\,dx=2\int_0^\infty G(x)e^{-ax}\cos(zx)\,dx
\end{equation}
denote its Fourier transform.
Since $G_a$ is continuous of compact support, \eqref{Hadef} defines
$H_a$ as an entire function of $z$.
For $a>0$, $H_a(z)$ is $\frac1{2\pi}$ times the convolution of $H_0(z)$ and
\[
k_a(z)\coloneqq\int_\R e^{-a|x|}e^{izx}\,dx = \frac{2a}{a^2+z^2}.
\]
Since $k_a$ is analytic on $\Omega_a=\{z\in\C:|\Im(z)|<a\}$,
we have the integral representation
\begin{equation}\label{Haconv}
H_a(z) = \frac1{2\pi}\int_\R k_a(z-u) H_0(u)\,du
\quad\text{for }z\in\Omega_a.
\end{equation}
Moreover, for $z=x+iy\in\Omega_a$ we have
\[
\Re k_a(z)=\frac{2a(x^2+a^2-y^2)}{(x^2+(y-a)^2)(x^2+(y+a)^2)}>0,
\]
and by hypothesis $H_0(u)\ge0$ for $u\in\R$, so \eqref{Haconv} implies
\[
\Re H_a(z)=\frac1{2\pi}\int_\R \Re k_a(z-u) H_0(u)\,du\ge0
\quad\text{for }z\in\Omega_a.
\]
Since $\Re H_a(z)$ is continuous, it follows that $\Re H_a(z)\ge0$
for $|\Im(z)|\le a$.

If $G\in C^2([0,\infty))$ then, applying integration by parts twice to
the second integral in \eqref{Hadef}, we see that $H_a(z)\ll(1+|z|)^{-2}$
for $|\Im(z)|\le1$. Hence we can take $g=G_{\sigma-\frac32}$
in \eqref{GHineq}, to obtain
\begin{align*}
\sum_{n=1}^\infty\frac{\Lambda(n)c_n(A\boxtimes B)}{n^\sigma}G(\log{n})
&\le g_Ag_B\int_0^\infty
\frac{e^{-x/2}}{\tanh(x/2)}\bigl(G(0)-G(x)e^{(\frac32-\sigma)x}\bigr)\,dx\\
&+G(0)\left(\frac12\log{N_{A\boxtimes B}}
+g_Ag_B\left[\frac{\Gamma_\C'}{\Gamma_\C}\!\left(\frac12\right)
+\frac{\Gamma_\C'}{\Gamma_\C}\!\left(\frac32\right)\right]
\right).
\end{align*}
For general $G$, we can take a sequence of smooth approximations
to conclude that the inequality still holds, with the understanding that
the right-hand side can be $\infty$ (as explained in the remark above).

Note that
\begin{align*}
\int_0^\infty\frac{e^{-x/2}}{\tanh(x/2)}\bigl(G(0)-G(x)e^{(\frac32-\sigma)x}\bigr)\,dx
&=\int_0^\infty\frac{e^{(1-\sigma)x}}{\tanh(x/2)}(G(0)-G(x))\,dx\\
&+G(0)\int_0^\infty\frac{e^{-x/2}}{\tanh(x/2)}\bigl(1-e^{(\frac32-\sigma)x}\bigr)\,dx.
\end{align*}
Using the integral representation \cite[3.427(7)]{Gradshteyn-Ryzhik}
\[
\psi(z)=\int_0^\infty\left(\frac{e^{-x}}{x}-\frac{e^{-zx}}{1-e^{-x}}\right)dx,
\]
we have
\begin{align*}
\int_0^\infty\frac{e^{-x/2}}{\tanh(x/2)}\bigl(1-e^{(\frac32-\sigma)x}\bigr)\,dx
&=\int_0^\infty\frac{e^{-x/2}+e^{-3x/2}-e^{(1-\sigma)x}-e^{-\sigma x}}{1-e^{-x}}\,dx\\
&=\psi(\sigma-1)+\psi(\sigma)-\psi(\tfrac12)-\psi(\tfrac32).
\end{align*}
Since
\[
\frac{\Gamma_\C'}{\Gamma_\C}\!\left(\frac12\right)
+\frac{\Gamma_\C'}{\Gamma_\C}\!\left(\frac32\right)
=\psi(\tfrac12)+\psi(\tfrac32)-2\log(2\pi),
\]
we obtain
\begin{align*}
\sum_{n=1}^\infty\frac{\Lambda(n)c_n(A\boxtimes B)}{n^\sigma}G(\log{n})
&\le g_Ag_B\int_0^\infty
\frac{e^{(1-\sigma)x}}{\tanh(x/2)}(G(0)-G(x))\,dx\\
&+G(0)\left(\frac12\log{N_{A\boxtimes B}}
+g_Ag_B\left[\psi(\sigma-1)+\psi(\sigma)-2\log(2\pi)\right]
\right).
\end{align*}

Next note that
\[
\log{N_{A\boxtimes B}}
=\sum_p f_p(A\boxtimes B)\log{p}
=\sum_p\bigl(s_p(A\boxtimes B)+4g_Ag_B-d_p(A\boxtimes B)\bigr)\log{p}.
\]
By Lemma~\ref{sABbound} we have
\[
s_p(A\boxtimes B)+4g_Ag_B-d_p(A,B)\le f_p(A,B),
\]
so to complete the proof it suffices to show that
\begin{equation}\label{badpart}
\sum_{n=1}^\infty\frac{\Lambda(n)(c_n(A,B)-c_n(A\boxtimes B))}{n^\sigma}G(\log{n})
\le
\frac12G(0)\sum_p\bigl(d_p(A\boxtimes B)-d_p(A,B)\bigr)\log{p}.
\end{equation}

Fix a prime $p$, and use Lemma~\ref{sABbound} to write
\[
\frac{L_p(A\boxtimes B,T)}{L_p(A,B,T)}
=\prod_{j=1}^{d_p(A\boxtimes B)-d_p(A,B)}
(1-\alpha_jT)\in\Z[T]
\]
for some $\alpha_j\in\C^\times$.
Then
\[
c_{p^k}(A\boxtimes B)-c_{p^k}(A,B)
=\sum_{j=1}^{d_p(A\boxtimes B)-d_p(A,B)}\alpha_j^k
=\sum_{j=1}^{d_p(A\boxtimes B)-d_p(A,B)}\Re(\alpha_j^k),
\]
so
\[
\sum_{k=1}^\infty
\bigl(c_{p^k}(A\boxtimes B)-c_{p^k}(A,B)\bigr)
\frac{G(k\log{p})}{p^{k\sigma}}
=\sum_{j=1}^{d_p(A\boxtimes B)-d_p(A,B)}
\sum_{k=1}^\infty\Re((\alpha_jp^{-\sigma})^k)G(k\log{p}).
\]

By the Weil conjectures and the description of $\rho_A$, $\rho_B$
recalled in the proof of Lemma~\ref{sABbound}, we have $|\alpha_j|\le p$, so we can write
\[
\alpha_jp^{-\sigma}=p^{-a_j}e^{i\theta_j},
\quad\text{where }a_j,\theta_j\in\R\text{ and }a_j\ge\sigma-1>0.
\]
Hence
\[
\frac12G(0)+\sum_{k=1}^\infty\Re((\alpha_jp^{-\sigma})^k)G(k\log{p})
=\frac12\sum_{k\in\Z}e^{ik\theta_j}G_{a_j}(k\log{p}).
\]
By Poisson summation, this equals
\[
\frac1{2\log{p}}\sum_{k\in\Z}
H_{a_j}\!\left(\frac{2\pi k+\theta_j}{\log{p}}\right)
\ge0.
\]
Summing over $j$ and $p$ yields \eqref{badpart}.
\end{proof}

\subsubsection{Weil restrictions}
Suppose that $B=\Res_{K/\Q}E$ is the Weil restriction of an
abelian variety $E$ of dimension $g_B/2$ over a quadratic field $K$
of discriminant $\Delta$, and let $\chi=\bigl(\frac{\Delta}{\cdot}\bigr)$
be the associated quadratic
character. Then the $\ell$-adic representation of $B$ is induced from that
of $E$, and $B\otimes\chi\cong B$. In this situation, we can leverage
our understanding of quadratic twists from Section~\ref{sec:quadratic}
to improve both sides of Proposition~\ref{prop:RS}.

Fix a prime $p\mid \Delta$, and let $\mathfrak{p}$ be the prime of $K$ above $p$.
Then $K_\mathfrak{p}/\Q_p$ is a ramified quadratic extension with
discriminant exponent $v_p(\Delta)$, and we have
$\rho_B\cong\Ind_{K_\mathfrak{p}}^{\Q_p}\rho_E$, where
$\rho_E$ is the Weil--Deligne representation associated to $E$ at
$\mathfrak{p}$. For any representation $\pi$ of the
Weil--Deligne group of $\overline{\Q}_p/K_\mathfrak{p}$, we have
the following equalities of $L$-factors and conductor exponents:
\begin{equation}\label{eq:induction}
L\bigl(\Ind_{K_\mathfrak{p}}^{\Q_p}\pi,T\bigr)=L(\pi,T)
\quad\text{and}\quad
a\bigl(\Ind_{K_\mathfrak{p}}^{\Q_p}\pi\bigr)=v_p(\Delta)\dim\pi+a(\pi).
\end{equation}
The first is the inductivity of $L$-factors. For the second, the Artin conductor
of the underlying representation of the Weil group satisfies the
conductor--discriminant formula, and the
remaining part, $\dim\pi^{I}-\dim(\ker N_\pi)^{I}$, where
$I=G_0\cap\Gal(\overline{\Q}_p/K_\mathfrak{p})$, is unchanged by induction,
since $K_\mathfrak{p}/\Q_p$ has residue degree $1$, so that
$\bigl(\Ind_{K_\mathfrak{p}}^{\Q_p}\pi\bigr)^{G_0}\cong\pi^{I}$, and similarly
for $\ker N_{\Ind\pi}=\Ind\ker N_\pi$.

Write $A_K$ for the base change of
$A$ to $K$, and $A'=A\otimes\chi$ for the quadratic twist of $A$.
Applying \eqref{eq:induction} to
\[
\Ind_{K_\mathfrak{p}}^{\Q_p}\Res_{K_\mathfrak{p}}\rho_A
\cong\rho_A\oplus\rho_{A'},
\]
we can express the local invariants of $A_K$ at $\mathfrak{p}$ in terms of
those of $A$ and $A'$ at $p$:
\begin{equation}\label{eq:AKdata}
\begin{aligned}
d_\mathfrak{p}(A_K)&=d_p(A)+d_p(A'),\\
f_\mathfrak{p}(A_K)&=f_p(A)+f_p(A')-2g_Av_p(\Delta),\\
s_\mathfrak{p}(A_K)&=f_\mathfrak{p}(A_K)+d_\mathfrak{p}(A_K)-2g_A.
\end{aligned}
\end{equation}
Moreover, since $K_\mathfrak{p}/\Q_p$ has residue degree $1$, the Satake
parameters of $A_K$ at $\mathfrak{p}$ are those of $A$ and $A'$ at $p$, and
$L_\mathfrak{p}(E,T)=L_p(B,T)$ by \eqref{eq:induction}. Hence, defining the
semistable Rankin--Selberg $L$-factor $L_\mathfrak{p}(A_K,E,T)$ over
$K_\mathfrak{p}$ in the same way as over $\Q_p$ (note that
$\mathrm{N}\mathfrak{p}=p$), we have
\[
L_\mathfrak{p}(A_K,E,T)=L_p(A,B,T)L_p(A',B,T),
\quad\text{so}\quad
d_\mathfrak{p}(A_K,E)=d_p(A,B)+d_p(A',B).
\]

With this setup, we can upgrade Lemma~\ref{sABbound} similarly
to the improvement of Proposition~\ref{prop:swan} given in
Lemma~\ref{lem:swan2}:
\begin{lemma}\label{lem:sABweil}
Let $p\mid \Delta$. Then:
\begin{itemize}
\item $L_\mathfrak{p}(A_K,E,T)$ divides $L_p(A\boxtimes B,T)$ in $\Z[T]$.
\item If either $A_K$ or $E$ is semistable at $\mathfrak{p}$ then
$L_p(A\boxtimes B,T)=L_\mathfrak{p}(A_K,E,T)$.
\item We have
\[
s_p(A\boxtimes B)\le2g_Ag_B\bigl(v_p(\Delta)-1\bigr)
+2g_As_\mathfrak{p}(E)+g_Bs_\mathfrak{p}(A_K)
-\max\{2,p-1\}\min\{s_\mathfrak{p}(A_K),s_\mathfrak{p}(E)\},
\]
with equality when $s_\mathfrak{p}(A_K)s_\mathfrak{p}(E)=0$.
\end{itemize}
\end{lemma}
\begin{proof}
We have $\rho_A\otimes\rho_B\cong\Ind_{K_\mathfrak{p}}^{\Q_p}\pi$,
where $\pi=\Res_{K_\mathfrak{p}}\rho_A\otimes\rho_E$ is the Weil--Deligne
representation associated to $A_K\boxtimes E$ at $\mathfrak{p}$, of
dimension $2g_Ag_B$. By \eqref{eq:induction},
\[
L_p(A\boxtimes B,T)=L(\pi,T)=L_\mathfrak{p}(A_K\boxtimes E,T)
\quad\text{and}\quad
f_p(A\boxtimes B)=2g_Ag_Bv_p(\Delta)+a(\pi).
\]
The proof of Lemma~\ref{sABbound} applies verbatim over $K_\mathfrak{p}$ to
$A_K$ and $E$, whose Weil--Deligne representations have dimensions $2g_A$
and $g_B$. This gives the first two parts, and shows that
\[
\Sw(\pi)\le2g_As_\mathfrak{p}(E)+g_Bs_\mathfrak{p}(A_K)
-\max\{2,p-1\}\min\{s_\mathfrak{p}(A_K),s_\mathfrak{p}(E)\},
\]
with equality when $s_\mathfrak{p}(A_K)s_\mathfrak{p}(E)=0$.
By the Artin conductor formula, $a(\pi)=2g_Ag_B-\deg L(\pi,T)+\Sw(\pi)$, so
\[
s_p(A\boxtimes B)=f_p(A\boxtimes B)+d_p(A\boxtimes B)-4g_Ag_B
=2g_Ag_B\bigl(v_p(\Delta)-1\bigr)+\Sw(\pi),
\]
and the third part follows.
\end{proof}

\begin{remark}
More generally, $L_p(A,B,T)L_p(A\otimes\chi,B\otimes\chi,T)\mid
L_p(A\boxtimes B,T)$ holds for any $p\mid\Delta$, without the
hypothesis that $B$ is a Weil restriction.  Writing $\chi_p$ for
the component of $\chi$ at $p$, the semistable parts of $\rho_A$ and
$\rho_{A'}\otimes\chi_p$ are subrepresentations of $\rho_A$ on which
$G_0$ acts trivially and via $\chi_p$, respectively, and similarly
for $B$; since $\chi_p^2=1$, their tensor products give independent
subrepresentations of $(\rho_A\otimes\rho_B)^{G_0}$ with $L$-factors
$L_p(A,B,T)$ and $L_p(A\otimes\chi,B\otimes\chi,T)$. For $p=2$, all three
discriminants $-4$ and $\pm8$ give independent factors in the same way.
\end{remark}

\begin{corollary}\label{cor:RSweil}
Define
\begin{align*}
f_p^K(A,B)\coloneqq2g_Ag_B\bigl(v_p(\Delta)+1\bigr)&-d_\mathfrak{p}(A_K,E)+2g_As_\mathfrak{p}(E)
+g_Bs_\mathfrak{p}(A_K)\\
&-\max\{2,p-1\}\min\{s_\mathfrak{p}(A_K),s_\mathfrak{p}(E)\},
\end{align*}
with $s_\mathfrak{p}(A_K)$ given by \eqref{eq:AKdata}. Then
Proposition~\ref{prop:RS} holds with $L_p(A,B,T)$ and $f_p(A,B)$
replaced by $L_\mathfrak{p}(A_K,E,T)$ and $f_p^K(A,B)$ for every
$p\mid\Delta$.
\end{corollary}
\begin{proof}
By Lemma~\ref{lem:sABweil}, $L_\mathfrak{p}(A_K,E,T)$ divides
$L_p(A\boxtimes B,T)$, so by the second remark following
Proposition~\ref{prop:RS} we may use it in place of $L_p(A,B,T)$. The proof
of Proposition~\ref{prop:RS} then goes through verbatim, using the inequality
$s_p(A\boxtimes B)+4g_Ag_B-d_\mathfrak{p}(A_K,E)\le f_p^K(A,B)$, which
follows from Lemma~\ref{lem:sABweil}, in place of
$s_p(A\boxtimes B)+4g_Ag_B-d_p(A,B)\le f_p(A,B)$.
\end{proof}

Note that applying Corollary~\ref{cor:RSweil} requires knowing the
conductor exponent and $L$-factor of $A'$ at each $p\mid \Delta$,
in addition to those of $A$. We can determine those by exhaustively
checking all possibilities as described in Section~\ref{sec:quadratic}.

\subsubsection{Choosing $G$}\label{sec:G}
We can optimize the choice of $G$ in Proposition~\ref{prop:RS}
by solving a quadratic program. Suppose that we know the coefficients
$c_n(A,B)$ for all $n<M$.  Choose an integer $K\ge0$,
set $\lambda=\frac{2K+1}{\log{M}}$,
and consider functions $f$ of the form
\[
f(x)=\sqrt{\lambda}\sum_{k=-K}^K
b_k\mathbf{1}_{(-\frac12,\frac12)}\!\left(\lambda x-k\right),
\quad\text{for arbitrary }b_k\in\R.
\]
(In words, $f$ is a step function taking arbitrary values on a
subdivision of $[-\frac{\log{M}}{2},\frac{\log{M}}{2}]$ into $2K+1$ evenly spaced intervals.)
We take $G$ to be the autocorrelation of $f$, viz.\
\[
G(x) = \int_\R f(y)f(x+y)\,dy,
\]
so that $\hat{G}=|\hat{f}|^2\ge0$. Then $G(0)=\sum b_k^2$, and the
difference between the two sides of Proposition~\ref{prop:RS} is a quadratic form
in the $b_k$. We choose the optimal vector to maximize the difference with
respect to the constraint $G(0)=1$, which amounts to finding the greatest
eigenvalue of a certain symmetric matrix. To get a rigorous result,
we choose the coefficients using hardware floating point arithmetic and
then evaluate the quadratic form in interval arithmetic.

In more detail,
\begin{align*}
G(x)&=
\lambda\sum_{j=-K}^K\sum_{k=-K}^K b_jb_k
\int_\R\mathbf{1}_{(-\frac12,\frac12)}\!\left(\lambda y-j\right)
\mathbf{1}_{(-\frac12,\frac12)}\!\left(\lambda(x+y)-k\right)dy\\
&=\sum_{j=-K}^K\sum_{k=-K}^K b_jb_k
\max\left\{0,1-\left|\lambda x+j-k\right|\right\},
\end{align*}
so we can work out the full quadratic form from the values on the
basis functions
\[
G_k(x)=\max\left\{0,1-\left|\lambda x-k\right|\right\}
\quad\text{for }k=0,\ldots,2K.
\]
For $\sigma\in\{\frac32,2\}$, define
\[
F_\sigma(x)\coloneqq\begin{cases}
2\Li_2(e^{-x})-8\Li_2(e^{-x/2})+4e^{-x/2}&\text{if }\sigma=\frac32,\\
-2\Li_2(e^{-x})+e^{-x}&\text{if }\sigma=2,
\end{cases}
\]
where $\Li_2$ is the dilogarithm function,
$\Li_2(z)\coloneqq\sum_{n=1}^\infty\frac{z^n}{n^2}$.
Then we have
\[
\int_0^\infty\frac{e^{(1-\sigma)x}(G_k(0)-G_k(x))}{\tanh(x/2)}\,dx
=\begin{cases}
\lambda\bigl(F_\sigma(\frac1{\lambda})-F_\sigma(0)\bigr)&\text{if }k=0,\\
\lambda\bigl(F_\sigma(\frac{k+1}{\lambda})-2F_\sigma(\frac{k}{\lambda})+F_\sigma(\frac{k-1}{\lambda})\bigr)&\text{if }k>0
\end{cases}
\]
and
\[
\psi(\sigma-1)+\psi(\sigma)=\begin{cases}
2-4\log{2}-2\gamma&\text{if }\sigma=\frac32,\\
1-2\gamma&\text{if }\sigma=2.
\end{cases}
\]
Thus, provided we restrict to $\sigma\in\{\frac32,2\}$, we can compute the quadratic
form given an implementation of $\Li_2$ and
elementary functions, which are all available in \texttt{Arb} \cite{Arb}.

\subsubsection{Using linear programming}\label{sec:eflp}
In order to uniquely determine $(a_n)$ for $n<M$, we typically build a
system involving $n$ up to a larger threshold $M'$, with the ratio $M'/M$
often exceeding $10$. By leveraging the linear programming approach
described in Section~\ref{sec:LP} we can effectively make use of the
coefficients $a_n$ for $n\in[M,M']$ without determining them uniquely.

More precisely, suppose that we have determined $a_n$ for all $n<M$, as
well as the complete Euler factors at primes $p\mid N$, and we construct
a system of length $M'<M^2$. Then when $g=2$, all unknown coefficients
$a_n$ for $n\le M'$ can be expressed as affine functions of $a_p$ for
$p\in[M,M']$ and $a_{p^2}$ for $p\in\bigl[\sqrt{M},\sqrt{M'}\bigr]$,
where $p$ is a prime not dividing $N$. Similarly, the unknown values
of $c_n(A,B)$ appearing in Proposition~\ref{prop:RS} can be expressed
as affine functions of $a_p$ and $a_{p^2}$, assuming known values for
$c_n(B)$. Thus, given a test function $G$, we can make the difference
between the two sides of Proposition~\ref{prop:RS} the objective function
and ask the LP solver for its minimum value with respect to all of the
known constraints on $(a_n)$.

We begin with the optimal $G$ as described in Section~\ref{sec:G},
assuming that all unknown $a_n$ have their expected values. Once the
LP solver has determined the primal vector $(a_n)$ that minimizes the
objective function (note that this need not be integer valued), we use
that to reoptimize the choice of $G$, which de-emphasizes the
coefficients that deviate significantly from their expected values, and
then call the LP solver again with the new $G$. We are free to repeat this
procedure, choosing $G$ and then $(a_n)$, until it stabilizes; in practice,
a single reoptimization already reaches a fixed point, which is then
optimal, since $G$ is a best response to $(a_n)$ and vice versa.

Since the inequality constraints introduce some error from the truncation
bounds, this method is not as effective as using the full prefix of
length $M'$, but it improves significantly on the result obtained with
only a prefix of length $M$. In this way we were able to remove the
GRH hypothesis from several examples that would have been intractable
otherwise.

\section{Test functions}\label{sec:testfunctions}
In this section we prove the formula for the test
functions $f_k$ for $g=2$ described in \S\ref{sec:intro}, and establish the
results needed to evaluate them rigorously and bound the tails of the
resulting sums.
\begin{proposition}\label{prop:testfunctions}
For $k\ge0$, define
\begin{equation}\label{fkexplicit}
f_k(x)=(-1)^k\sqrt{\frac{4(2k+3)}{(k+1)(k+2)}}\sum_{\nu=0}^k\frac{(k+\nu+2)!}{(\nu+1)!^2(k-\nu)!}
\frac{(-2\pi\sqrt{x})^{\nu+2}}{\nu!}K_\nu\bigl(4\pi\sqrt{x}\bigr)
\end{equation}
and
\[
p_k(s)=\frac1{\Gamma_\C(s)^2}\int_0^\infty f_k(x)x^{s-1}\frac{dx}{x}.
\]
Then $p_k$ is a polynomial of degree $k$ satisfying
$p_k(s)=(-1)^kp_k(2-s)$, and
\[\int_0^\infty f_j(x)f_k(x)\frac{dx}{x}=
\begin{cases}
1&\text{if }j=k,\\
0&\text{if }j\ne k.
\end{cases}
\]
\end{proposition}
\begin{proof}
For convenience we work with the renormalized functions
\begin{align*}
F_k(x)&=\sqrt{\frac{(k+1)(k+2)}{2k+3}}\frac{k!(k+1)!^2}{(2k+2)!}f_k(x)\\
&=(-1)^k\frac{k!(k+1)!^2}{(2k+2)!}\sum_{\nu=0}^k\frac{(k+\nu+2)!}{(\nu+1)!^2(k-\nu)!}
\frac{2(-2\pi\sqrt{x})^{\nu+2}}{\nu!}K_\nu\bigl(4\pi\sqrt{x}\bigr).
\end{align*}
Taking the Mellin transform, we get
\begin{align*}
\tilde{F}_k(s)&=\int_0^\infty F_k(x)x^s\frac{dx}{x}\\
&=(-1)^k\frac{k!(k+1)!^2}{(2k+2)!}
\sum_{\nu=0}^k\frac{(-1)^\nu}{\nu!}\frac{(k+\nu+2)!}{(\nu+1)!^2(k-\nu)!}
(2\pi)^{-2s}\Gamma(s+1)\Gamma(s+\nu+1)\\
&=
(-1)^k\frac{(k+1)!^2(k+2)!}{(2k+2)!}(2\pi)^{-2s}\Gamma(s+1)^2{}_3F_2(-k,k+3,s+1;2,2;1).
\end{align*}

Define
\[
P_k(s)=
(-1)^k\frac{(k+1)!^2(k+2)!}{(2k+2)!}{}_3F_2(-k,k+3,s+1;2,2;1)
\quad\text{and}\quad
Q_k(t)=i^{-k}P_k(it).
\]
Applying \cite[Theorem~22]{Fulmek-Krattenthaler} with $a=b=c=d=1$, we recognize $Q_k(t)$
as a continuous Hahn polynomial, satisfying the recurrence
\[
Q_0(t)=1,\quad Q_1(t)=t,\quad
Q_{k+1}(t) = tQ_k(t)-\frac{k(k+1)^2(k+2)}{4(2k+1)(2k+3)}Q_{k-1}(t)
\quad\text{for }k>0
\]
and the orthogonality relation
\[
\frac1{2\pi}\int_\R Q_j(t)Q_k(t)|\Gamma(1+it)|^4\,dt
=\begin{cases}
\frac{k!(k+1)!^4(k+2)!}{(2k+2)!(2k+3)!}&\text{if }j=k,\\
0&\text{if }j\ne k.
\end{cases}
\]
Applying the recurrence inductively, we see that $Q_k(-t)=(-1)^kQ_k(t)$,
which implies the functional equation for $p_k(s)$.

By Plancherel, we have
\begin{align*}
\int_0^\infty F_j(x)F_k(x)\frac{dx}{x}
&=\frac1{2\pi}\int_\R\tilde{F}_j(it)\overline{\tilde{F}_k(it)}\,dt
=\frac1{2\pi}\int_\R P_j(it)P_k(-it)|\Gamma(1+it)|^4\,dt\\
&=i^{j-k}\frac1{2\pi}\int_\R
Q_j(t)Q_k(t)|\Gamma(1+it)|^4\,dt.
\end{align*}
Rescaling yields the claimed orthonormality of $f_k$.
\end{proof}
Note that $(2\pi\sqrt{x})^{\nu+2}K_\nu\bigl(4\pi\sqrt{x}\bigr)$ can be computed
efficiently for all $\nu$ from the values for $\nu\in\{0,1\}$
using the recurrence
\[
z^{\nu+2}K_\nu(2z) = (\nu-1)z^{\nu+1}K_{\nu-1}(2z)+z^2\cdot z^\nu K_{\nu-2}(2z).
\]
Also, because the signs in \eqref{fkexplicit} alternate, the sum incurs
substantial precision loss that we must compensate for. The summands
can be as large as about $(1+\sqrt{2})^{2k}$, so we should add at least
$2k\log_2(1+\sqrt{2})$ bits of throwaway precision.

To compute $K_0$ and $K_1$ rigorously and efficiently, we use the
following numerical quadrature formulas:
\begin{lemma}\label{lem:quadrature}
Let $\delta,y\in\R_{>0}$, and let $N\in\Z_{>0}$ with
$y\cosh(\delta N)>1$. Set $u=e^{-\pi^2\delta^{-1}}$.
Then
\begin{align*}
&\left|K_0(y)-\left[\frac\delta2\left(e^{-y}
+\frac{e^{-y\cosh(\delta N)}}{e^{\delta y\sinh(\delta N)}-1}\right)
+\delta\sum_{n=1}^N e^{-y\cosh(\delta n)}\right]\right|\\
&\le
\frac\delta2\frac{e^{-y\cosh(\delta N)}}{e^{\delta y\sinh(\delta N)}-1}
+\frac{4u}{y^2}\frac{(2\pi\delta^{-1})^2(1+u)+(3/2)(1-u)^2}{(1-u)^3}
\end{align*}
and
\begin{align*}
&\left|K_1(y)-\left[\frac\delta2\left(e^{-y}
+\frac{\cosh(\delta N)e^{-y\cosh(\delta N)}}
{e^{\delta(y\sinh(\delta N)-\tanh(\delta N))}-1}\right)
+\delta\sum_{n=1}^N\cosh(\delta n)e^{-y\cosh(\delta n)}\right]\right|\\
&\le
\frac\delta2\frac{\cosh(\delta N)e^{-y\cosh(\delta N)}}
{e^{\delta(y\sinh(\delta N)-\tanh(\delta N))}-1}
+\frac{\pi\sqrt2u}{y^2}\frac{(2\pi\delta^{-1})^2(1+u)+(17/8)(1-u)^2}{(1-u)^3}.
\end{align*}
\end{lemma}
\begin{proof}
By \cite[\S3.4, (33)]{Booker-Strombergsson-Then}, for $n\ge1$ we have the integral
representation
\[
2x^n\cos(\pi s/2)K_s(x)
=\int_\R\frac{(-1)^n\cos^{(n)}(x\sinh{t})}{\cosh^n{t}}
P_n(\tanh{t},s)e^{st}\,dt,
\]
where $P_n(\xi,s)$ is a polynomial defined by the recurrence
\[
P_0(\xi,s)=1,
\quad
P_n(\xi,s)=(n\xi-s)P_{n-1}(\xi,s)
+(\xi^2-1)\frac{\partial P_{n-1}}{\partial\xi}(\xi,s).
\]
Differentiating with respect to $x$ and subtracting $n$ times the
representation for $n-1$, we have
\[
2x^n\cos(\pi s/2)K_s'(x)
=\int_\R\frac{(-1)^n\cos^{(n+1)}(x\sinh{t})}{(\cosh{t})^{n-1}}
Q_n(\tanh{t},s)e^{st}\,dt,
\]
where
\[
Q_n(\xi,s)=\xi P_n(\xi,s)-nP_{n-1}(\xi,s).
\]
Taking $s=ir$ for $r\in\R$ and applying Cauchy--Schwarz, we have
\[
(2x^n\cosh(\pi r/2)K_{ir}(x))^2
\le\int_\R\frac{dt}{\cosh^n{t}}
\cdot\int_\R\frac{|P_n(\tanh{t},ir)|^2}{\cosh^n{t}}\,dt
\]
and
\[
(2x^n\cosh(\pi r/2)K_{ir}'(x))^2
\le\int_\R\frac{dt}{\cosh^{n-1}{t}}
\cdot\int_\R\frac{|Q_n(\tanh{t},ir)|^2}{\cosh^{n-1}{t}}\,dt.
\]

We can evaluate the integrals on the right-hand side using
\cite[3.512(2)]{Gradshteyn-Ryzhik}:
\[
\int_\R\frac{\tanh^j{t}}{\cosh^k{t}}\,dt
=B\!\left(\frac{j+1}{2},\frac{k}{2}\right)
=\frac{\Gamma(\frac{j+1}{2})\Gamma(\frac{k}{2})}{\Gamma(\frac{j+k+1}{2})}
\quad\text{for }j\in2\Z_{\ge0},\;k\in\Z_{>0}.
\]
Taking $n=2$ in the above, we obtain
\[
|x^2K_{ir}(x)|\le
\sqrt{r^4+3r^2+4/5}\sech(\pi r/2)
\le(2r^2+3)e^{-\pi|r|/2}
\]
and
\[
\left|x^2K_{ir}'(x)\right|
\le\frac{\pi}{2\sqrt2}\sqrt{r^4+(17/4)r^2+9/8}\sech(\pi r/2)
\le\frac{\pi\sqrt2}{16}(8r^2+17)e^{-\pi|r|/2}.
\]

Next recall the integral representations
\[
K_{ir}(y)=\frac12\int_\R e^{-y\cosh{t}-irt}\,dt
\quad\text{and}\quad
-K_{ir}'(y)=\frac12\int_\R(\cosh{t})e^{-y\cosh{t}-irt}\,dt.
\]
By Poisson summation, we have
\[
K_0(y) = \frac12\delta e^{-y}
+\delta\sum_{n=1}^\infty e^{-y\cosh(\delta n)}
-2\sum_{m=1}^\infty K_{2\pi i\delta^{-1}m}(y)
\]
and
\[
K_1(y) = -K_0'(y) = \frac12\delta e^{-y}
+\delta\sum_{n=1}^\infty\cosh(\delta n)e^{-y\cosh(\delta n)}
+2\sum_{m=1}^\infty K_{2\pi i\delta^{-1}m}'(y).
\]

Define $f_0(x)=y\cosh{x}$ and $f_1(x)=y\cosh{x}-\log\cosh{x}$.
Since $y\cosh(\delta N)>1$, for $x\ge\delta N$ we have
\[
f_0'(x) = y\sinh{x} > 0,\quad
f_1'(x) = y\sinh{x}-\tanh{x} = (\tanh{x})(y\cosh{x}-1) > 0
\]
and
\[
f_0''(x) = y\cosh{x} > 0,\quad
f_1''(x) = y\cosh{x}-\sech^2{x} = y\cosh{x}-1 + \tanh^2{x} > 0,
\]
so by the mean value theorem,
\[
f_i(n\delta)-f_i(N\delta)\ge\delta(n-N)f_i'(N\delta)
\quad\text{for }i\in\{0,1\},\,n\ge N.
\]
Hence
\[
0\le\sum_{n=N+1}^\infty e^{-y\cosh(\delta n)}
\le e^{-y\cosh(\delta N)}
\sum_{h=1}^\infty e^{-\delta f_0'(\delta N)h}
=\frac{e^{-y\cosh(\delta N)}}
{e^{\delta y\sinh(\delta N)}-1}
\]
and
\[
0\le\sum_{n=N+1}^\infty\cosh(\delta n)e^{-y\cosh(\delta n)}
\le\cosh(\delta N)e^{-y\cosh(\delta N)}
\sum_{h=1}^\infty e^{-\delta f_1'(\delta N)h}
=\frac{\cosh(\delta N)e^{-y\cosh(\delta N)}}
{e^{\delta(y\sinh(\delta N)-\tanh(\delta N))}-1}.
\]
Applying the identities
\[
\sum_{m=1}^\infty u^m = \frac{u}{1-u}\quad\text{and}\quad
\sum_{m=1}^\infty m^2u^m = \frac{u(1+u)}{(1-u)^3}
\]
with $u=e^{-\pi^2\delta^{-1}}$, we have
\begin{align*}
\left|2\sum_{m=1}^\infty K_{2\pi i\delta^{-1}m}(y)\right|
&\le\frac{4}{y^2}
\sum_{m=1}^\infty((2\pi\delta^{-1}m)^2+3/2)u^m\\
&=\frac{4u}{y^2}\frac{(2\pi\delta^{-1})^2(1+u)+(3/2)(1-u)^2}{(1-u)^3}
\end{align*}
and
\begin{align*}
\left|2\sum_{m=1}^\infty K_{2\pi i\delta^{-1}m}'(y)\right|
&\le\frac{\pi\sqrt2}{y^2}
\sum_{m=1}^\infty((2\pi\delta^{-1}m)^2+17/8)u^m\\
&=\frac{\pi\sqrt2u}{y^2}\frac{(2\pi\delta^{-1})^2(1+u)+(17/8)(1-u)^2}{(1-u)^3}.
\end{align*}
\end{proof}

\subsection{Tail estimates}\label{sec:bounds}
For any sequence $(a_n)$ and Dirichlet character $\chi\pmod{q}$, we have
\begin{equation}\label{truncationbound}
\left|\sum_{n=M+1}^\infty\frac{a_n\chi(n)}{n}f_k\!\left(\frac{n}{x}\right)\right|
\le\left(\sup_n\frac{|a_n\chi(n)|}{n}\right)
x\int_{M/x}^\infty f_k(u)\,du,
\end{equation}
provided that $f_k'(u)<0$ for $u>M/x$.

When $a_n$ are the coefficients of an abelian surface $L$-function,
we have
\[
\frac{|a_n\chi(n)|}{n}\le\frac{d_4(n)}{\sqrt{n}}
=\prod_{p^r\parallel n}\binom{r+3}{3}p^{-r/2}
\le\frac{22400}{3\sqrt{2002}}=166.876\ldots,
\]
with equality in the last inequality for $n=259459200$. To see this note that
$\binom{r+3}{3}p^{-r/2}\le 1$ for all primes $p>13$ and all $r\ge0$,
and a straightforward calculation shows that for $p=2,3,5,7,11,13$ this
holds for $r\ge23,11,6,4,2,2$, respectively; one then takes the maximum
over all $n\mid 2^{22}3^{10}5^5 7^3 11^1 13^1$.

We can sharpen this bound by enumerating all possible
$L$-polynomials for $p\le13$ and computing the corresponding values of
$a_n$; one finds that
\[
\sup_n\frac{|a_n\chi(n)|}{n}\le\frac{1792}{143},
\]
which is tight for $n=90090$. Moreover, we have
\[
\sup_n\frac{|a_n\chi(n)|}{n}
\le\prod_{\substack{p\le13\\p\nmid q}}\begin{cases}
1&\text{if }|a_p|\le p,\\
7/3&\text{if }p=3\text{ and }|a_p|=6,\\
|a_p|/p&\text{otherwise},
\end{cases}
\]
which gives a sharper estimate when some nontrivial information is known
about $|a_p|$ for primes $p\le13$.

We compute the integral on the right-hand side of
\eqref{truncationbound} using \eqref{fkexplicit} and the identity
\[
\int_y^\infty(2\pi\sqrt{u})^{\nu+2}K_\nu\bigl(4\pi\sqrt{u}\bigr)\,du
=\frac1{4\pi^2}\left(\bigl(2\pi\sqrt{y}\bigr)^{\nu+3}K_{\nu+1}\bigl(4\pi\sqrt{y}\bigr)
+ \bigl(2\pi\sqrt{y}\bigr)^{\nu+2}K_{\nu+2}\bigl(4\pi\sqrt{y}\bigr)\right).
\]
We also need to know the point beyond which $f_k$ is monotonically
decreasing.  Empirically the largest critical point of $f_k$ is near
$(k/(2\pi))^2$. Lacking a proof of this in general, we make do
with a computational verification for all cases that we will need
in practice:
\begin{lemma}\label{lem:decreasing}
For $k\le1000$, $f_k(x)$ is decreasing for $x>(\frac{k+1}{2\pi})^2$.
\end{lemma}
\begin{proof}
Defining
\[
h_k(x)=-\left(\frac{x}{2\pi(k+1)(k+2)(2k+3)}\right)^{\frac12}
e^x\frac{d}{dx}f_k\!\left(\left(\frac{x}{4\pi}\right)^2\right),
\]
the lemma is equivalent to the assertion that $h_k(x)>0$ for $x>2(k+1)$.
Using the identity
\begin{align*}
-\frac{d}{dx}\left(\left(\frac{x}{2}\right)^{\nu+2}K_\nu(x)\right)
=\left(\frac{x}{2}\right)^{\nu+2}K_{\nu+1}(x)
-(\nu+1)\left(\frac{x}{2}\right)^{\nu+1}K_\nu(x),
\end{align*}
we have
\begin{align*}
&h_k(x)=\frac{(-1)^k}{(k+1)(k+2)}\sum_{\nu=0}^k\frac{(-1)^\nu(k+\nu+2)!}{\nu!(\nu+1)!^2(k-\nu)!}
\sqrt{\frac{2x}{\pi}}e^x\\
&\hphantom{h_k(x)=\frac{(-1)^k}{(k+1)(k+2)}\sum_{\nu=0}^k}
\cdot\left(\left(\frac{x}{2}\right)^{\nu+2}K_{\nu+1}(x)
-(\nu+1)\left(\frac{x}{2}\right)^{\nu+1}K_\nu(x)\right)\\
&=\sum_{\nu=0}^{k+1}
\frac{(-1)^{k+1-\nu}(k+\nu+1)!}{\nu!^2(\nu+1)!(k+1-\nu)!}
\frac{\nu(\nu+1)+(k+1-\nu)(k+\nu+2)}{(k+1)(k+2)}
\left(\frac{x}{2}\right)^{\nu+1}
\sqrt{\frac{2x}{\pi}}e^xK_\nu(x)\\
&=\sum_{\nu=0}^{k+1}
\frac{(-1)^{k+1-\nu}(k+\nu+1)!}{\nu!^2(\nu+1)!(k+1-\nu)!}
\left(\frac{x}{2}\right)^{\nu+1}
\sqrt{\frac{2x}{\pi}}e^xK_\nu(x).
\end{align*}

Next, by \cite[\S10.40]{DLMF}, for $n\ge\nu$ we have
\[
(-1)^{n+1-\nu}\left(\sqrt{\frac{2x}{\pi}} e^x K_\nu(x)
- \sum_{j=0}^n\frac{a_j(\nu)}{x^j}\right) \ge 0,
\quad\text{where }a_j(\nu)=\prod_{i=1}^j\frac{(2\nu)^2-(2i-1)^2}{8i}.
\]
Hence if $n\ge\nu$ satisfies $n\equiv k\bmod2$ then
\[
(-1)^{k+1-\nu}\sqrt{\frac{2x}{\pi}}e^xK_\nu(x)
\ge(-1)^{k+1-\nu}\sum_{j=0}^n\frac{a_j(\nu)}{x^j}.
\]
Choosing the minimum value $n=2\lceil\frac{\nu+k}{2}\rceil-k$, we obtain
\[
h_k(x)\ge P_k(x)\coloneqq\sum_{\nu=0}^{k+1}
\frac{(-1)^{k+1-\nu}(k+\nu+1)!}{\nu!^2(\nu+1)!(k+1-\nu)!2^{\nu+1}}
\sum_{j=0}^{2\lceil\frac{\nu+k}{2}\rceil-k}
a_j(\nu)x^{\nu+1-j}.
\]

Note that $P_k$ is a polynomial of degree $k+2$ with leading
coefficient $\frac{(2k+2)!}{(k+1)!^2(k+2)!2^{k+2}}$, so it is positive for
sufficiently large $x$. To complete the proof, we use \texttt{PARI} \cite{PARI}
to compute $P_k(x+2k+2)$ for $k\le1000$ and verify that all of its
coefficients are nonnegative.
\end{proof}

\section{Linear programming and lattice-point enumeration}\label{sec:LPandLLL}
Let $A/\Q$ be a modular abelian surface with $L$-function
$L(A,s)=\sum_{n=1}^\infty a_nn^{-s}$, conductor $N$, and local root numbers
$\epsilon_p\in\{\pm1\}$ for primes $p\mid N$. Let $\chi$ be a primitive
Dirichlet character of conductor $q$ such that
we can write $N=N_1N_2$ with $N_1\mid q$, $(N_2,q)=1$.
Then as shown in Proposition~\ref{prop:twistedFE}, the complete twisted $L$-function
$\Lambda(A\times\chi,s)$ satisfies a functional equation with
conductor $N_{A\times\chi}=N_2q^4$ and root number
$\epsilon_{A\times\chi}=\chi(N_2)\tau(\chi)^4q^{-2}\prod_{p\mid N_2}\epsilon_p$.
For $k\ge0$ define
\[
S(k,\chi)=\frac1{\sqrt{(-1)^k\epsilon_{A\times\chi}}}
\sum_{n=1}^\infty\frac{a_n\chi(n)}{n}f_k\!\left(\frac{n}{\sqrt{N_{A\times\chi}}}\right).
\]
Then by Mellin inversion and Proposition~\ref{prop:testfunctions}, we have
$\Im S(k,\chi)=0$.
For each unordered pair $\{\chi,\overline{\chi}\}$ of complex characters, this gives
one nontrivial linear constraint on $a_n$ for each $k$, while for each
real character we get one constraint for every other value of $k$.

For $M\in\N$, let
\[
S_{\le M}(k,\chi)=\frac1{\sqrt{(-1)^k\epsilon_{A\times\chi}}}
\sum_{n=1}^M\frac{a_n\chi(n)}{n}f_k\!\left(\frac{n}{\sqrt{N_{A\times\chi}}}\right)
\]
denote the truncation of the series at $M$,
and let $S_{>M}(k,\chi)=S(k,\chi)-S_{\le M}(k,\chi)$ denote the tail.
We then have
\[
\Im S_{\le M}(k,\chi) = -\Im S_{>M}(k,\chi).
\]
Let $E_M(k,\chi)$ be a bounding interval for $-\Im S_{>M}(k,\chi)$. Then for
any set $X$ of pairs $(k,\chi)$ and
any real constants $\lambda(k,\chi)$ for $(k,\chi)\in X$, we have
\[
\sum_{n=1}^M a_n
\sum_{(k,\chi)\in X}\lambda(k,\chi)
\Im\left(\frac{\chi(n)}{\sqrt{(-1)^k\epsilon_{A\times\chi}}}\right)
\frac1n
f_k\!\left(\frac{n}{\sqrt{N_{A\times\chi}}}\right)
\in\sum_{(k,\chi)\in X}\lambda(k,\chi)E_M(k,\chi).
\]
We can then use the explicit tail bounds of \S\ref{sec:bounds} on the right-hand side that do not depend
on the $a_n$ to obtain a testable condition that allows us to rule
out $a_1,\ldots,a_M$ as the first $M$ Dirichlet coefficients of the
$L$-function of a modular abelian surface.

Suppose at some point in the recursion we are trying to constrain the
value of $a_q$ for some prime power $q\le M$.
Let $\calS$ denote the set of natural numbers $s\le M$ for which $a_s$
has been determined (or a value for it assumed), and let
\[
\calR=\bigl\{r\le M:p^{v_p(r)}\notin\calS
\text{ for all primes }p\mid r\bigr\}.
\]
Both sets contain $1$, and every natural number $n\le M$ can be written
uniquely as $n=rs$ with $r\in\calR$, $s\in\calS$, and
$(r,s)=1$. Hence we have
\[
\sum_{r\in\calR}a_r\sum_{\substack{s\in\calS\\s\le M/r\\(r,s)=1}}a_s
\sum_{(k,\chi)\in X}\lambda(k,\chi)
\Im\left(\frac{\chi(rs)}{\sqrt{(-1)^k\epsilon_{A\times\chi}}}\right)
\frac1{rs}f_k\!\left(\frac{rs}{\sqrt{N_{A\times\chi}}}\right)
\in\sum_{(k,\chi)\in X}\lambda(k,\chi)E_M(k,\chi).
\]

Fix a choice of $X$ and $\lambda(k,\chi)$, and define
$E\coloneqq\sum_{(k,\chi)\in X}\lambda(k,\chi)E_M(k,\chi)$ and
\[
c_r(k,\chi)\coloneqq\sum_{\substack{s\in\calS\\s\le M/r\\(r,s)=1}}a_s
\Im\left(\frac{\chi(rs)}{\sqrt{(-1)^k\epsilon_{A\times\chi}}}\right)
\frac1{rs}f_k\!\left(\frac{rs}{\sqrt{N_{A\times\chi}}}\right),
\quad\text{and}\quad
c_r\coloneqq\sum_{(k,\chi)\in X}\lambda(k,\chi)c_r(k,\chi).
\]
For $r\in\calR$ let $A_r$ denote
an interval known to contain $a_r$; these may be obtained using
$A_1=[1,1]$ and the bound $|a_r|\le \lfloor d_4(r)\sqrt{r}\rfloor$,
or by enumerating all possible $L$-polynomials for primes $p\mid r$,
with suitable restrictions on $L_p(T)$ consistent with Proposition~\ref{prop:swan}
and the known values of $a_s$ for $s\in\calS$.
Define
\[
\calR(q)=\bigl\{r\in\calR:q\mid r,\;(r/q,q)=1\bigr\}.
\]
By multiplicativity we have $a_r=a_qa_{r/q}$ for $r\in\calR(q)$.
Thus,
\[
a_q\sum_{r\in\calR(q)}c_ra_{r/q}
+\sum_{r\in\calR\setminus\calR(q)}c_ra_r
\in E,
\]
so that
\begin{equation}\label{aqinterval}
a_q\in
\frac{E-\sum_{r\in\calR\setminus\calR(q)}c_rA_r}
{\sum_{r\in\calR(q)}c_rA_{r/q}}
\cap A_q.
\end{equation}
If the interval for $a_q$ does not contain any integers then the values
of $a_s$ we fixed for $s\in\calS$ cannot correspond to the Dirichlet
coefficients of $L(A,s)$ for any modular abelian surface with the given
conductor and local root numbers.

\subsection{Linear programming}\label{sec:LP}
We can approach the above via linear programming as follows.
Write $E_M(k,\chi)=[u(k,\chi),v(k,\chi)]$ and $A_r=[\alpha_r,\beta_r]$ for $r\in\calR$.
We impose the variable bounds
\[
\alpha_r\le a_r\le\beta_r
\quad\text{for all }r\in\calR,
\]
and the general linear inequality constraints
\begin{equation}\label{mainsystem}
u(k,\chi)\le\sum_{r\in\calR}c_r(k,\chi)a_r\le v(k,\chi)
\quad\text{for all pairs }k,\chi.
\end{equation}
We find the min/max values of $a_q$ with respect to these constraints
using a simplex solver, and ask it for the optimal dual vector,
$(\lambda(k,\chi))_{(k,\chi)\in X}$. We then plug the min and max dual
vectors into the method above, and take the intersection of the resulting
intervals.

Note that the simplex solver can work with hardware floating point
arithmetic, provided we use the dual simplex method and verify its
results after the fact in interval arithmetic. However, because our
systems are ill conditioned, the optimal coefficients $\lambda(k,\chi)$
are often large, and we need higher than double precision in many cases to
obtain correct results. This is a use case that is unfortunately not well
supported by existing solvers. Our solution was to modify the open-source
implementation \texttt{GLPK} \cite{GLPK} to add support for extended
precision, specifically x86 \texttt{long double} and the \texttt{dd\_real}
and \texttt{qd\_real} types from \texttt{libqd} \cite{libqd}.

\subsection{Lattice-point enumeration}\label{sec:LLL}
With the notation of the previous section, we renumber the variables
and constraints as follows. Write
\[
\calR\setminus\{1\}=\{r_1,\ldots,r_n\},
\quad\text{where }r_1<\cdots<r_n,
\]
\[
X = \{(k_1,\chi_1),\ldots,(k_m,\chi_m)\}
\]
and
\[
I_i = A_{r_i},\quad
J_j = [u(k_j,\chi_j),v(k_j,\chi_j)]-c_1(k_j,\chi_j),\quad
C_{ji} = c_{r_i}(k_j,\chi_j)\quad
\text{for }1\le i\le n,\;1\le j\le m.
\]
Then, writing $C=(C_{ji})\in\R^{m\times n}$, \eqref{mainsystem} can be expressed in matrix
form as
\begin{equation}\label{matrixform}
C\begin{pmatrix}
a_{r_1}\\
\vdots\\
a_{r_n}
\end{pmatrix}
\in
\begin{pmatrix}
J_1\\
\vdots\\
J_m
\end{pmatrix}.
\end{equation}

Next we choose a large scale factor $Z\in\N$ ($Z=2^{20}$ in our implementation)
and a positive integer $l\le n$, and consider the $(l+m)\times(n+m)$ real matrix
\[
B\coloneqq
\begin{pmatrix}
Z|I_1|      &             &        &             &        &             &       &       &        &      \\
            & Z|I_2|      &        &             &        &             &       &       &        &      \\
            &             & \ddots &             &        &             &       &       &        &      \\
            &             &        & Z|I_l|      &        &             &       &       &        &      \\
C_{11}|I_1| & C_{12}|I_2| & \cdots & C_{1l}|I_l| & \cdots & C_{1n}|I_n| & |J_1| &       &        &      \\
C_{21}|I_1| & C_{22}|I_2| & \cdots & C_{2l}|I_l| & \cdots & C_{2n}|I_n| &       & |J_2| &        &      \\
\vdots      & \vdots      &        & \vdots      &        & \vdots      &       &       & \ddots &      \\
C_{m1}|I_1| & C_{m2}|I_2| & \cdots & C_{ml}|I_l| & \cdots & C_{mn}|I_n| &       &       &        & |J_m|
\end{pmatrix}.
\]
We apply the LLL algorithm to find a matrix $T\in\Z^{(l+m)\times(l+m)}$ such
that $L\coloneqq TB$ has rows that are close to orthogonal and have small
Euclidean norm.

Next we choose an $l\times l$ submatrix $U$ of $T$ as follows. We consider
rows of $T$ that contain a nonzero entry in both their first $l$
and last $m$ columns, and we sort them by $\ell^1$ norm of the corresponding
row of $L$. Going through them in this order, we greedily select rows
whose first $l$ entries are linearly independent modulo the prime
$2^{61}-1$ of those already selected, until we have $l$ of them.
Let $\widetilde{T}\in\Z^{l\times(l+m)}$ be the resulting submatrix of $T$, and
write $\widetilde{T}=\begin{pmatrix}U&S\end{pmatrix}$,
where $U\in\Z^{l\times l}$ and $S\in\Z^{l\times m}$; by construction,
$U$ is invertible modulo $2^{61}-1$.
If there are fewer than $l$ suitable rows then we reduce $l$ and try again.

Suppose now that we succeed in finding $U$ as described above, and
set $\widetilde{C}=Z^{-1}SC\in\R^{l\times n}$.
Multiplying \eqref{matrixform} by $Z^{-1}S$, we have
\[
\widetilde{C}\begin{pmatrix}
a_{r_1}\\
\vdots\\
a_{r_n}
\end{pmatrix}
\in
Z^{-1}S
\begin{pmatrix}
J_1\\
\vdots\\
J_m
\end{pmatrix}.
\]
Let $V=\begin{pmatrix}U&0\end{pmatrix}\in\Z^{l\times n}$.
Then, since $-V=\widetilde{C}-\bigl(V+\widetilde{C}\bigr)$, we have
\begin{align*}
-U\begin{pmatrix}
a_{r_1}\\
\vdots\\
a_{r_l}
\end{pmatrix}
=-V\begin{pmatrix}
a_{r_1}\\
\vdots\\
a_{r_n}
\end{pmatrix}
&\in
Z^{-1}S\begin{pmatrix}
J_1\\
\vdots\\
J_m
\end{pmatrix}
-\bigl(V+\widetilde{C}\bigr)\begin{pmatrix}
I_1\\
\vdots\\
I_n
\end{pmatrix}\\
&=Z^{-1}\left[
S\begin{pmatrix}
J_1\\
\vdots\\
J_m
\end{pmatrix}
-(VZ+SC)\begin{pmatrix}
I_1\\
\vdots\\
I_n
\end{pmatrix}
\right].
\end{align*}
The right-hand side is a column vector of intervals, describing a box with side
lengths equal to $Z^{-1}$ times the $\ell^1$ norms of the selected rows of $L$.
By our construction, we expect these lengths to be small, and hence the box
should contain a small number of integer points.
We enumerate the set of all integer points and map them back to values of
$a_{r_1},\ldots,a_{r_l}$ by applying $-U^{-1}$, computed modulo $2^{61}-1$.
Since the possible values of each $a_{r_i}$ are integers much smaller than
$2^{61}$, it suffices to compare residues; we discard any point whose image
does not match one of the possible values allowed by the $L$-factor tree.

\subsection{Performance}
Our implementation is based on \texttt{GLPK} \cite{GLPK} and
\texttt{fplll} \cite{fplll}.
We found that the linear programming approach is more effective in the
early stages of the algorithm, and does the best job of pruning branches
as early as possible. Once the algorithm converges on a unique prefix,
we found the LLL-based approach to be preferable, since it is much faster
and is capable of extending the prefix by several coefficients in one go.

\subsection{Example}\label{sec:examples}
We illustrate the algorithm with the smallest conductor of a generic
abelian surface, $N=249=3\cdot83$, and local root numbers
$\epsilon_3=\epsilon_{83}=-1$, so that $\epsilon=+1$. To keep the example
small we truncate at $M=64$. With this truncation our implementation
selects just five constraints: $\chi=1$ with $k\in\{1,3,5,7\}$ (since
$\epsilon=+1$, only odd $k$ give nontrivial relations for the trivial
character), and $\chi=\chi_{-3}$, the quadratic character of conductor $3$,
with $k=1$. They are shown in Table~\ref{tab:249}, where we have moved
the contribution of $a_1=1$ to the right-hand side and scaled each row so
that its largest coefficient has absolute value $1$.

\begin{table}[!b]
\centering
\footnotesize
\setlength{\tabcolsep}{4pt}
\begin{tabular}{rr|rrrrrrrcr|r}
\toprule
$q$ & $k$ & $a_2$ & $a_3$ & $a_4$ & $a_5$ & $a_6$ & $a_7$ & $a_8$ & $\cdots$ & $a_{64}$ & interval\\
\midrule
$1$ & $1$ & $1$ & $0.446$ & $0.216$ & $0.112$ & $0.0613$ & $0.0349$ & $0.0206$ & $\cdots$ & $3.10\times10^{-9}$ & $-2.42\pm9.00\times10^{-6}$\\
$1$ & $3$ & $-0.226$ & $0.853$ & $1$ & $0.862$ & $0.674$ & $0.506$ & $0.373$ & $\cdots$ & $8.56\times10^{-7}$ & $2.85\pm2.76\times10^{-3}$\\
$1$ & $5$ & $0.854$ & $-0.864$ & $-1$ & $-0.572$ & $-0.112$ & $0.223$ & $0.421$ & $\cdots$ & $5.80\times10^{-5}$ & $-1.75\pm0.212$\\
$1$ & $7$ & $-1$ & $0.153$ & $0.570$ & $0.366$ & $0.0354$ & $-0.202$ & $-0.308$ & $\cdots$ & $8.59\times10^{-4}$ & $-1.09\pm3.70$\\
$3$ & $1$ & $-0.891$ & $0$ & $1$ & $-0.866$ & $0$ & $0.618$ & $-0.520$ & $\cdots$ & $9.62\times10^{-4}$ & $0.748\pm5.86$\\
\bottomrule
\end{tabular}
\caption{The five constraints on $a_2,\ldots,a_{64}$ for $N=249$,
$\epsilon_3=\epsilon_{83}=-1$, and $M=64$. Each row asserts that
$\sum_{n=2}^{64}c_na_n$ lies in the given interval.}\label{tab:249}
\end{table}

Enumerating the possible $L$-polynomials at $2$ shows that $a_2\in[-4,4]$.
Maximizing $a_2$ subject to the constraints in Table~\ref{tab:249}
and the bounds $A_r$ on the remaining coefficients, the simplex solver returns
the dual vector
\[
(\lambda(k,\chi))=(0.969,-0.0859,0.0124,-0.00332,0.0027).
\]
We do not need to know that this is exactly optimal, or even computed correctly;
taking this linear combination of the constraints and evaluating it in interval
arithmetic with worst-case bounds on $a_3,\ldots,a_{64}$ proves that
$a_2\le-0.929$. Since $a_2$ is an integer, we conclude that
$a_2\in\{-4,-3,-2,-1\}$, eliminating five of the nine possibilities.
(Minimizing $a_2$ yields nothing new in this example.)

Next we branch on the value of $a_2$. In each branch we substitute
$a_{2n}=a_2a_n$ for odd $n$, and either fix or constrain the coefficients
$a_{2^j}$ using the possible $L$-polynomials at $2$ with the given value
of $a_2$. For instance, $a_2=-4$ determines $L_2(T)$ completely, and with it
$a_4,a_8,\ldots,a_{64}$; in that branch the dual vectors for maximizing
and minimizing $a_3$ prove that $a_3\in[0.264,2.41]$, so $a_3\in\{1,2\}$.
Similarly, we find that $a_3\in\{-1,0,1\}$ when $a_2=-3$, and
$a_3\in\{-2,-1\}$ when $a_2=-2$. When $a_2=-1$ we obtain $a_3\le-2.44$;
however, since $3\parallel N$ and $\epsilon_3=-1$, the possible
$L$-polynomials at $3$ force $a_3\ge-2$, so this branch is pruned.

\begin{figure}
\centering
\begin{tikzpicture}[every node/.style={inner sep=0pt,outer sep=2.5pt,font=\small,text height=1.6ex,text depth=0.25ex},live/.style={},dead/.style={text=red},line width=0.4pt]
\node at (0.000,0.500) {$a_{1}$};
\node at (1.150,0.500) {$a_{2}$};
\node at (2.300,0.500) {$a_{3}$};
\node at (3.450,0.500) {$a_{4}$};
\node at (4.600,0.500) {$a_{5}$};
\node at (5.750,0.500) {$a_{6}$};
\node at (6.900,0.500) {$a_{7}$};
\node at (8.050,0.500) {$a_{8}$};
\node at (9.200,0.500) {$a_{9}$};
\node at (10.350,0.500) {$a_{10}$};
\node[live] (n0) at (0.000,-3.125) {$1$};
\node[live] (n1) at (1.150,-0.250) {$-4$};
\node[live] (n2) at (2.300,0.000) {$1$};
\node[dead] (n3) at (3.450,0.000) {$8$};
\node[live] (n4) at (2.300,-0.500) {$2$};
\node[live] (n5) at (3.450,-0.500) {$8$};
\node[live] (n6) at (4.600,-0.500) {$-5$};
\node[dead] (n7) at (5.750,-0.500) {$-8$};
\node[live] (n8) at (1.150,-1.750) {$-3$};
\node[dead] (n9) at (2.300,-1.000) {$-1$};
\node[live] (n10) at (2.300,-1.750) {$0$};
\node[live] (n11) at (3.450,-1.500) {$3$};
\node[live] (n12) at (4.600,-1.500) {$1$};
\node[dead] (n13) at (5.750,-1.500) {$0$};
\node[live] (n14) at (3.450,-2.000) {$4$};
\node[live] (n15) at (4.600,-2.000) {$-2$};
\node[dead] (n16) at (5.750,-2.000) {$0$};
\node[live] (n17) at (2.300,-2.500) {$1$};
\node[dead] (n18) at (3.450,-2.500) {$3$};
\node[live] (n19) at (1.150,-4.500) {$-2$};
\node[live] (n20) at (2.300,-3.750) {$-2$};
\node[dead] (n21) at (3.450,-3.000) {$-1$};
\node[live] (n22) at (3.450,-3.500) {$0$};
\node[live] (n23) at (4.600,-3.500) {$3$};
\node[dead] (n24) at (5.750,-3.500) {$4$};
\node[live] (n25) at (3.450,-4.000) {$1$};
\node[live] (n26) at (4.600,-4.000) {$0$};
\node[live] (n27) at (5.750,-4.000) {$4$};
\node[live] (n28) at (6.900,-4.000) {$-1$};
\node[live] (n29) at (8.050,-4.000) {$0$};
\node[live] (n30) at (9.200,-4.000) {$4$};
\node[live] (n31) at (10.350,-4.000) {$0$};
\node[live] (n32) at (3.450,-4.500) {$2$};
\node[live] (n33) at (4.600,-4.500) {$-3$};
\node[dead] (n34) at (5.750,-4.500) {$4$};
\node[live] (n35) at (2.300,-5.250) {$-1$};
\node[dead] (n36) at (3.450,-5.000) {$0$};
\node[live] (n37) at (3.450,-5.500) {$-1$};
\node[live] (n38) at (4.600,-5.500) {$-2$};
\node[dead] (n39) at (5.750,-5.500) {$2$};
\node[dead] (n40) at (1.150,-6.000) {$-1$};
\draw (n2.east) -- (n3.west);
\draw (n6.east) -- (n7.west);
\draw (n5.east) -- (n6.west);
\draw (n4.east) -- (n5.west);
\draw (n1.east) -- (n2.west);
\draw (n1.east) -- (n4.west);
\draw (n12.east) -- (n13.west);
\draw (n11.east) -- (n12.west);
\draw (n15.east) -- (n16.west);
\draw (n14.east) -- (n15.west);
\draw (n10.east) -- (n11.west);
\draw (n10.east) -- (n14.west);
\draw (n17.east) -- (n18.west);
\draw (n8.east) -- (n9.west);
\draw (n8.east) -- (n10.west);
\draw (n8.east) -- (n17.west);
\draw (n23.east) -- (n24.west);
\draw (n22.east) -- (n23.west);
\draw (n30.east) -- (n31.west);
\draw (n29.east) -- (n30.west);
\draw (n28.east) -- (n29.west);
\draw (n27.east) -- (n28.west);
\draw (n26.east) -- (n27.west);
\draw (n25.east) -- (n26.west);
\draw (n33.east) -- (n34.west);
\draw (n32.east) -- (n33.west);
\draw (n20.east) -- (n21.west);
\draw (n20.east) -- (n22.west);
\draw (n20.east) -- (n25.west);
\draw (n20.east) -- (n32.west);
\draw (n38.east) -- (n39.west);
\draw (n37.east) -- (n38.west);
\draw (n35.east) -- (n36.west);
\draw (n35.east) -- (n37.west);
\draw (n19.east) -- (n20.west);
\draw (n19.east) -- (n35.west);
\draw (n0.east) -- (n1.west);
\draw (n0.east) -- (n8.west);
\draw (n0.east) -- (n19.west);
\draw (n0.east) -- (n40.west);
\node (dots) at (11.500,-4.000) {$\cdots$};
\draw (n31.east) -- (dots.west);
\end{tikzpicture}
 \caption{The search tree for $N=249$, $\epsilon_3=\epsilon_{83}=-1$,
$M=64$. The nodes at depth $n$ are the possible values of $a_n$, and
red nodes are those that cannot be extended.}\label{fig:tree249}
\end{figure}
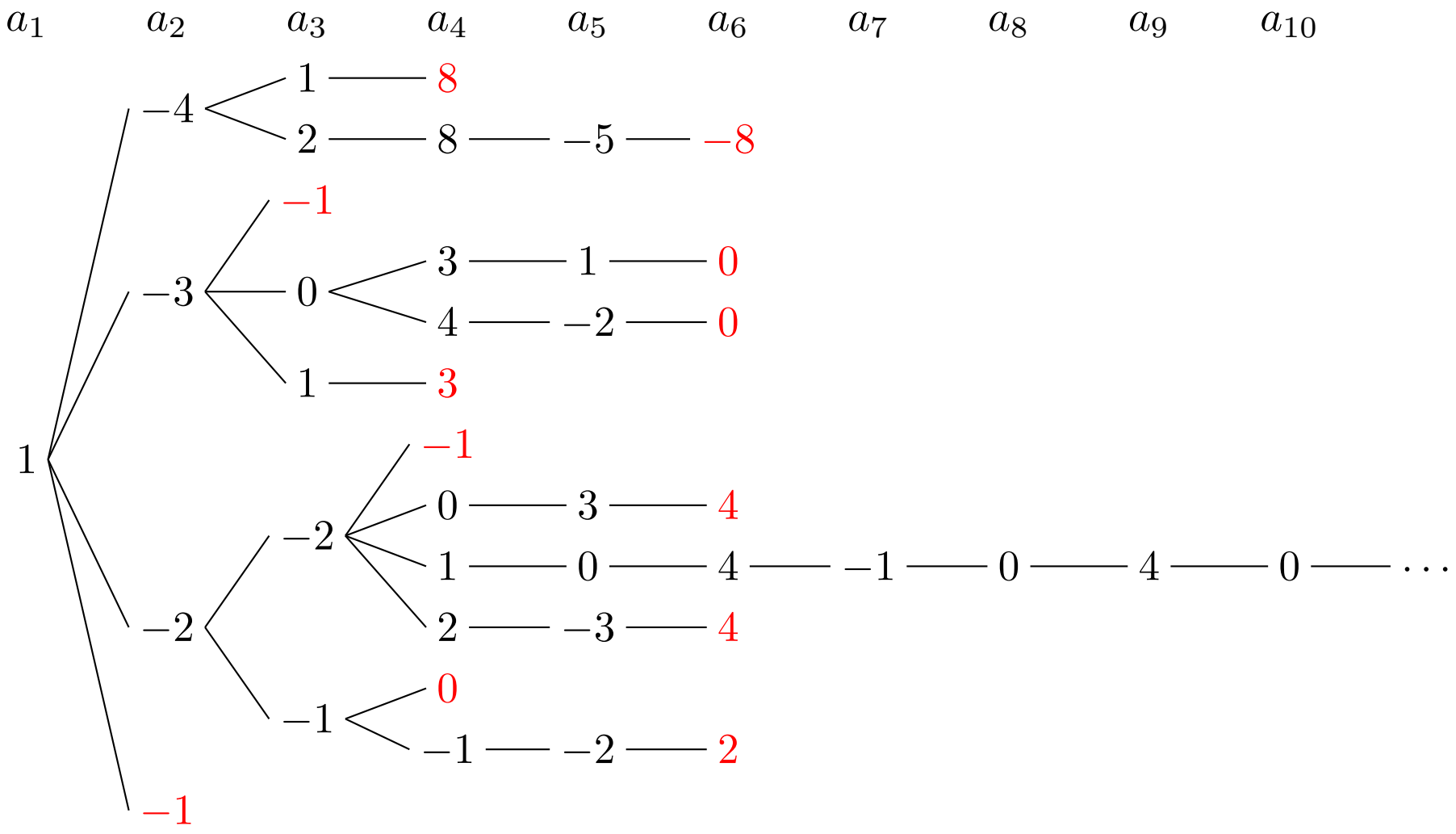

Continuing in this way, we find that there are $7$ possibilities for
$(a_1,a_2,a_3)$, $11$ for $(a_1,\ldots,a_4)$, $7$ for $(a_1,\ldots,a_5)$,
and just one for $(a_1,\ldots,a_7)$; see Figure~\ref{fig:tree249}. (Note
that $a_6=a_2a_3$ is determined by its ancestors.) The surviving
branch determines $a_8$, $a_9$ and $a_{10}$ as well, and we conclude that
\[
(a_1,\ldots,a_{10})=(1,-2,-2,1,0,4,-1,0,4,0)
\]
for any modular abelian surface of conductor $249$ with
$\epsilon_3=\epsilon_{83}=-1$. The entire search visits $29$ nodes (not
counting the nodes in Figure~\ref{fig:tree249} whose values are forced by
multiplicativity or by the possible $L$-factors) and takes a fraction of a
second.

At this point we switch from linear programming to lattice-point
enumeration. Increasing $M$ to $3000$ yields a system with $219$
constraints, with $k$ ranging up to $77$ and $q$ up to $27$.
Starting from the prefix of length $10$, the method of \S\ref{sec:LLL}
extends it to a unique prefix of length $1000$ in $19$ steps, most of which
determine several new values $a_p$; the whole computation takes a few
minutes. This determines $L_p(T)$ for every prime $p\le31$, which
is more than enough to show that any abelian surface with these Dirichlet
coefficients is generic, and to apply Proposition~\ref{prop:RS} to show
that there is at most one such isogeny class. The other three choices
of local root numbers lead to empty trees, so there is at most one
isogeny class of modular abelian surfaces of conductor $249$.

The Jacobian of the genus $2$ curve
$y^2+(x^3+1)y=x^2+x\;(\href{https://www.lmfdb.org/Genus2Curve/Q/249/a/249/1}{\mathtt{249.a.249.1}})$
has conductor $249$, and its Dirichlet coefficients agree with our prefix
for all $n\le1000$, so it accounts for this isogeny class; however, it is
not yet known to be modular.

\section{Finding matching abelian surfaces}\label{sec:search}
The algorithm of \S\ref{sec:LPandLLL} produces, for each candidate $L$-function,
the conductor $N$, the local root numbers, and a prefix
$(a_1,\ldots,a_M)$ of the Dirichlet series with $M\ge1000$, and thus the
$L$-polynomials $L_p(T)$ at all good primes $p\le31$ and the traces $a_p$ for
all $p\le1000$. For the nongeneric candidates (lines (i)--(iii) of
Theorem~\ref{thm:main}) it is straightforward to identify a matching abelian
surface from tables of elliptic curves and modular forms in the LMFDB \cite{lmfdb}.
In this section we explain how we found abelian surfaces matching the conductors
and prefixes $(a_1,\ldots,a_M)$ of the $206$ generic candidate $L$-functions
(line (iv) of Theorem~\ref{thm:main}).  Throughout this section we assume
the Hasse--Weil conjecture, which allows us to use approximate functional
equations to determine the conductor $N$ and Dirichlet coefficient prefix $(a_1,\ldots,a_M)$
for a given abelian surface, provided we know an integer multiple of $N$ and
are able to compute $L$-polynomials $L_p(T)$ at sufficiently many good
primes $p$.

\subsection{Searching in a box}\label{sec:box}
Our starting point was the enumeration of hyperelliptic curves described
in \cite{Booker-Sutherland}, which modifies the bounded-discriminant search used in \cite{BSSVY}
to instead search for curves of bounded conductor. This search enumerated every
genus $2$ hyperelliptic curve over $\Q$ with an integral model of the form
$X\colon y^2 + h(x)y = f(x)$, where the coefficients of $h$ lie in $\{0,1\}$,
the coefficients of $f$ lie in $[-99,99]$, and the minimal quadratic twist
of $\Jac(X)$ has conductor at most~$2^{20}$.

This search was run as a parallel cloud computation using more than a million
cores and several million core-hours of processor time.
It yielded more than 6 million genus $2$ curves of conductor $N\le 2^{20}$.
This includes Jacobians representing 193 isogeny classes of generic abelian
surfaces of conductor $N\le 1500$, all of which match one of the 206
candidate prefixes $(a_1,\ldots,a_M)$ (with a matching conductor).

In the next subsection we explain how these 193 Jacobians can be
found using a targeted CRT search that takes less than an hour on a
single core, which we adapted to enumerate genus $3$ covers of genus $1$ curves
that realize 12 of the remaining 13 candidate prefixes as Prym varieties.
The 13th candidate, with conductor $1274$, required special treatment
(see \S \ref{sec:1274}), but we were eventually able to also realize it
using a Prym variety associated to a genus $3$ cover of a genus $1$ curve.

\subsection{CRT enumeration}\label{sec:crt}
We now fix a particular candidate conductor $N$ and prefix $(a_1,\ldots,a_M)$ with $M\ge 1000$.
For $g\in \Z[x]$ of degree 5 or 6 let $\Delta(g)$ denote the discriminant of the genus 2 curve $y^2=g(x)$,
so that $\Delta(g)=2^8\disc(g)$ when $\deg(g)=6$ and $\Delta(g)=2^8c_5^2\disc(g)$ when $\deg(g)=5$.
Choose a set $P$ of odd primes $p\nmid N$ with $p^2\le M$ and suppose there is a genus $2$
curve $y^2 = g(x)$ with $g\in\Z[x]$ and $\Delta(g)$ not divisible by any prime $p\in P$.
For each prime $p\in P$ the reduction $g_p$ of $g$ modulo $p$ defines a genus $2$ curve $y^2 = g_p(x)$
whose zeta function is determined by the prefix $(a_1,\ldots,a_M)$.
If we let $S_p$ denote the set of squarefree polynomials of degree 5 or 6 over $\F_p$ that define
a genus $2$ curve with the same zeta function, then $g_p$ lies in $S_p$.

This suggests the following CRT approach: for each element of the Cartesian
product $\prod_{p\in P}S_p$, use the Chinese remainder theorem to lift it to a unique $g\in\Z[x]$
with coefficients of absolute value at most $m/2$, where $m=\prod_{p\in P}p$.
The $L$-function of the genus $2$ curve $y^2 =g(x)$ then has the desired 
Euler factor at every prime $p\in P$, and we may test whether the same
holds for every $p\nmid\Delta(g)$ with $p^2\le M$ and whether the
Frobenius traces $a_p$ match at all $p\nmid\Delta(g)$ with $p\le M$.
If this is true, we may then use an approximate functional equation
to compute the conductor of $X\colon y^2 = g(x)$ and the Euler factors
at $p\mid\Delta(g)$ with $p\le M$, and use this to determine whether the
Dirichlet coefficients of $L(X,s)$ match our target prefix.  If there
exists a genus $2$ curve $y^2=g(x)$ with $g\in\Z[x]$ of height at most $m/2$
and $\Delta(g)$ not divisible by any $p\in P$ matching our
target conductor and prefix, we are guaranteed to find it.

The advantage of this approach over an exhaustive search in a box is
that rather than enumerating every squarefree $g\in \Z[x]$ of degree
5 or 6 of height at most $m/2$, we enumerate only those that have the
correct Euler factors at the primes $p\in P$, which (heuristically and empirically) reduces the number
of polynomials enumerated from $O(m^7)$ to $O(m^{5.5})$. There are
$\Theta (p^{1.5})$ distinct zeta functions of genus~$2$ curves over $\F_p$ (see~\cite{HNR}, for example),
each represented by $\Theta (p^{5.5})$ equations $y^2=g(x)$, on average. We choose the
set $P$ to minimize the constant factor in the $O(m^{5.5})$ estimate,
and also incorporate the following optimizations:
\begin{itemize}
\item Rather than using genus $2$ models $y^2 = g(x)$ we use models $y^2+h(x)y = f(x)$ with the coefficients of $h$ in $\{0,1\}$, which are isomorphic to $y^2=g(x)$ if we put $g=4f+h^2$.  The symmetry $x\mapsto 1/x$ yields $10$ possible $h$, and it is well worth running the algorithm ten times (once for each $h$) to save a factor of $4$ in the height of $f$ (and permits $2\in P$ for odd $N$).
\item We precompute the sets $S_p$ to facilitate fast enumeration of the Cartesian product $\prod_{p\in P}S_p$.
\item For a few small primes $q\nmid N$ not in $P$ we precompute bitmaps representing the sets $S_q$ that allow us to quickly test membership in $S_q$ of the reduction modulo $q$ of a CRT lift.  This discards curves with bad reduction at $q$, but we may vary the choice of $q$ to account for this.
\item Rather than searching for an exact match, we can search for genus $2$ curves whose $L$-functions match the target prefix up to the signs of the $a_p$, and then apply a quadratic twist; this typically doubles the sizes of the sets $S_p$ but may yield a match at lower height.
\end{itemize}
By additionally incorporating SIMD parallelism, our implementation typically spends only a few dozen clock cycles per enumerated CRT lift.  An optimized implementation of this algorithm is provided by the \texttt{g2match} program in the GitHub repository associated to this paper \cite{repo}.

\begin{remark}
Thirteen of the 193 candidates realized by Jacobians of genus $2$ curves were realized
using a curve with bad reduction at some prime $p\nmid N$, even though its Jacobian
necessarily has good reduction at all such $p$ (these are primes of
\emph{almost good reduction} \cite{Maistret-Sutherland}.
In five of these cases
this is forced by the target prefix $(a_1,\ldots,a_M)$: the Euler factor at a prime
$p\nmid N$ corresponds to an isogeny class of abelian surfaces over $\F_p$ that
does not contain any Jacobians.  It may also happen that every Jacobian in the
target isogeny class up to the height bound arises for a curve with bad reduction
at $p$ (increasing the height bound may help, but there is no guarantee of this).
To account for this possibility we used multiple disjoint sets of primes~$P$
and choices of auxiliary primes~$q$, since the CRT search will not find a curve
with bad reduction at any of these primes.\footnote{This is essential: the Jacobian of the modular curve $X_0(22): y^2 + (x^3 + x^2 + x + 1)y = x^5 + 2x^4 + 5x^3 + 2x^2 + 4x - 2$ has conductor $121$, contradicting Corollary 2.3 in \cite{FKL}.  This mistake occurred because $2$ is necessarily a prime of almost good reduction for every model of $X_0(22)$.}
\end{remark}

\begin{remark}
Searching for quadratic twists rather than exact matches provided significant computational savings, allowing us to match all 193 generic prefixes that can be realized using genus $2$ Jacobians with a height bound of just $84$.  By contrast, a height bound of $422$ is required to match all 193 prefixes directly without twisting (this bound is tight for the generic prefix with $N=893$).
\end{remark}

A generalization of the algorithm above can be used to search for Prym varieties
associated to genus $3$ covers $\phi\colon X\to C$, where $C$ is a curve of genus $1$.
We assume that $\phi$ does not factor (over $\overline{\Q}$) through a nontrivial unramified cover of $C$;
this holds for all the covers used below, as verified in \S\ref{sec:notjacobians}.
Taking the dual of the pullback map $\phi^*\colon \Jac(C)\to \Jac(X)$ induced by $\phi$ and composing with
principal polarizations $\lambda_X\colon \Jac(X)\to \Jac(X)^{\vee}$ and $\lambda_C\colon \Jac(C)\to \Jac(C)^{\vee}$
yields the norm map 
\[
\Nm_\phi \coloneqq \lambda_C^{-1} \circ (\phi^*)^\vee \circ \lambda_X\colon \Jac(X)\to \Jac(C).
\]
The composition $\Nm_\phi\circ\phi^*$ is then the multiplication-by-$d$ map on $\Jac(C)$, where $d=\deg \phi$.
The Prym variety $A$ associated to $\phi$ is the connected component of the identity in the kernel of $\Nm_\phi$.
It has dimension $\dim{A} = \dim\Jac(X)-\dim\Jac(C) = 3-1 = 2$ and is a $(1,d)$-polarized abelian surface.
We then have $\Jac(X)\sim A\times \Jac(C)$ and $L_p(X) = L_p(A)L_p(C)$ for every prime $p$.

For the covering curve $X$ we consider both hyperelliptic genus $3$ curves $X\colon y^2+h(x)y=f(x)$ and
smooth plane quartics $X\colon f(x,y,z)=0$.  In each case we take $S_p$ to be
the corresponding set of polynomials that define curves over $\F_p$ whose $L$-polynomials are of
the form $L_p(A)L_p(C)$, where $L_p(C)$ is allowed to vary over all $\sim 4\sqrt{p}$
possible $L$-polynomials of genus one curves over $\F_p$.

Once a suitable genus $3$ curve
$X$ is found we heuristically identify $C$ as an elliptic curve whose isogeny class is determined
by the Frobenius traces $a_p(C) = a_p(\Jac(X)) - a_p(A)$ for $p\le M$ with $p\nmid\Delta(X)$
and bounds on the conductor of $C$ given by $\Delta(X)$.  We then compute an explicit morphism
$\phi\colon X\to C$ as described in \S\ref{sec:prymexistence}, which rigorously establishes
the existence of the Prym variety $A$ and gives us the type $(1,d)$ of its polarization.

There are additional optimizations that are crucial to the efficient enumeration of genus $3$ covers:
\begin{itemize}
\item When enumerating the sets $S_p$, rather than enumerating every polynomial $f$ and computing $L_p(X)$ for the curve defined by $f$ over $\F_p$, we instead enumerate families of polynomials that are guaranteed to hit every $\F_p$-isomorphism class, compute $L_p(X)$ for each of these, and for those that merit membership in $S_p$ we test isomorphism against existing $\F_p$-isomorphism representatives and whenever a new $\F_p$-isomorphism class is found we enumerate every model in the class using an efficiently computable $\GL_2(\F_p)$ or $\GL_3(\F_p)$ action.
Heuristically, in the hyperelliptic case we enumerate the $\Theta(p^{6.5})$ elements of $S_p$ in $\tilde O(p^7)$ time, and in the nonhyperelliptic case we enumerate the $\Theta(p^{12.5})$ elements of $S_p$ in $\tilde O(p^{12.5})$ time.\footnote{The cost of enumerating $S_p$ in the genus $3$ hyperelliptic case can be improved to $\tilde O(p^{6.5})$ using an $O(\sqrt{p})$-time algorithm to compute $L_p(X)$ (e.g.\ \cite{Harvey}), but for $p\le 73$ this is substantially slower.}
\item For smooth plane quartics, the $\Theta(p^{12.5})$ size of the sets $S_p$ makes it too expensive to store these sets in memory, unless $p$ is very small (e.g.\ $p=2,3,5$).  We do not need to precompute or store the set $S_p$ for the prime $p$ appearing in the outer loop of the enumeration of the Cartesian product $\prod_{p\in P}S_p$; we can discard each $f\in S_p$ immediately after enumerating~it.  We thus use a single large CRT prime $p$, and process elements of $S_p$ as we enumerate them, rather than storing them in memory.
\item We increased $M$ from $1000$ to $5400$ to ensure that $p^2\le M$ for $p\le 73$ to make a larger range of primes available when choosing $P$ and when checking the compatibility of CRT lifts.
\item We use $\tilde O(p)$ algorithms of \cite{Costa-Harvey-Sutherland,Harvey-Sutherland} for computing Hasse--Witt matrices of genus $3$ curves to compute $L_p(X)\bmod p$ for $p\not\in P$ with $p^2\le M$ and use this to efficiently detect CRT lifts that are not compatible with the target prefix $(a_1,\ldots,a_M)$.  Combined with the fact that we do not know $L_p(C)$, this means there are $O(p)$ distinct $L_p(X)$ that we cannot rule out if we only know $L_p(X)\bmod p$, but given that there are $\Theta(p^3)$ possibilities for $L_p(X)$ in general, this still provides an effective filter that will discard all but an $O(1/p^2)$ fraction of CRT lifts for each good prime $p\not\in P$.  For candidates that pass these tests for $p\le 73$ we compute $L_p(X)$ exactly; in our work every computation that reached this point produced a match.
\end{itemize}
Optimized implementations of this algorithm for hyperelliptic and smooth plane quartic genus $3$ covers are provided by the \texttt{g3match\_hyp} and \texttt{g3match\_spq} programs in the GitHub repository associated to this paper \cite{repo}.
These programs were used to efficiently match $12$ of the $13$ generic prefixes that we could not match using genus $2$ Jacobians, using a height bound of 20 for the hyperelliptic genus 3 covers and a height bound of 6 for the smooth plane quartic covers.

\begin{remark}\label{rem:serre-obstruction}
As with genus $2$ Jacobians, when searching for genus $3$ covers $\phi\colon X\to C$ that realize a
candidate prefix, it suffices to match the prefix up to a quadratic twist: if the Prym variety
$A_\phi$ matches the twist of the prefix by a quadratic character $\chi$, then its quadratic twist
$A_\phi\otimes\chi$ matches the prefix.  To realize $A_\phi\otimes\chi$ itself as a Prym variety we
can use any involution $\alpha$ of $X$ defined over $\Q$ that permutes the fibers of $\phi$ and acts
as $-1$ on $A_\phi\subseteq\Jac(X)$: twisting $X$ by $\chi$ via $\alpha$, and $C$ via the automorphism
induced by $\alpha$, yields a cover $\phi'\colon X'\to C'$ with $A_{\phi'}=A_\phi\otimes\chi$.
Such an involution exists in two cases.
\begin{itemize}
\item If $X$ is hyperelliptic we take $\alpha$ to be the hyperelliptic involution, which acts as $-1$
on $\Jac(X)$ and therefore permutes the fibers of $\phi$.  Here $\Jac(X')$ is the quadratic twist $\Jac(X)\otimes\chi$.
\item If $\deg\phi=2$ we take $\alpha$ to be the involution of $X$ over $C$, which acts as $+1$ on
$\phi^*\Jac(C)$ and as $-1$ on $A_\phi$.  When $X$ is a smooth plane quartic we may
choose coordinates so that $X\colon y^4+h(x,z)y^2+f(x,z)=0$ and $\phi$ is the map $y\mapsto y^2$.
If $\chi$ is the quadratic character of $\Q(\sqrt{t})$ then $X'\colon t^2y^4+th(x,z)y^2+f(x,z)=0$
and $\phi'$ is the map $y\mapsto ty^2$ with $C'=C$.  In this case $\Jac(X')$ is not the
quadratic twist $\Jac(X)\otimes\chi$, but we again have $A_{\phi'}=A_\phi\otimes\chi$.
\end{itemize}
When $X$ is not hyperelliptic and $\deg\phi>2$ there is in general no such $\alpha$, and for
nontrivial $\chi$ the principally polarized abelian threefold $\Jac(X)\otimes\chi$ containing
$A_\phi\otimes\chi$ is not the Jacobian of a curve over $\Q$, by Serre's obstruction (see
Th\'eor\`eme~5 in the appendix of \cite{Lauter}).  All but one of the 12 genus $3$ covers we found
via CRT search are hyperelliptic or have degree $2$.  In the one remaining case with $N=1397$ we
happened to get an exact match.  However, for the case with $N=1274$ discussed below (which we did
not find using a CRT search), the Prym variety of the genus $3$ cover we eventually constructed
matches the prefix only up to a nontrivial quadratic twist, and neither of the two cases above
applies.
\end{remark}

The remaining generic prefix with conductor $N=1274$ was realized using a different method discussed in the next subsection.  Once realized we were able, \emph{a posteriori}, to construct a genus $3$ cover $X\to C$ of degree 6 that realizes a quadratic twist of this prefix using a smooth plane quartic $X$ of height $102$ (see \eqref{eq:f1274} below), well beyond the range that can be feasibly searched using \texttt{g3match\_spq}.

\subsection{The isogeny class of conductor \texorpdfstring{$1274$}{1274}}\label{sec:1274}
We were not able to match the prefix for conductor $1274=2\cdot7^2\cdot13$ using any of the
search methods above, even after searching to heights well beyond those sufficient to match
every other prefix. We searched genus $2$ curves to height $609$, hyperelliptic genus $3$ covers
to height $142$, and smooth plane quartic covers to height $14$, allowing quadratic twists
in each case. A surface matching this prefix was instead found using a construction of
$(1,3)$-polarized abelian surfaces proposed by Elkies \cite{Elkies}. Elkies' construction
is based on the moduli space of Barth and Nieto \cite{Barth-Nieto} of smooth quartic Kummer surfaces
containing $16$ skew lines. A $(1,3)$-polarized abelian surface $A$ contains curves of
genus $4$ in the class of its polarization, and some of these are
hyperelliptic \cite{Borowka-Sankaran}; their Jacobians are then isogenous to
$A\times B$ for another abelian surface $B$.\footnote{As noted by Elkies in \cite{Elkies} and demonstrated by our
example, the isogeny factor $B$ need not be isogenous to $A$, contrary to
\cite[Remark 3, Theorem 3.8]{Borowka-Sankaran}.} Guided by local information
about the target, including the mod-$2$ Galois representation suggested by
its $L$-polynomials, a search of the Barth--Nieto moduli space produced a
Kummer surface whose point counts agreed with the target, and from it an
abelian surface $A/\Q$ and the genus $4$ curve
\begin{multline*}
Y\colon y^2+(x^3+x^2+x+1)y=-3x^{10}+23x^9+234x^8+576x^7+1328x^6\\
+2593x^5+2367x^4+3407x^3+3231x^2-465x+2080,
\end{multline*}
whose Jacobian is isogenous to $A\times B$, where $B$ is a geometrically simple
abelian surface of conductor $2^6\cdot7^2\cdot13^2\cdot317$. The curve $Y$ has
good reduction away from $\{2,7,13,317\}$, and the $L$-polynomials $L_p(A,T)$ and
Frobenius traces $a_p(A)$ match the conductor $1274$ prefix at every prime covered by the prefix.
With an explicit model of $A$ in hand, we were able to realize a surface isogenous
to $A$ as a quadratic twist of the Prym variety associated to a genus $3$ cover $\phi\colon X\to C$,
as we now explain.

The surface $A$ has a unique rational point $P$ of order $2$.  Let $P^\perp\subseteq A[2]$
denote its orthogonal complement under the Weil pairing given by the polarization of $A$, and
let $A'\coloneqq A/P^\perp$, which admits a $2$-isogeny to $A$.
Four times the polarization of $A$ descends to a polarization $\lambda'$ of type $(1,6)$
on $A'$, whose kernel $K(\lambda')\subseteq A'[6]$ is a finite group scheme of order $36$
equipped with a nondegenerate alternating pairing.  Let $E/\Q$ be an elliptic curve for which
there is a $\Q$-isomorphism of group schemes $\psi\colon E[6]\to K(\lambda')$ that is
anti-symplectic with respect to the Weil pairing on $E[6]$.  The graph
$\Gamma_\psi\subseteq E[6]\times K(\lambda')$ of $\psi$ is then a maximal isotropic subgroup
of the kernel of the product polarization $6\lambda_E\times\lambda'$ on $E\times A'$,
which descends to a principal polarization on the abelian threefold
$J\coloneqq (E\times A')/\Gamma_\psi$. When $J$ is geometrically indecomposable (as a principally polarized
abelian variety), there is a genus 3 curve $X/\Q$ such that $J$ is a quadratic twist of $\Jac(X)$ by a character $\chi$
that measures Serre's obstruction.  The curve $X$ has a map of degree $6$ to a
genus $1$ curve with Jacobian $E\otimes\chi$, whose Prym variety is $A'\otimes\chi$.

Taking $E$ to be the elliptic curve \texttt{49a3}, with a suitable $\psi$, computing $J$ numerically from the
period lattice of $A$, and reconstructing $X$ from its bitangents \cite{Guardia}, we
obtained the plane quartic $X\colon f(x,y,z)=0$ defined by
\begin{align}\label{eq:f1274}
f(x,y,z) = 44x^4 &- 22x^3y + 11x^3z - 65x^2y^2 - 47x^2yz + 38x^2z^2 + 13xy^3\\\notag
&- 65xy^2z - 90xyz^2 - 6xz^3 + 23y^4 - 18y^3z - 102y^2z^2 - 36yz^3 + 15z^4.
\end{align}
The genus $1$ curve
\[
C\colon v^2 = 21\,(17+58u+81u^2-40u^3-4u^4)
\]
has no $\Q_3$-points, hence no $\Q$-points; its Jacobian is the quadratic
twist of \texttt{49a3} by $33$.  The map $\phi\colon X\to C$ is given by
\[
u=\frac{F_1}{F_0},\qquad
v=\frac{1}{4\,L\,F_0^2}\,\det\frac{\partial(F_1,F_0,f)}{\partial(x,y,z)},
\]
where $L=3x+4y-2z$ and
\begin{align*}
F_1 &= 181x^4 - 137x^3y - 38x^3z + 76x^2y^2 + 129x^2yz + 159x^2z^2 + 445xy^3 + 453xy^2z\\
    &\qquad - 143xyz^2 - 86xz^3 + 163y^4 + 282y^3z + 9y^2z^2 - 22yz^3 + 53z^4,\\
F_0 &= 317x^4 + 59x^3y + 406x^3z - 243x^2y^2 + 369x^2yz + 691x^2z^2 + 105xy^3 + 153xy^2z\\
    &\qquad + 601xyz^2 + 510xz^3 + 175y^4 + 290y^3z + 441y^2z^2 + 682yz^3 + 321z^4.
\end{align*}
The quartics $F_0=0$ and $F_1=0$ meet $X$ in four common points, so $u$ has degree $12$
on $X$ and $\phi$ has degree $6$, and $\phi$ is ramified precisely at the four points of $X$ on the line $L=0$.
The Prym variety $A_\phi$ is the quadratic twist of $A'$ by $33$.

Let $N$ be the conductor of the twist of $A_\phi$ by $33$. The prime factors of $N$
are among those dividing the discriminant $2\cdot3^{14}\cdot7^{27}\cdot11^{14}\cdot13$
of $X$, and we show that in fact $N$ divides $2\cdot7^4\cdot13$.
At $2$ and $13$, where the twist is unramified, this follows from
Proposition~\ref{prop:discriminants} (the discriminant has valuation $1$),
since $\Jac(C)$ has good reduction there; at $7$, where the twist is also
unramified, we use the standard bound of Brumer and Kramer
\cite{Brumer-Kramer-conductor} for abelian surfaces. We use the following lemma
to show that the twisted Prym has good reduction at $3$ and $11$, hence these
primes do not divide the conductor.
Applying \texttt{badfactors} (see \S\ref{sec:localdata}) to the twist of this Prym by
$33$ using the bound $2\cdot7^4\cdot13$ confirms that its conductor is $1274$.

\begin{lemma}\label{lem:toggle}
Let $q$ be an odd prime, and let $f\in\Z_q[x,y,z]$ be a quartic form such
that
\[
f=cQ^2+qG
\]
for some $c\in\Z_q^\times$ and forms $Q,G\in\Z_q[x,y,z]$ of degrees $2$ and
$4$, where the conic $\bar Q=0$ over $\F_q$ is smooth and meets the quartic
$\bar G=0$ in eight distinct points over $\overline{\F}_q$. Then:
\begin{enumerate}
\item The curve $X\colon f=0$ is a smooth plane quartic over $\Q_q$, and it
has good reduction over $\Q_q(\sqrt{q})$, with hyperelliptic special fiber.
\item For every prime $\ell\ne q$, the inertia subgroup $I_q$ of
$\Gal(\overline{\Q}_q/\Q_q)$ acts on
$V_\ell(\Jac(X))=T_\ell(\Jac(X))\otimes\Q_\ell$ by scalars, via its unique character
$\varepsilon$ of order $2$.
\item Let $B\ne0$ be an abelian variety over $\Q_q$ that is isogenous to an
abelian subvariety of $\Jac(X)$, and let $\chi$ be a character of
$\Gal(\overline{\Q}_q/\Q_q)$ with $\chi^2=1$. Then the twist of $B$ by $\chi$
has good reduction if and only if $\chi$ is ramified. In particular, $B$
has bad reduction, with conductor exponent $2\dim B$.
\end{enumerate}
\end{lemma}
\begin{proof}
Let $K=\Q_q(\pi)$ with $\pi^2=q$, let $\mathcal{O}$ be its ring of integers,
and let $\sigma$ be the nontrivial automorphism of $K/\Q_q$. Let
$\mathcal{X}$ be the closed subscheme of the weighted projective space
$\mathbb{P}(1,1,1,2)$ over $\mathcal{O}$, with coordinates $x,y,z,w$, defined
by the equations
\[
\pi w=Q,\qquad cw^2+G=0.
\]
On the generic fiber we may eliminate $w=Q/\pi$, and then
$cw^2+G=\pi^{-2}f$, so the generic fiber of $\mathcal{X}$ is $X_K$. The
special fiber is the curve
\[
H\colon\bar Q=0,\quad\bar cw^2+\bar G=0
\]
over $\F_q$. It does not contain the singular point $(0:0:0:1)$ of the
weighted projective space, and the projection to $(x:y:z)$ makes it a double
cover of the conic $\bar Q=0$, branched over the eight points where
$\bar G=0$. By B\'ezout's theorem the conic and the quartic $\bar G=0$ meet
transversally at these points, so $H$ is a smooth hyperelliptic curve of
genus $3$ (recall that $q$ is odd). More precisely, the differentials of the
two equations defining $H$ are linearly independent at every point of $H$:
where $w\ne0$ this holds because only the second involves $dw$ and the conic
is smooth, and where $w=0$ it is the transversality of $\bar Q=0$ and
$\bar G=0$. Since these are the reductions of the differentials of the
equations defining $\mathcal{X}$ over $\mathcal{O}$, the Jacobian criterion
shows that $\mathcal{X}$ is smooth over $\mathcal{O}$ at every point of its
special fiber, and hence everywhere, because $\mathcal{X}$ is proper over
$\mathcal{O}$ and its smooth locus is open. This proves (1).

The equations defining $\mathcal{X}$ are preserved by the $\sigma$-semilinear
automorphism $\tau$ that fixes $x,y,z$ and maps $w$ to $-w$. On the generic
fiber $X_K=X\times_{\Q_q}K$, where $w=Q/\pi$, it is the action of $\sigma$ on
the second factor. On the special fiber, since $\sigma$ acts trivially on the
residue field, it is the hyperelliptic involution $w\mapsto-w$ of $H$, which
acts as $-1$ on $\Jac(H)$.

Let $J=\Jac(X)$. By (1), $J$ has good reduction over $K$, with reduction
$\Jac(H)$, so the inertia subgroup $I_K$ of $\Gal(\overline{\Q}_q/K)$, which
has index $2$ in $I_q$, acts trivially on $V_\ell(J)$, and the reduction map
identifies $V_\ell(J)$ with $V_\ell(\Jac(H))$. Under this identification, the
elements of $I_q\setminus I_K$ act on $V_\ell(J)$ as the automorphism of
$\Jac(H)$ induced by $\tau$ acts on $V_\ell(\Jac(H))$ (cf.\
\cite[\S2]{Serre-Tate}), that is, as $-1$. This proves (2); note that, since
$q$ is odd, $I_q$ has only one character of order $2$.

For (3), $V_\ell(B)$ is isomorphic to a subrepresentation of $V_\ell(J)$, so
$I_q$ acts on it through $\varepsilon$, and on the Tate module
$V_\ell(B)\otimes\chi$ of the twist through $\varepsilon\cdot\chi|_{I_q}$. The
latter is trivial if and only if $\chi|_{I_q}=\varepsilon$, that is, if and only if
$\chi$ is ramified, so the first claim follows from the criterion of
N\'eron--Ogg--Shafarevich \cite[Theorem~1]{Serre-Tate}. Finally, the action
of $I_q$ on $V_\ell(B)$ is tame and has no nonzero invariants, so the
conductor exponent of $B$ is $\dim V_\ell(B)=2\dim B$.
\end{proof}

Over $\Q_q(\sqrt{q})$, the equations in Lemma~\ref{lem:toggle} are those of
the toggle models of \cite[Proposition 1.2 and Theorem 1.4]{LLLR}, where it is shown that a smooth plane
quartic over a discretely valued field has good hyperelliptic reduction if
and only if it has a good toggle model. The \texttt{Magma} package \texttt{Toggle.m} in \cite{repo} looks
for an expression $f=cQ^2+qG$ of a given quartic form $f\in\Z[x,y,z]$ by
factoring $f$ modulo $q$, and verifies the hypotheses of the lemma. For
the quartic form $f$ above it finds
\[
(c,Q)=(2,\,x^2+2xy+2xz+2y^2)\text{ for }q=3\quad\text{and}\quad
(c,Q)=(1,\,xy+4xz+y^2+2yz+2z^2)\text{ for }q=11,
\]
with $G=(f-cQ^2)/q$, and the hypotheses hold in both cases. Since the
quadratic character of $\Q(\sqrt{33})$ is ramified at $3$ and $11$,
Lemma~\ref{lem:toggle} shows that the twist of $\Jac(X)$ by $33$ has good
reduction at $3$ and $11$, and so does its isogeny factor, the twist of the
Prym by $33$.

\subsection{Discriminants and conductors}\label{sec:discriminants}
The following proposition relates the valuation of the discriminant $\Delta$ of a curve $X/\Q$ of genus $g=2,3$ defined by an integral model to that of the conductor $N$ of its Jacobian.  If $X$ admits a degree-$2$ map to $\mathbb{P}^1$ defined over $\Q$ (necessarily true for $g=2$), it can be defined by an equation of the form $y^2+h(x)y = f(x)$ with $f,h\in \Z[x]$ satisfying $\deg{h}\le g+1$ and $\deg{f}\le 2g+2$.  Then $\Delta = 2^{-4(g+1)}\disc_{2g+2}(4f+h^2)\in \Z$, where $\disc_n$ is defined as in \cite{BSSVY}.
If $X$ is a smooth plane quartic it can be defined by a ternary quartic
form $f(x,y,z)=0$ with $f\in \Z[x,y,z]$, and then $\Delta = \Delta_4$ is
as defined in \cite{Sutherland}.  This covers all possibilities for $X$
of genus $3$ except the case where $X$ is a geometrically hyperelliptic
curve of genus $3$ that does not admit a degree-$2$ map to $\mathbb{P}^1$ defined over $\Q$, but we will not need this case.

\begin{proposition}\label{prop:discriminants}
Let $X/\Q$ be a smooth projective geometrically integral curve of genus $g\in\{2,3\}$ that is either a hyperelliptic curve with an integral model $y^2+h(x)y=f(x)$ or a smooth plane quartic $f(x,y,z)=0$. Let $\Delta$ be the discriminant of an integral model for $X$ as defined above, let $N$ be the conductor of its Jacobian, and let $p$ be a prime. Suppose one or more of the following conditions hold:
\begin{enumerate}
\item $g=2$;
\item $v_p(\Delta)=0$;
\item $X$ is hyperelliptic and $p>2$;
\item $X$ is a smooth plane quartic $f(x,y,z)=0$ and $f\bmod p$ is squarefree;
\item $p > 7$.
\end{enumerate}
Then $v_p(N) \le v_p(\Delta)$.
\end{proposition}
\begin{proof}
(1) is proved in \cite{Liu}.
(2) If $v_p(\Delta)=0$ then $X$ has good reduction at $p$, and so does its
Jacobian; see \cite[\S 8]{Milne}, for example.
(3) is proved in \cite{Obus-Srinivasan}.
(4) is proved in \cite{Eriksson,Eriksson-erratum}.
(5) By (3) and (4) we may assume that $X$ is a smooth plane quartic
$f(x,y,z)=0$ and that $f\bmod p$ is not squarefree.

We then have $v_p(N)\le 6$ by \cite{Brumer-Kramer-conductor}, so it suffices to
show that $v_p(\Delta)\ge 6$.
Over $\overline{\F}_p$, the reduction of $f$ is either a constant times the
square of an irreducible quadratic form, or divisible by the square of a
linear form.
In the first case, after a change of variables over $\Z_p^{\rm unr}$ and
division by a unit we may assume that $f=Q_0^2+p^kG$, where $Q_0=y^2-4xz$,
$k\ge 1$, and $G$ is a primitive integral quartic form.
Equation (5-4) of \cite[Prop.~5.6]{LLLR}, applied with $\pi=p^{1/4}$ and $s=2k$,
gives $v_p(I_3(f)^5I_{27}(f))\ge 14k$, where $I_3$ and $I_{27}=\pm 2^{-40}\Delta$
are the Dixmier--Ohno invariants of degrees $3$ and $27$.
As $I_3(f)$ is a $p$-adic unit by \cite[Lemma~5.1]{LLLR}, this implies
$v_p(\Delta)\ge 14$.
In the second case, after a change of variables over an unramified extension
of $\Z_p$ we may assume that $f=x^2q+pr$, where $q$ and $r$ are integral
forms of degrees $2$ and $4$.
Let $\pi^2=p$. Then $f(\pi x,y,z)=pf_1(x,y,z)$ with
$f_1=x^2q(\pi x,y,z)+r(\pi x,y,z)$, and $\Delta(f)=p^9\Delta(f_1)$, because
$\Delta$ is homogeneous of degree $27$ and
$\Delta(f\circ M)=\det(M)^{36}\Delta(f)$ for $M\in\GL_3$.
The reduction of $f_1$ modulo $\pi$ is $x^2q(0,y,z)+r(0,y,z)$, which is
singular at $(1:0:0)$, so $v_p(\Delta(f_1))>0$ and $v_p(\Delta)\ge 10$.

In (1), (3) and (4) the cited results bound $-\operatorname{Art}(\mathcal X/\Z_p)$
by $v_p(\Delta)$, where $\operatorname{Art}(\mathcal X/\Z_p)$ is the Artin conductor
of a regular model $\mathcal X$ of $X$ over $\Z_p$; this implies
$v_p(N)\le v_p(\Delta)$, since
$-\operatorname{Art}(\mathcal X/\Z_p)=v_p(N)+n-1$, where $n\ge 1$ is the number of
irreducible components of the geometric special fiber of $\mathcal X$
\cite[Prop.~1]{Liu}.
\end{proof}

\begin{remark}
We expect that $v_p(N)\le v_p(\Delta)$ holds in general.
\end{remark}

By combining Proposition~\ref{prop:discriminants} with explicit bounds on $v_p(N)$ given by the formulas in \cite{Brumer-Kramer-conductor}, we can effectively determine a multiple of the conductor of the Jacobian of a given genus $2$ curve $X/\Q$, or alternatively, of the Prym variety $A/\Q$ associated to a genus $3$ cover $X\to C$ of a genus $1$ curve, where $X$ is either hyperelliptic or a smooth plane quartic. In the latter case we first compute a multiple of the conductor of $\Jac(X)$ and then divide by the conductor of the Jacobian of $C$ (an elliptic curve).

\subsection{Pryms that are not isogenous to Jacobians}\label{sec:notjacobians}
As explained in \S\ref{sec:crt} and \S\ref{sec:1274}, among the 206 generic
candidate $L$-functions with conductors $N\le 1500$ and Dirichlet coefficient
prefixes $(a_1,\ldots,a_M)$ with $M\ge 1000$,
we were able to find matches for 193 using genus 2 Jacobians, while the other
13 were matched using Prym varieties $A$ associated to genus 3 covers $X\to C$
defined over $\Q$, such that $\Jac(X)$ is isogenous to $A\times\Jac(C)$.
Under the Hasse--Weil conjecture (which we continue to assume), there is
a unique quadratic twist of $A$ of conductor $N$ whose $L$-function has
Dirichlet coefficients matching the target prefix $(a_1,\ldots,a_M)$;
this quadratic twist is trivial except for the case with $N=1274$.
We now show that none of these 13 Prym varieties are isogenous to a
Jacobian. In fact, we will show that none of their isogeny classes contain
a principally polarized abelian surface.  Throughout this section we
work in the category of abelian surfaces over $\Q$; all isogenies
(including all polarizations) are defined over $\Q$.

Recall that a polarization $\lambda\colon A\to A^\vee$ on an abelian surface
$A$ is said to be of type $(d_1,d_2)$ if $(\ker \lambda)(\overline{\Q})\simeq (\Z/d_1\Z)^2\oplus (\Z/d_2\Z)^2$, where $d_1|d_2$ are positive integers;
all polarizations of abelian surfaces have kernels of this form \cite[Lemma 3.1.4]{Birkenhake-Lange}.
For each prime $\ell$ we define $\deg_\ell\lambda=v_\ell(d_1d_2)$, and we then have $\#(\ker\lambda)[\ell^\infty]=\ell^{2\deg_\ell\lambda}$.

\begin{lemma}\label{lem:parity}
Let $A/\Q$ be an abelian surface with $\End_\Q(A)=\Z$, and let
$\ell$ be a prime such that every composition factor of the
$\Gal(\overline{\Q}/\Q)$-module $A[\ell]$ has even dimension over $\F_\ell$.
Then $\deg_\ell\lambda\pmod2$ is the same for every polarization $\lambda$
of every abelian surface in the isogeny class of $A$.
\end{lemma}
\begin{proof}
Let $G=\Gal(\overline{\Q}/\Q)$. We first show that every isogeny
$f\colon A\to B$ has $v_\ell(\deg f)$ even.
Let $K=(\ker f)[\ell^\infty]$. For $i\ge 1$, multiplication
by $\ell^{i-1}$ induces an injective homomorphism of $G$-modules
\[
K[\ell^i]/K[\ell^{i-1}]\hookrightarrow A[\ell].
\]
By hypothesis, every composition factor of $A[\ell]$ has even
dimension over $\F_\ell$, so
\[
v_\ell(\deg f)
=\sum_{i\ge 1}\dim_{\F_\ell}
  \bigl(K[\ell^i]/K[\ell^{i-1}]\bigr)
\]
is even.

Now fix a polarization $\lambda_A$ of $A$, and let $\lambda_B$
be a polarization of an abelian surface $B$ in the isogeny class
of $A$. Choose an isogeny $f\colon A\to B$. Since
$\End_\Q(A)\otimes\Q=\Q$, there exists $c\in\Q_{>0}$ such that
$f^\vee\lambda_B f=c\lambda_A$ in
$\Hom_\Q(A,A^\vee)\otimes\Q$. Clearing denominators and taking
degrees yields
\[
(\deg f)^2\deg\lambda_B=c^4\deg\lambda_A.
\]
Taking $\ell$-adic valuations and dividing by two gives
\[
\deg_\ell\lambda_B-\deg_\ell\lambda_A
=2v_\ell(c)-v_\ell(\deg f)\equiv 0\pmod 2,
\]
as desired.
\end{proof}

\begin{remark}
The hypothesis $\End_\Q(A)=\Z$ cannot be omitted: if $E/\Q$ is an
elliptic curve with irreducible mod-$2$ representation and principal
polarization $\lambda_E$, then $A=E^2$ satisfies the composition-factor hypothesis for $\ell=2$, but the product polarizations
$\lambda_E\times\lambda_E$ and $\lambda_E\times(2\lambda_E)$
have types $(1,1)$ and $(1,2)$.
\end{remark}

The hypotheses of Lemma~\ref{lem:parity} can be checked using $L$-polynomials at good primes.
For a prime $p$ of good reduction for $A$, let $P_p(x)=x^4L_p(A,1/x)$ denote the characteristic polynomial of Frobenius.
\begin{enumerate}
\item If $P_p$ has no roots in $\F_\ell$ for some good prime $p\ne\ell$, then
every composition factor of $A[\ell]$ has even dimension. Indeed, a
one-dimensional composition factor is a character
$\theta\colon \Gal(\overline{\Q}/\Q)\to\F_\ell^\times$, and $\theta(\Frob_p)$ would be a root of
$P_p\pmod\ell$; and if there are no one-dimensional factors then the
dimensions are $4$ or $2+2$. Note that $P_p$ has no roots in $\F_\ell$ if and
only if $\ell\nmid\#A(\F_{p^{\ell-1}})$; for $\ell=2$ this just says that
$\#A(\F_p)$ is odd.
\item If $P_p$ and $P_q$ are irreducible for good primes $p, q$, and the
quartic fields $\Q[x]/(P_p)$ and $\Q[x]/(P_q)$ are not isomorphic and have no
isomorphic quadratic subfields, then we must have $\End_\Q(A)=\Z$.
Indeed, reduction modulo $p$ embeds $D=\End_\Q(A)\otimes\Q$ in
$\End_{\F_p}(A_{\F_p})\otimes\Q$, which by Tate's theorem
\cite{Tate} has dimension $4$ when $P_p$ is irreducible, and hence equals the field
$\Q(\pi_p)\cong\Q[x]/(P_p)$ generated by the Frobenius endomorphism $\pi_p$.
Thus $D$ is isomorphic to a subfield of both quartic fields, so $D=\Q$.
\end{enumerate}

If $\phi\colon X\to C$ is a genus $3$ cover of a genus $1$ curve of prime degree $d$,
then $\phi$ does not factor
through an unramified cover of $C$ of degree $>1$, so
$\phi^*\colon\Jac(C)\to\Jac(X)$ is injective and the principal
polarization of $\Jac(X)$ restricts to a polarization of type $(d)$ on
$\phi^*\Jac(C)$. The complementary abelian subvariety $A$ (the Prym) then carries
the restricted polarization of type $(1,d)$ \cite[Corollary~12.1.5]{Birkenhake-Lange}.
Moreover, a quadratic twist of a
polarized abelian variety inherits a polarization of the same type, since
$-1$ commutes with every homomorphism.
For $N=1274$, where $d=6$ (see \S\ref{sec:1274}), the degree is not prime,
but $\phi$ still does not factor through an unramified cover of $C$ of
degree $>1$. Indeed, the reduction of $\phi$ modulo $5$ is a map of degree
$6$ between smooth curves over $\F_5$, and its fiber over the point $(3,4)$ is
\'etale, consisting  of a point of degree $1$ and a point of degree $5$. By specialization,
the Frobenius permutation of this fiber yields a $5$-cycle in the Galois
group of the Galois closure of $\Q(X)/\Q(C)$. A transitive permutation
group of degree $6$ containing a $5$-cycle is doubly transitive, hence
primitive, so there is no field strictly between $\Q(C)$ and $\Q(X)$.
Since the maximal unramified intermediate cover over $\overline{\Q}$
is unique (the compositum of unramified intermediate fields is unramified and unique), it descends to $\Q$, and since $\phi$ is ramified it must be trivial.
Thus $\phi^*$ is injective and $A$ again carries a polarization $\lambda$
of type $(1,d)=(1,6)$, with $\deg_3\lambda=1$. The script
\texttt{verify\_covers.m} in \cite{repo} checks the maps $\phi$ and their
degrees in all 13 cases, and the fiber above for $N=1274$.

\begin{table}[!b]
\centering
\begin{tabular}{rcccc}
\toprule
$N$ & $d=\deg(X\to C)$ & $\ell$ & $p$ with $\ell\nmid\#A(\F_{p^{\ell-1}})$
& $p,q$ certifying $\End_\Q(A)=\Z$\\
\midrule
$550$ & $2$ & $2$ & $3$ & $3,13$\\
$561$ & $2$ & $2$ & $5$ & $2,7$\\
$665$ & $2$ & $2$ & $11$ & $2,13$\\
$702$ & $2$ & $2$ & $7$ & $7,11$\\
$737$ & $2$ & $2$ & $23$ & $2,13$\\
$945$ & $3$ & $3$ & $2$ & $11,13$\\
$969$ & $5$ & $5$ & $7$ & $11,23$\\
$1026$ & $2$ & $2$ & $7$ & $5,7$\\
$1210$ & $2$ & $2$ & $3$ & $3,7$\\
$1274$ & $6$ & $3$ & $19$ & $17,19$\\
$1298$ & $2$ & $2$ & $37$ & $7,19$\\
$1397$ & $3$ & $3$ & $5$ & $7,13$\\
$1456$ & $5$ & $5$ & $3$ & $5,11$\\
\bottomrule
\end{tabular}
\caption{Data for the proof of Proposition~\ref{prop:notjacobian}.}
\label{tab:notjacobian}
\end{table}

\begin{proposition}\label{prop:notjacobian}
For each of the thirteen isogeny classes in \S\ref{sec:tabulation}
that are represented by Pryms, no abelian surface in the
isogeny class is principally polarized over $\Q$. In particular, none is
isogenous to the Jacobian of a genus $2$ curve over $\Q$.
\end{proposition}
\begin{proof}
Let $A$ be the Prym listed in Table~\ref{tab:notjacobian} (or its quadratic twist when $N=1274$).
Let $d$ be the degree of the corresponding map $X\to C$ and $\ell$ the prime listed with it.
In every case but $N=1274$, $d=\ell$ is prime, so
$A$ has a polarization $\lambda$ of type $(1,d)$, with $\deg_\ell\lambda=1$;
for $N=1274$ we showed above that $A$ has a polarization $\lambda$ with
$\deg_3\lambda=1$. Using
the Frobenius polynomials at the primes listed in Table~\ref{tab:notjacobian},
all of which are primes of good reduction, we verify the hypotheses of Lemma~\ref{lem:parity}
for $A$ and $\ell$. It follows that every polarization over $\Q$ of every
member of the isogeny class has odd $\deg_\ell$ and is not principal.
\end{proof}

\section{Results}\label{sec:results}
In this section we describe the computations underlying
Theorems~\ref{thm:main} and \ref{thm:aux}, analyze their running time,
and highlight some interesting examples.

\subsection{The computation}\label{sec:computation}
For every $N\le1500$ and every choice of local root numbers
$(\epsilon_p)_{p\mid N}$ we ran our implementation of the algorithm of
\S\ref{sec:LPandLLL}, with character twists, to determine all possible
prefixes $(a_1,\ldots,a_{148})$ of $L$-functions of modular abelian
surfaces with the given conductor and local root numbers. We used
$M=\max\{2N,400\}$, linear programming in double-double precision,
and interval arithmetic with $212$ bits of precision. For $144$ of the $2760$
pairs $(N,\epsilon)$ with $121\le N\le1500$, it was faster to use quadratic twists as described in
\S\ref{sec:quadratic}, splitting the computation into cases according to the
conductor exponent, $L$-factor, and root number of the twist at $p$;
in the timings below we always count the faster of the two methods.
We omit $N<121$ from the timings and plots below: our computations confirmed that
there are no modular abelian surfaces over $\Q$ of conductor less than $121$,
and the running times for such $N$ are too small to be meaningful.

For each of the $206$ generic candidates we then extended the prefix
$(a_1,\ldots,a_{148})$ found in the main computation to a prefix of length
at least $1000$, using the lattice-point enumeration of \S\ref{sec:LLL}
with $M$ between $4900$ and $12023$, depending on $N$. This is fast: it took
about $25$ CPU-hours in total, excluding initialization, or less than $10$
minutes per candidate on average.

All told, the computation for $N\le1500$ took about $124$ CPU-years,
or about $135$ CPU-years counting every run that we performed, including
initialization and the slower of the two methods for the $144$ pairs mentioned
above. Here and below, ``CPU time'' means the product of the number of physical
cores (not virtual cores) and elapsed wall time. The computations were run on
Google Cloud Platform using \texttt{c3d} instances with AMD Genoa CPUs
(Zen 4 architecture) and a base clock speed of 2.6 GHz.
The cost is extremely unevenly distributed: conductors $N\le1000$ took
less than $3$ CPU-days in total, and each successive range of $100$
conductors took between about $2.5$ and $15$ times as long as the previous
one, with $115$ CPU-years spent on $1401\le N\le1500$. The single hardest
case, $N=1489$ with $\epsilon=+1$, took $69$ CPU-years (about $56\%$ of the
total) and visited $836$ million nodes, only to prove that there are no
solutions.
The ten hardest pairs $(N,\epsilon)$ account for $93\%$ of the total.

\subsection{Running time}\label{sec:runningtime}
\begin{figure}
\centering
\includegraphics[width=\textwidth]{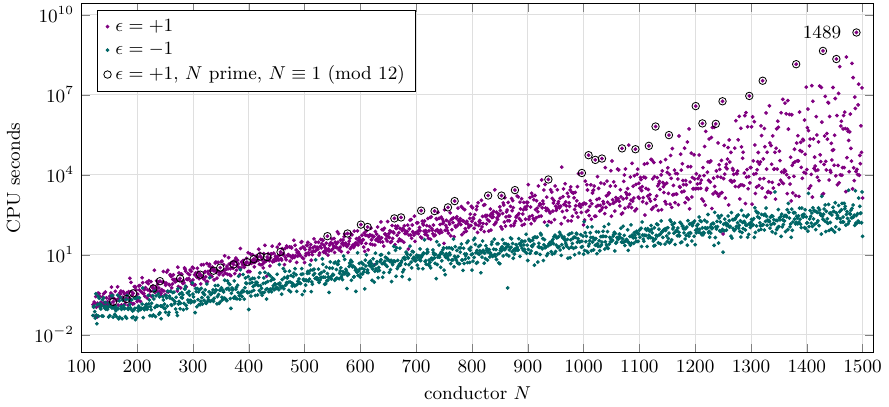}
\caption{Total CPU time in seconds for each conductor $N$ and global root number
$\epsilon$. Circles mark prime $N\equiv1\pmod{12}$ with $\epsilon=+1$.}
\label{fig:times}
\end{figure}

\begin{figure}
\centering
\includegraphics[width=\textwidth]{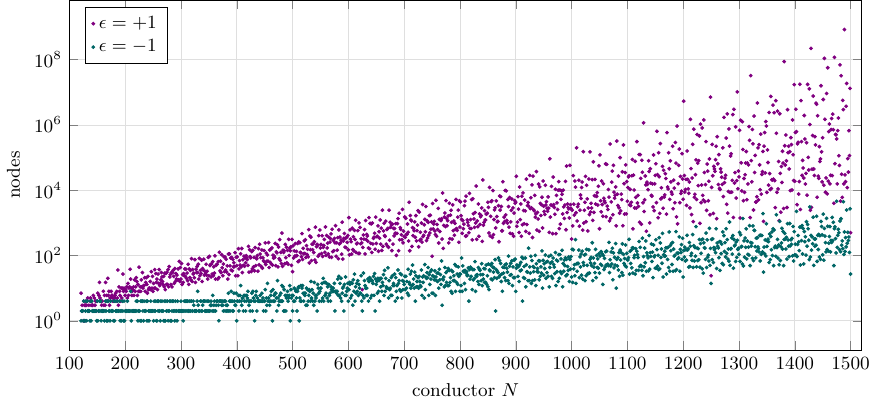}
\caption{Total number of nodes in the search trees for each conductor $N$ and
global root number $\epsilon$.}
\label{fig:nodes}
\end{figure}

\begin{figure}
\centering
\includegraphics[width=\textwidth]{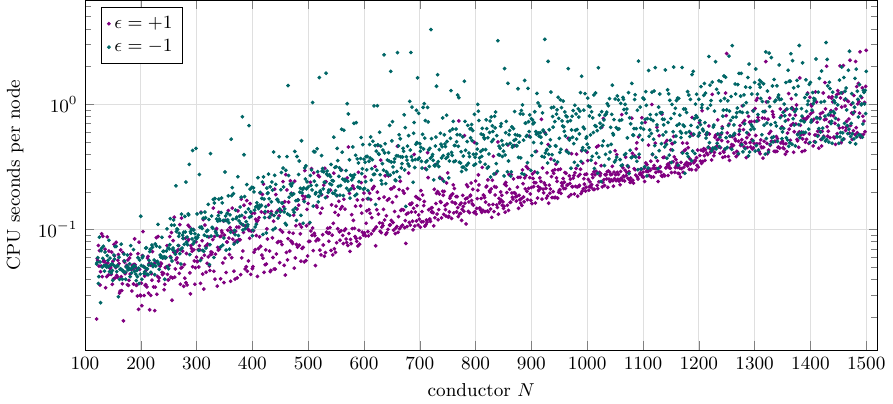}
\caption{Average CPU time per node for each conductor $N$ and global root
number $\epsilon$.}
\label{fig:tpn}
\end{figure}

Figures~\ref{fig:times}--\ref{fig:tpn} show,
for each $N$ and each global root number $\epsilon$, the total CPU time,
the total number of nodes in the search trees, and the average time per node.
The vertical axes are logarithmic, and the roughly linear trends in
Figures~\ref{fig:times} and \ref{fig:nodes} show that over this range the
running time grows exponentially with $N$. Fitting a line to
$\log(\text{time})$ for $500\le N\le1500$, the running time grows by a factor
of about $2.7$ for every increase of $100$ in $N$ when $\epsilon=+1$, and
by a factor of about $1.7$ when $\epsilon=-1$. Most of this comes from the
growth in the number of nodes; the time per node grows only polynomially
(Figure~\ref{fig:tpn}), reflecting the growth in the size of the linear
programs.

The most striking feature of Figure~\ref{fig:times} is the difference
between the two root numbers. Every case with $\epsilon=-1$ took less than
an hour of CPU time, and all of them together took only about $28$ CPU-hours,
whereas the cases with $\epsilon=+1$ account for essentially all of the
$124$ CPU-years. We believe the explanation is as follows. For the trivial
character, the linear relations of \S\ref{sec:LPandLLL} are available only
for $k$ with $(-1)^k\epsilon=-1$. When $\epsilon=-1$ this includes $k=0$, and
$f_0$ is the most concentrated of the test functions, so it gives the
shortest and hence most constraining relation. (Equivalently, the functional
equation forces $L(A,1)=0$ when $\epsilon=-1$, while for $\epsilon=+1$ the
value $L(A,1)$ is unconstrained.) The same reasoning applies to each quadratic
character $\chi$: we gain a relation with $k=0$ only when
$\epsilon_{A\times\chi}=-1$. When $(q,N)=1$, Proposition~\ref{prop:twistedFE}
gives $\epsilon_{A\times\chi}=\chi(N)\epsilon$ for quadratic $\chi$, since
$\tau(\chi)^4=q^2$.

This also explains which conductors are the hardest. If $\epsilon=+1$ and
$N$ is a prime with $N\equiv1\pmod{12}$, then $\chi_{-3}(N)=\chi_{-4}(N)=1$, so
the twists by the two quadratic characters of smallest conductor also have
root number $+1$, and none of the three shortest relations with $k=0$ is
available. Among prime $N\ge500$ with $\epsilon=+1$, those with
$N\equiv1\pmod{12}$ are on average (in the sense of geometric mean)
about $30$ times slower than the trend line, and they are slower on average than primes $N\equiv7$,
$N\equiv5$ and $N\equiv11\pmod{12}$, in that order (about $11$, $6$ and $3$
times slower than the trend, respectively). This is the order one would
predict from which of $\chi_{-3}$ and $\chi_{-4}$ yield a relation with $k=0$.
Prime conductors are the hardest in general, since composite conductors
benefit from the reduced conductors of twists in
Proposition~\ref{prop:twistedFE}. The eight most expensive pairs
$(N,\epsilon)$ all have $\epsilon=+1$ and $N\ge1381$ prime, and four of them,
$N=1489$, $1429$, $1453$ and $1381$, have $N\equiv1\pmod{12}$.

\subsection{The effect of twists}\label{sec:twisteffect}
\begin{figure}
\centering
\includegraphics[width=\textwidth]{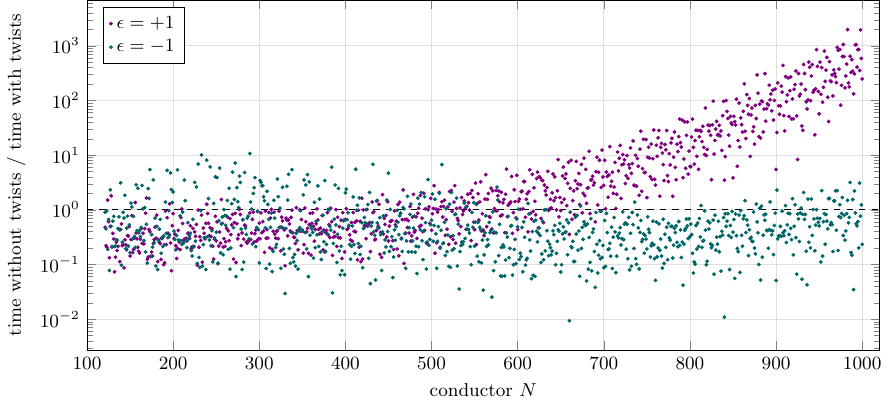}
\caption{Ratio of the CPU time without character twists to the CPU time with
character twists, for $N\le1000$.}
\label{fig:notwist}
\end{figure}

For $N\le1000$ we also ran the computation without character twists,
using only the functional equation of $L(A,s)$ itself (and hence only the
global root number $\epsilon$). Figure~\ref{fig:notwist} shows the ratio of
the running times. For $\epsilon=+1$ and $N\lesssim600$ the two methods are
comparable, but beyond that the version without twists becomes rapidly
more expensive, and for $N$ near $1000$ it is typically several hundred
times slower; overall it took $194$ times as long. For $\epsilon=-1$, the version
without twists is actually faster, by a factor of about $2$ overall, since
the additional relations increase the cost of each node without
substantially reducing the size of the tree.

The computation without twists terminated for every $N\le1000$. For
$N\le938$ it produced exactly the same prefixes of length $148$ as the
computation with twists, while for $939\le N\le999$ it also produced $36$
further prefixes, spread over $20$ conductors. These are examples of the
phantom $L$-functions discussed below. Extending them, still without twists
and with the same truncation $M=2N$, eliminated $34$ of them at length $200$
and the remaining two at length $400$. Thus, even without twists, our
algorithm determines exactly the same prefixes as with twists for every
$N\le1000$.

\subsection{Phantom \texorpdfstring{$L$}{L}-functions}\label{sec:phantoms}
The hardest cases often lead to \emph{phantom $L$-functions}: branches of
the search tree that satisfy all of the constraints for a surprisingly long
time before eventually being pruned. They are what make the hardest cases
expensive. For instance, the $836$ million nodes for $N=1489$ and
$\epsilon=+1$ all lie on branches that are eventually pruned, since there
is no solution. The spurious prefixes found without twists for
$939\le N\le999$ show that phantoms can survive to length $148$ when we
use fewer relations.

The most persistent phantoms survive the entire search, even with twists.
For $N=1489$ and $\epsilon=+1$ we split the search into $96548$ independent
subtrees by fixing $(a_1,\ldots,a_{16})$ (and longer prefixes at later
stages). Two of these subtrees produced a ``solution'', i.e.\ a prefix
$(a_1,\ldots,a_{148})$ satisfying every constraint with $M=2N$. One of them,
beginning $(1,1,0,-2,-1,0,-2,-3,\ldots)$, was found after
$163789$ nodes and about $5\times10^5$ CPU-seconds in its subtree. Neither is
the prefix of an $L$-function: rerunning the algorithm from each of them with
$M=4500$ eliminated the one beginning $(1,1,0,-2,\ldots)$ at the first node
and the other after five nodes. Similar phantoms survived the main computation for $N=1369$, $1429$
(three of them), $1459$ and $1486$ (two of them), all with $\epsilon=+1$,
and each was eliminated in the same way, with $M$ between $4000$ and $10000$.

\subsection{Completeness}\label{sec:completenessresults}
We have verified that our tabulation is complete assuming modularity of
abelian surfaces and GRH for $\GL(4)\times\GL(4)$ Rankin--Selberg
$L$-functions. Precisely, we have unconditionally determined all possible
values of the conductor $N$ and the prefix $(a_1,\ldots,a_{1000})$ that a
modular abelian surface of conductor $\le1500$ can have. In every case we
found an abelian surface with matching data, assuming that it satisfies the
Hasse--Weil conjecture. (This is sometimes necessary, since we do not have
complete algorithms to determine the local invariants at ramified primes in
every case; see \S\ref{sec:localdata}.) In post-processing we extended the
prefixes as needed to determine the local root numbers and $L$-polynomials
at the primes $p\mid N$ in all cases. Although this is not strictly necessary,
it simplified the implementation of Proposition~\ref{prop:RS}. Under GRH this
information more than suffices to distinguish all the modular $L$-functions
of conductor $\le1500$.

Moreover, we were able to remove the GRH assumption for $911$ of the
$1059$ isogeny classes, including all $N\le664$ and some generic classes
well beyond the scope of the Siegel modular form tabulation, such as
the class of conductor $1476$. We used Corollary~\ref{cor:RSweil}
for the seven Weil restrictions listed in \S\ref{sec:weiltable},
and the more general remark following Lemma~\ref{lem:sABweil}
to treat nine additional classes. We also used linear programming
as described in \S\ref{sec:eflp} for $65$ classes. The hardest was
$\href{https://www.lmfdb.org/EllipticCurve/Q/27a/}{\mathtt{27a}}\times\href{https://www.lmfdb.org/EllipticCurve/Q/50a/}{\mathtt{50a}}$
of conductor $1350$, which would otherwise need a prefix of length
$\approx34000$; with linear programming we managed with a prefix of
length $M=4500$, using a system out to $M'=90000$. This completed the
unconditional treatment of all nongeneric modular surfaces.
(It is almost possible to remove the word ``modular'' from the previous sentence:
by \cite[Theorem~10.2.1]{BCGP}, all nongeneric isogeny classes
of type other than $\mathbf{B}(C_2)$, in the notation of \cite{FKRS},
are modular.)

We also obtain an unconditional result in some generic
cases: for each pair
\[
(N,\epsilon)\in\{(277,1),(353,1),(427,1),(587,\pm1),(623,1),(743,-1),
(925,1),(971,-1),(1445,1)\},
\]
there is exactly one generic isogeny class of modular abelian surfaces of
conductor $N$ and root number $\epsilon$, and it includes a Jacobian. The
smallest of these, $N=277$, is the smallest generic conductor for which
everything is proven; modularity in that case is proven in \cite{BPPTVY}. The
largest, $N=1445$, is the largest generic conductor with \checkmark{} marks
in both columns of the table in \S\ref{sec:jacobians}.

\subsection{Conductors and local factors}\label{sec:localdata}
To match an abelian surface with an $L$-function prefix we need its conductor
and its $L$-factors at the bad primes, as well as its $L$-polynomials at good
primes. For Jacobians of genus $2$ curves, \texttt{PARI} \cite{PARI} computes
the $L$-factors and conductor exponents at all odd primes. At $p=2$ for
Jacobians with $2\mid\Delta$, and at every bad prime for the Prym varieties,
we used a separate program, \texttt{badfactors}. Given the possible bad primes (the
primes dividing the discriminant $\Delta$ of the curve) together with upper
bounds for the conductor exponents (from Propositions~\ref{prop:swan}
and~\ref{prop:discriminants} and \cite{Brumer-Kramer-conductor}), and the Dirichlet coefficients $a_n$ for
$n$ coprime to $\Delta$, which are computed from point counts, \texttt{badfactors}
enumerates all conductors $N$ in the allowed range, both global root numbers,
and all $L$-factors at the bad primes consistent with
Proposition~\ref{prop:swan}. It then tests the functional equation
\eqref{hasse-weil} for each of them by bounding each unknown $a_q$ as in
\eqref{aqinterval}, with a single fixed test function in place of the
optimized combinations of \S\ref{sec:LP}, using interval arithmetic and pruning
branches as in the main algorithm. This generalizes the method of
\cite[\S5.2]{BSSVY}, which treats only $p=2$ and tests every candidate
conductor, root number and $L$-factor exhaustively. Thus,
\emph{assuming the Hasse--Weil conjecture} for the given surface, it
determines the conductor and bad $L$-factors whenever there is a unique
surviving branch.

For the unconditional results in which we prove modularity, we have to be
careful to avoid circular reasoning, since the Hasse--Weil conjecture is a
consequence of modularity. The case $N=623$ requires special treatment for this
reason: the Jacobian has good reduction at $2$ but the curve does not, so
we use an isogenous Prym variety with good reduction at $2$ to compute the conductor and $L$-factor
there, which is needed to apply \cite{BCGP}.
Specifically, the smooth plane quartic
\[
X\colon -x^3y-x^2y^2-x^2z^2-xy^3+xy^2z+y^3z-y^2z^2+yz^3=0
\]
has discriminant $-7\cdot89^2$ and covers the elliptic curve
$E=\href{https://www.lmfdb.org/EllipticCurve/Q/89a1/}{\mathtt{89a1}}$,
so $\Jac(X)\sim E\times P$ for an abelian surface $P$ with good
reduction at $2$. From $X$ we constructed explicitly a genus $2$ curve whose
Jacobian is isogenous to $P$, and it is isomorphic to our curve of conductor
$623$. Hence the Jacobian has good reduction at $2$, with the same $L$-factor
there as $P$, and since the odd part of its conductor is $623$, the conductor
is exactly $623$.

Later we determine the local root numbers. Usually the Hasse--Weil
conjecture suffices for this, because the $L$-factors indicate semistable
reduction at all but at most one prime $p\mid N$, and the remaining local root
number is then determined by the global one. However, there are three generic
cases where we need to use the main algorithm and assume modularity, with
conductors $1176$, $1225$ and $1352$.

\subsection{Existence of the Prym varieties}\label{sec:prymexistence}
For each genus $3$ curve $X$ in the table of Pryms in \S\ref{sec:tabulation},
we must show that there is a morphism $X\to C$ over $\Q$ onto a genus $1$ curve $C$,
so that $\Jac(X)\sim \Jac(C)\times A$ for an abelian surface
$A$ with $L(A,s)=L(X,s)/L(C,s)$. We did this using the methods of
\cite{CMSV}, implemented in \texttt{Magma} \cite{Magma}. These methods first
find the elliptic factor numerically, from the period matrix of $X$, and then
compute an explicit correspondence between $X$ and $C$ and verify it
algebraically. This yields an explicit morphism $X\to C$ over $\Q$ in each
case, from which we read off its degree $d$ (shown in Table~\ref{tab:notjacobian}).
For $N=1274$ the Prym is a quadratic twist of the target
abelian surface $A$, which suffices to prove its existence.
The Magma script \texttt{verify\_covers.m} in the repository \cite{repo}
associated to this paper can be used to verify these morphisms.
The coefficients $a_n$ of $L(A,s)$ for $n$ coprime to $\Delta$ then follow
from point counts on $X$ and $C$, and the local data at the remaining
primes from \texttt{badfactors}, as above.

\subsection{Proof of Theorem~\ref{thm:aux}}\label{sec:auxproof}
In each case we ran the main algorithm for every conductor in the given
range and every choice of local root numbers.

(i) For $N\mid2^{11}$, the computation is feasible with quadratic twists
by $-4$, $8$, and $-8$. All of the resulting $L$-functions turn out to be
reducible, so modularity comes for free, and we can remove GRH. This
proves that Visser's table \cite[Ch.~6]{Visser} is complete up to conductor
$2^{11}$.

(ii) For $N\mid3^6$ the same reasoning applies: all of the $L$-functions are
reducible, so modularity comes for free and we can remove GRH. For $N=3^7$
we would need a prefix of length $\approx254000$ to remove GRH with
Proposition~\ref{prop:RS} as it stands, so our result is conditional on GRH;
the finer local analysis suggested in \S\ref{sec:future} should remove this
condition. The genus $2$ curve
$y^2+(x^3+1)y=-1$ has conductor $3^7$, and the automorphism
$(x,y)\mapsto(\zeta_3x,y)$ induces an automorphism of order $3$ of its
Jacobian over $\Q(\zeta_3)$,
which is incompatible with Galois types $\mathbf{A}$ and $\mathbf{B}(C_2)$;
modularity then follows from \cite[Theorem~10.2.1]{BCGP}. (In fact the
Galois type is $\mathbf{E}(D_3)$, and the Jacobian is geometrically
isogenous to the square of an elliptic curve without complex
multiplication, but we do not need this.)

(iii) For $N\mid5^5$, the only isogeny class is represented by the Jacobian
of $y^2+y=x^5$. This curve has complex multiplication by $\Q(\zeta_5)$, and
Weil \cite{Weil} expressed its $L$-function in terms of a Hecke character of
$\Q(\zeta_5)$; its modularity then follows by quadratic induction
\cite{Arthur-Clozel}. Its $L$-function is irreducible, but we can still
remove GRH by extending the prefix to length $2400$. This relies crucially on
the improvement of Bisatt and Paterson \cite{Bisatt-Paterson} to the
Rankin--Selberg conductor bound (the term $p-1$ in Lemma~\ref{sABbound}).
This is the largest conductor that we treat.

(iv) By Proposition~\ref{prop:swan},
an abelian surface with good reduction outside of $\{7\}$ has Swan conductor
$0$ at $7$, and hence conductor dividing $7^4$.
All of the $L$-functions of conductor dividing $7^4$ turn out to be reducible,
so once again modularity comes for free and we can remove GRH.

\subsection{Tabulation}\label{sec:tabulation}
The tables in this section list all isogeny classes of abelian surfaces of
conductor $\le1500$ that do not arise from products of elliptic curves,
i.e.\ lines (ii)--(iv) in Theorem~\ref{thm:main}, with line (iv) further
divided between isogeny classes that are represented by
Jacobians, and those that only occur as Prym varieties.

Each row lists the conductor $N$, its factorization, the local
root numbers $(\epsilon_p)$ at primes $p\mid N$, and a (sometimes
conjectural) motivic source for the isogeny class, with links to the
$L$-functions and Modular Forms Database (LMFDB) \cite{lmfdb} when available.
A \checkmark{} in the ``mod.'' column indicates
that modularity is known for the isogeny class, using results from
\cite{Freitas-LeHung-Siksek,Caraiani-Newton} for Weil restrictions and
\cite{BPPTVY,Berger-Klosin,BCGP} for generic surfaces. A \checkmark{}
in the ``unc.'' column indicates that the completeness check does not
depend on GRH, so we know unconditionally that there is at most one
isogeny class of modular abelian surfaces with matching values of $N$,
$(\epsilon_p)_{p\mid N}$, and $(a_2,a_3,a_5)$.  When the column contains
\checkmark*, the same conclusion holds provided that the given Jacobian
or Prym is modular. In particular, when a row has \checkmark{}
marks in both columns, we know unconditionally that there is exactly
one corresponding isogeny class of modular abelian surfaces.

\renewcommand{\arraystretch}{0.7}

\subsubsection{Newforms with quadratic coefficients}\label{sec:newforms}
\begin{longtable}{lcccl|lcccl}
$N$ & $(\epsilon_p)$ & mod.\ & unc.\ & newform & $N$ & $(\epsilon_p)$ & mod.\ & unc.\ & newform \\ \hline
{\tiny $169=13^2$} & {\tiny $+$} & {\tiny \checkmark} & {\tiny \checkmark} & {\tiny \href{https://www.lmfdb.org/ModularForm/GL2/Q/holomorphic/13/2/e/a}{\texttt{13.2.e.a}}} & {\tiny $841=29^2$} & {\tiny $+$} & {\tiny \checkmark} & {\tiny \checkmark} & {\tiny \href{https://www.lmfdb.org/ModularForm/GL2/Q/holomorphic/29/2/b/a}{\texttt{29.2.b.a}}}\\
{\tiny $256=2^8$} & {\tiny $+$} & {\tiny \checkmark} & {\tiny \checkmark} & {\tiny \href{https://www.lmfdb.org/ModularForm/GL2/Q/holomorphic/16/2/e/a}{\texttt{16.2.e.a}}} & {\tiny $900=2^2\cdot3^2\cdot5^2$} & {\tiny $+\,+\,+$} & {\tiny \checkmark} & {\tiny \checkmark} & {\tiny \href{https://www.lmfdb.org/ModularForm/GL2/Q/holomorphic/30/2/c/a}{\texttt{30.2.c.a}}}\\
{\tiny $324=2^2\cdot3^4$} & {\tiny $+\,+$} & {\tiny \checkmark} & {\tiny \checkmark} & {\tiny \href{https://www.lmfdb.org/ModularForm/GL2/Q/holomorphic/18/2/c/a}{\texttt{18.2.c.a}}} & {\tiny $961=31^2$} & {\tiny $+$} & {\tiny \checkmark} & {\tiny \checkmark} & {\tiny \href{https://www.lmfdb.org/ModularForm/GL2/Q/holomorphic/31/2/a/a}{\texttt{31.2.a.a}}}\\
{\tiny $400=2^4\cdot5^2$} & {\tiny $-\,-$} & {\tiny \checkmark} & {\tiny \checkmark} & {\tiny \href{https://www.lmfdb.org/ModularForm/GL2/Q/holomorphic/20/2/e/a}{\texttt{20.2.e.a}}} & {\tiny $1089=3^2\cdot11^2$} & {\tiny $-\,-$} & {\tiny \checkmark} & {\tiny \checkmark} & {\tiny \href{https://www.lmfdb.org/ModularForm/GL2/Q/holomorphic/33/2/d/a}{\texttt{33.2.d.a}}}\\
{\tiny $441=3^2\cdot7^2$} & {\tiny $+\,+$} & {\tiny \checkmark} & {\tiny \checkmark} & {\tiny \href{https://www.lmfdb.org/ModularForm/GL2/Q/holomorphic/21/2/e/a}{\texttt{21.2.e.a}}} & {\tiny $1156=2^2\cdot17^2$} & {\tiny $+\,+$} & {\tiny \checkmark} & {\tiny \checkmark} & {\tiny \href{https://www.lmfdb.org/ModularForm/GL2/Q/holomorphic/34/2/b/a}{\texttt{34.2.b.a}}}\\
{\tiny $441=3^2\cdot7^2$} & {\tiny $-\,-$} & {\tiny \checkmark} & {\tiny \checkmark} & {\tiny \href{https://www.lmfdb.org/ModularForm/GL2/Q/holomorphic/21/2/g/a}{\texttt{21.2.g.a}}} & {\tiny $1156=2^2\cdot17^2$} & {\tiny $+\,+$} & {\tiny \checkmark} & {\tiny \checkmark} & {\tiny \href{https://www.lmfdb.org/ModularForm/GL2/Q/holomorphic/34/2/c/a}{\texttt{34.2.c.a}}}\\
{\tiny $529=23^2$} & {\tiny $+$} & {\tiny \checkmark} & {\tiny \checkmark} & {\tiny \href{https://www.lmfdb.org/ModularForm/GL2/Q/holomorphic/23/2/a/a}{\texttt{23.2.a.a}}} & {\tiny $1156=2^2\cdot17^2$} & {\tiny $+\,+$} & {\tiny \checkmark} & {\tiny \checkmark} & {\tiny \href{https://www.lmfdb.org/ModularForm/GL2/Q/holomorphic/34/2/c/b}{\texttt{34.2.c.b}}}\\
{\tiny $576=2^6\cdot3^2$} & {\tiny $+\,+$} & {\tiny \checkmark} & {\tiny \checkmark} & {\tiny \href{https://www.lmfdb.org/ModularForm/GL2/Q/holomorphic/24/2/d/a}{\texttt{24.2.d.a}}} & {\tiny $1225=5^2\cdot7^2$} & {\tiny $+\,+$} & {\tiny \checkmark} & {\tiny \checkmark} & {\tiny \href{https://www.lmfdb.org/ModularForm/GL2/Q/holomorphic/35/2/a/b}{\texttt{35.2.a.b}}}\\
{\tiny $576=2^6\cdot3^2$} & {\tiny $-\,-$} & {\tiny \checkmark} & {\tiny \checkmark} & {\tiny \href{https://www.lmfdb.org/ModularForm/GL2/Q/holomorphic/24/2/f/a}{\texttt{24.2.f.a}}} & {\tiny $1225=5^2\cdot7^2$} & {\tiny $+\,+$} & {\tiny \checkmark} & {\tiny \checkmark} & {\tiny \href{https://www.lmfdb.org/ModularForm/GL2/Q/holomorphic/35/2/b/a}{\texttt{35.2.b.a}}}\\
{\tiny $676=2^2\cdot13^2$} & {\tiny $+\,+$} & {\tiny \checkmark} & {\tiny \checkmark} & {\tiny \href{https://www.lmfdb.org/ModularForm/GL2/Q/holomorphic/26/2/b/a}{\texttt{26.2.b.a}}} & {\tiny $1296=2^4\cdot3^4$} & {\tiny $+\,+$} & {\tiny \checkmark} & {\tiny \checkmark} & {\tiny \href{https://www.lmfdb.org/ModularForm/GL2/Q/holomorphic/36/2/e/a}{\texttt{36.2.e.a}}}\\
{\tiny $676=2^2\cdot13^2$} & {\tiny $+\,+$} & {\tiny \checkmark} & {\tiny \checkmark} & {\tiny \href{https://www.lmfdb.org/ModularForm/GL2/Q/holomorphic/26/2/c/a}{\texttt{26.2.c.a}}} & {\tiny $1296=2^4\cdot3^4$} & {\tiny $-\,-$} & {\tiny \checkmark} & {\tiny \checkmark} & {\tiny \href{https://www.lmfdb.org/ModularForm/GL2/Q/holomorphic/36/2/b/a}{\texttt{36.2.b.a}}}\\
{\tiny $784=2^4\cdot7^2$} & {\tiny $+\,+$} & {\tiny \checkmark} & {\tiny \checkmark} & {\tiny \href{https://www.lmfdb.org/ModularForm/GL2/Q/holomorphic/28/2/e/a}{\texttt{28.2.e.a}}} & {\tiny $1369=37^2$} & {\tiny $+$} & {\tiny \checkmark} & {\tiny \checkmark} & {\tiny \href{https://www.lmfdb.org/ModularForm/GL2/Q/holomorphic/37/2/b/a}{\texttt{37.2.b.a}}}\\
{\tiny $784=2^4\cdot7^2$} & {\tiny $-\,-$} & {\tiny \checkmark} & {\tiny \checkmark} & {\tiny \href{https://www.lmfdb.org/ModularForm/GL2/Q/holomorphic/28/2/d/a}{\texttt{28.2.d.a}}} & {\tiny $1369=37^2$} & {\tiny $+$} & {\tiny \checkmark} & {\tiny \checkmark} & {\tiny \href{https://www.lmfdb.org/ModularForm/GL2/Q/holomorphic/37/2/c/a}{\texttt{37.2.c.a}}}\\
{\tiny $841=29^2$} & {\tiny $+$} & {\tiny \checkmark} & {\tiny \checkmark} & {\tiny \href{https://www.lmfdb.org/ModularForm/GL2/Q/holomorphic/29/2/a/a}{\texttt{29.2.a.a}}} & {\tiny $1444=2^2\cdot19^2$} & {\tiny $+\,+$} & {\tiny \checkmark} & {\tiny \checkmark} & {\tiny \href{https://www.lmfdb.org/ModularForm/GL2/Q/holomorphic/38/2/c/a}{\texttt{38.2.c.a}}}\\
\hline\end{longtable}
 
\subsubsection{Weil restrictions}\label{sec:weiltable}
\begin{longtable}{lcccll}
$N$ & $(\epsilon_p)$ & mod.\ & unc.\ & field & curve\\ \hline
{\tiny $657=3^2\cdot73$} & {\tiny $-\,-$} & {\tiny \checkmark} & {\tiny \checkmark} & {\tiny $\Q(\sqrt{-3})$} & {\tiny \href{https://www.lmfdb.org/EllipticCurve/2.0.3.1/73.1/a/3}{\texttt{73.1-a3}}}\\
{\tiny $775=5^2\cdot31$} & {\tiny $+\,+$} & {\tiny \checkmark} & {\tiny \checkmark} & {\tiny $\Q(\sqrt{5})$} & {\tiny \href{https://www.lmfdb.org/EllipticCurve/2.2.5.1/31.1/a/1}{\texttt{31.1-a1}}}\\
{\tiny $1025=5^2\cdot41$} & {\tiny $+\,+$} & {\tiny \checkmark} & {\tiny \checkmark} & {\tiny $\Q(\sqrt{5})$} & {\tiny \href{https://www.lmfdb.org/EllipticCurve/2.2.5.1/41.1/a/1}{\texttt{41.1-a1}}}\\
{\tiny $1040=2^4\cdot5\cdot13$} & {\tiny $-\,+\,-$} & {\tiny \checkmark} & {\tiny \checkmark} & {\tiny $\Q(\sqrt{-1})$} & {\tiny \href{https://www.lmfdb.org/EllipticCurve/2.0.4.1/65.2/a/5}{\texttt{65.2-a5}}}\\
{\tiny $1088=2^6\cdot17$} & {\tiny $+\,+$} & {\tiny \checkmark} & {\tiny \checkmark} & {\tiny $\Q(\sqrt{2})$} & {\tiny \href{https://www.lmfdb.org/EllipticCurve/2.2.8.1/17.1/a/4}{\texttt{17.1-a4}}}\\
{\tiny $1116=2^2\cdot3^2\cdot31$} & {\tiny $+\,-\,-$} & {\tiny \checkmark} & {\tiny \checkmark} & {\tiny $\Q(\sqrt{-3})$} & {\tiny \href{https://www.lmfdb.org/EllipticCurve/2.0.3.1/124.1/a/2}{\texttt{124.1-a2}}}\\
{\tiny $1375=5^3\cdot11$} & {\tiny $+\,+$} & {\tiny \checkmark} & {\tiny \checkmark} & {\tiny $\Q(\sqrt{5})$} & {\tiny \href{https://www.lmfdb.org/EllipticCurve/2.2.5.1/55.1/a/3}{\texttt{55.1-a3}}}\\\hline
\end{longtable}
 
\subsubsection{Jacobians}\label{sec:jacobians}
Each genus $2$ curve is given by an equation of the form
$y^2+h(x)y=f(x)$, where $h,f\in\Z[x]$, $\deg{h}\le3$, $\deg{f}\le6$,
$\deg(4f+h^2)\in\{5,6\}$, and $h$ has coefficients in $\{0,1\}$. In every
case the listed curve is chosen to minimize the height of $f$ (largest
coefficient in absolute value) within its isogeny class; we used
 \cite{vBCCK} to enumerate the Jacobians in each isogeny class.

\begin{longtable}{lcccl}
$N$ & $(\epsilon_p)$ & mod.\ & unc.\ & genus $2$ curve \\ \hline
{\tiny $249=3\cdot83$} & {\tiny $-\,-$} & & {\tiny \checkmark\phantom{*}}& {\tiny \href{https://www.lmfdb.org/Genus2Curve/Q/249/a/249/1}{$y^2+(x^3+1)y=-x^5+x^4-x^3$}} \\
{\tiny $277=277$} & {\tiny $+$} & {\tiny \checkmark} & {\tiny \checkmark\phantom{*}}& {\tiny \href{https://www.lmfdb.org/Genus2Curve/Q/277/a/277/1}{$y^2+(x^3+x^2+x+1)y=-x^2-x$}} \\
{\tiny $295=5\cdot59$} & {\tiny $+\,+$} & & {\tiny \checkmark\phantom{*}}& {\tiny \href{https://www.lmfdb.org/Genus2Curve/Q/295/a/295/1}{$y^2+(x^3+1)y=-x^3-x^2$}} \\
{\tiny $349=349$} & {\tiny $+$} & & {\tiny \checkmark\phantom{*}}& {\tiny \href{https://www.lmfdb.org/Genus2Curve/Q/349/a/349/1}{$y^2+(x^3+x^2+x+1)y=-x^5-x^3-x^2-x$}} \\
{\tiny $353=353$} & {\tiny $+$} & {\tiny \checkmark} & {\tiny \checkmark\phantom{*}}& {\tiny \href{https://www.lmfdb.org/Genus2Curve/Q/353/a/353/1}{$y^2+(x^3+x+1)y=-x^3+x^2-x$}} \\
{\tiny $388=2^2\cdot97$} & {\tiny $+\,+$} & & {\tiny \checkmark\phantom{*}}& {\tiny \href{https://www.lmfdb.org/Genus2Curve/Q/388/a/776/1}{$y^2+(x^3+x+1)y=-x^4-x^3+2x^2-2x$}} \\
{\tiny $389=389$} & {\tiny $+$} & & {\tiny \checkmark\phantom{*}}& {\tiny \href{https://www.lmfdb.org/Genus2Curve/Q/389/a/389/2}{$y^2+(x+1)y=-x^5+2x^4-2x^3+x^2-x$}} \\
{\tiny $394=2\cdot197$} & {\tiny $-\,-$} & & {\tiny \checkmark\phantom{*}}& {\tiny \href{https://www.lmfdb.org/Genus2Curve/Q/394/a/3152/1}{$y^2+(x+1)y=x^5-x$}} \\
{\tiny $427=7\cdot61$} & {\tiny $+\,+$} & {\tiny \checkmark} & {\tiny \checkmark\phantom{*}}& {\tiny \href{https://www.lmfdb.org/Genus2Curve/Q/427/a/2989/1}{$y^2+(x^3+1)y=-4x^6-4x^5+4x^4+4x^3-x^2-x$}} \\
{\tiny $461=461$} & {\tiny $+$} & & {\tiny \checkmark*}& {\tiny \href{https://www.lmfdb.org/Genus2Curve/Q/461/a/461/1}{$y^2+(x^3+x^2+x+1)y=-3x^6-3x^5+2x^4+x^3-2x^2-x$}} \\
{\tiny $464=2^4\cdot29$} & {\tiny $+\,+$} & & {\tiny \checkmark*}& {\tiny \href{https://www.lmfdb.org/Genus2Curve/Q/464/a/464/1}{$y^2+(x+1)y=-x^6+2x^5-2x^4+x^3-x$}} \\
{\tiny $472=2^3\cdot59$} & {\tiny $+\,+$} & & {\tiny \checkmark*}& {\tiny \href{https://www.lmfdb.org/Genus2Curve/Q/472/a/944/1}{$y^2+(x+1)y=-2x^5+2x^4+x^3-x^2-x$}} \\
{\tiny $523=523$} & {\tiny $+$} & & {\tiny \checkmark*}& {\tiny \href{https://www.lmfdb.org/Genus2Curve/Q/523/a/523/1}{$y^2+(x+1)y=-x^5-x^4+x^3-x$}} \\
{\tiny $555=3\cdot5\cdot37$} & {\tiny $-\,-\,+$} & & {\tiny \checkmark*}& {\tiny \href{https://www.lmfdb.org/Genus2Curve/Q/555/a/8325/1}{$y^2+(x+1)y=-3x^5-2x^4+4x^3+x^2-2x$}} \\
{\tiny $574=2\cdot7\cdot41$} & {\tiny $-\,-\,+$} & & {\tiny \checkmark*}& {\tiny \href{https://www.lmfdb.org/Genus2Curve/Q/574/a/293888/1}{$y^2+(x^2+x)y=-x^5-x^4-x^3-3x^2-x+1$}} \\
{\tiny $587=587$} & {\tiny $+$} & {\tiny \checkmark} & {\tiny \checkmark\phantom{*}}& {\tiny $y^2+(x^3+x+1)y=-x^6+4x^4+x^3+2x^2-14x+14$} \\
{\tiny $587=587$} & {\tiny $-$} & {\tiny \checkmark} & {\tiny \checkmark\phantom{*}}& {\tiny \href{https://www.lmfdb.org/Genus2Curve/Q/587/a/587/1}{$y^2+(x^3+x+1)y=-x^2-x$}} \\
{\tiny $597=3\cdot199$} & {\tiny $-\,-$} & & {\tiny \checkmark*}& {\tiny \href{https://www.lmfdb.org/Genus2Curve/Q/597/a/597/1}{$y^2+(x^3+x^2+x+1)y=-x^3-2x^2-2x-1$}} \\
{\tiny $603=3^2\cdot67$} & {\tiny $+\,+$} & & {\tiny \checkmark\phantom{*}}& {\tiny \href{https://www.lmfdb.org/Genus2Curve/Q/603/a/603/2}{$y^2+(x^2+1)y=-x^5+x^3-x$}} \\
{\tiny $604=2^2\cdot151$} & {\tiny $-\,-$} & & {\tiny \checkmark\phantom{*}}& {\tiny \href{https://www.lmfdb.org/Genus2Curve/Q/604/a/9664/2}{$y^2+(x^3+1)y=-x^5+x^4+x^3-x^2$}} \\
{\tiny $623=7\cdot89$} & {\tiny $-\,-$} & {\tiny \checkmark} & {\tiny \checkmark\phantom{*}}& {\tiny $y^2=-7x^5-13x^4-5x^3-15x^2-16x$} \\
{\tiny $633=3\cdot211$} & {\tiny $+\,+$} & & {\tiny \checkmark*}& {\tiny $y^2=7x^6-3x^5+3x^4-5x^3+5x^2-x$} \\
{\tiny $644=2^2\cdot7\cdot23$} & {\tiny $+\,+\,+$} & & {\tiny \checkmark\phantom{*}}& {\tiny \href{https://www.lmfdb.org/Genus2Curve/Q/644/b/14812/1}{$y^2+(x^3+1)y=-x^6+x^5+5x^4+3x^3-x^2-x$}} \\
{\tiny $688=2^4\cdot43$} & {\tiny $-\,-$} & & {\tiny \checkmark\phantom{*}}& {\tiny \href{https://www.lmfdb.org/Genus2Curve/Q/688/a/2752/1}{$y^2+(x^3+x^2+x+1)y=-x^5-2x^2-x$}} \\
{\tiny $691=691$} & {\tiny $+$} & {\tiny \checkmark} & & {\tiny \href{https://www.lmfdb.org/Genus2Curve/Q/691/a/691/1}{$y^2+(x+1)y=-x^5+x^3-x^2-x$}} \\
{\tiny $704=2^6\cdot11$} & {\tiny $-\,-$} & & & {\tiny \href{https://www.lmfdb.org/Genus2Curve/Q/704/a/45056/1}{$y^2+(x^3+x^2+x+1)y=-2x^5+x^4+x^3-2x^2-x-1$}} \\
{\tiny $708=2^2\cdot3\cdot59$} & {\tiny $+\,+\,+$} & & {\tiny \checkmark\phantom{*}}& {\tiny \href{https://www.lmfdb.org/Genus2Curve/Q/708/a/2832/1}{$y^2+(x^2+x+1)y=-x^5-x^3-x$}} \\
{\tiny $709=709$} & {\tiny $+$} & {\tiny \checkmark} & & {\tiny \href{https://www.lmfdb.org/Genus2Curve/Q/709/a/709/1}{$y^2+x^2y=x^5-2x^4+x$}} \\
{\tiny $713=23\cdot31$} & {\tiny $+\,+$} & & & {\tiny \href{https://www.lmfdb.org/Genus2Curve/Q/713/b/713/1}{$y^2+(x^3+x+1)y=-x^4-x^3-x$}} \\
{\tiny $713=23\cdot31$} & {\tiny $+\,-$} & & {\tiny \checkmark*}& {\tiny \href{https://www.lmfdb.org/Genus2Curve/Q/713/a/713/1}{$y^2+(x^3+x+1)y=-x^5-x$}} \\
{\tiny $731=17\cdot43$} & {\tiny $+\,+$} & {\tiny \checkmark} & & {\tiny \href{https://www.lmfdb.org/Genus2Curve/Q/731/a/12427/1}{$y^2+(x+1)y=-3x^6+x^5+2x^2-2x$}} \\
{\tiny $741=3\cdot13\cdot19$} & {\tiny $+\,+\,+$} & & & {\tiny \href{https://www.lmfdb.org/Genus2Curve/Q/741/a/28899/1}{$y^2+(x+1)y=3x^5-x^4+2x^2-2x$}} \\
{\tiny $743=743$} & {\tiny $-$} & {\tiny \checkmark} & {\tiny \checkmark\phantom{*}}& {\tiny \href{https://www.lmfdb.org/Genus2Curve/Q/743/a/743/1}{$y^2+(x^3+x+1)y=-x^4-x^3+x^2-x$}} \\
{\tiny $745=5\cdot149$} & {\tiny $-\,-$} & & & {\tiny \href{https://www.lmfdb.org/Genus2Curve/Q/745/a/745/1}{$y^2+(x^3+x+1)y=-x$}} \\
{\tiny $760=2^3\cdot5\cdot19$} & {\tiny $-\,+\,-$} & & & {\tiny $y^2=-2x^5-x^4+6x^3+5x^2-4x-4$} \\
{\tiny $762=2\cdot3\cdot127$} & {\tiny $-\,-\,+$} & & & {\tiny \href{https://www.lmfdb.org/Genus2Curve/Q/762/a/3048/1}{$y^2+(x^2+x+1)y=x^6-x^5+x^4-x^3-x$}} \\
{\tiny $763=7\cdot109$} & {\tiny $-\,-$} & & & {\tiny \href{https://www.lmfdb.org/Genus2Curve/Q/763/a/763/1}{$y^2+(x^2+1)y=x^5+2x^4-2x^2$}} \\
{\tiny $768=2^8\cdot3$} & {\tiny $-\,-$} & & & {\tiny \href{https://www.lmfdb.org/Genus2Curve/Q/768/a/4608/1}{$y^2+(x^3+x^2+x+1)y=-x^3-x^2-x-1$}} \\
{\tiny $797=797$} & {\tiny $+$} & & & {\tiny \href{https://www.lmfdb.org/Genus2Curve/Q/797/a/797/1}{$y^2+y=x^5-x^4+x^3$}} \\
{\tiny $807=3\cdot269$} & {\tiny $-\,-$} & & & {\tiny \href{https://www.lmfdb.org/Genus2Curve/Q/807/a/2421/1}{$y^2+(x+1)y=-2x^6-x^5+2x^4+x^3-x^2-x$}} \\
{\tiny $816=2^4\cdot3\cdot17$} & {\tiny $+\,-\,-$} & & {\tiny \checkmark*}& {\tiny \href{https://www.lmfdb.org/Genus2Curve/Q/816/a/13872/1}{$y^2+(x^2+1)y=x^5+4x^4+3x^3+4x^2+2x$}} \\
{\tiny $826=2\cdot7\cdot59$} & {\tiny $+\,+\,+$} & & & {\tiny \href{https://www.lmfdb.org/Genus2Curve/Q/826/a/11564/1}{$y^2+(x^2+x)y=x^5+x^4+3x^3-4x^2-4x+3$}} \\
{\tiny $830=2\cdot5\cdot83$} & {\tiny $-\,-\,+$} & & & {\tiny \href{https://www.lmfdb.org/Genus2Curve/Q/830/a/6640/1}{$y^2+(x^2+x+1)y=x^6+x^5-x^4-x^2-x$}} \\
{\tiny $832=2^6\cdot13$} & {\tiny $+\,+$} & & & {\tiny \href{https://www.lmfdb.org/Genus2Curve/Q/832/a/832/1}{$y^2+(x+1)y=-x^6-2x^5+x^4+2x^3-x^2-x$}} \\
{\tiny $834=2\cdot3\cdot139$} & {\tiny $-\,+\,-$} & & & {\tiny \href{https://www.lmfdb.org/Genus2Curve/Q/834/a/1668/1}{$y^2+(x^3+1)y=-x^3-x^2-x-1$}} \\
{\tiny $847=7\cdot11^2$} & {\tiny $+\,+$} & {\tiny \checkmark} & & {\tiny \href{https://www.lmfdb.org/Genus2Curve/Q/847/c/9317/1}{$y^2+(x+1)y=-2x^6+x^5-x^3+x^2-x$}} \\
{\tiny $856=2^3\cdot107$} & {\tiny $-\,-$} & & {\tiny \checkmark*}& {\tiny \href{https://www.lmfdb.org/Genus2Curve/Q/856/a/1712/1}{$y^2+(x^2+1)y=-x^5+x^3-x^2$}} \\
{\tiny $862=2\cdot431$} & {\tiny $+\,+$} & & & {\tiny \href{https://www.lmfdb.org/Genus2Curve/Q/862/b/862/1}{$y^2+(x+1)y=-x^5-2x^4+x^3+2x^2-2x$}} \\
{\tiny $862=2\cdot431$} & {\tiny $-\,-$} & & & {\tiny \href{https://www.lmfdb.org/Genus2Curve/Q/862/a/6896/1}{$y^2+(x^2+x)y=-x^5+2x^4+x^3-2x^2-x$}} \\
{\tiny $886=2\cdot443$} & {\tiny $-\,-$} & & & {\tiny \href{https://www.lmfdb.org/Genus2Curve/Q/886/a/3544/1}{$y^2+(x^2+1)y=x^6+x^5-x^2$}} \\
{\tiny $893=19\cdot47$} & {\tiny $-\,+$} & & {\tiny \checkmark*}& {\tiny \href{https://www.lmfdb.org/Genus2Curve/Q/893/a/893/1}{$y^2+(x^3+x+1)y=-x^4-x^3-x^2-x$}} \\
{\tiny $893=19\cdot47$} & {\tiny $-\,-$} & & & {\tiny $y^2+(x^3+x+1)y=x^6+10x^5+7x^4+127x^3-49x^2+422x-324$} \\
{\tiny $901=17\cdot53$} & {\tiny $-\,-$} & & & {\tiny $y^2+(x^2+x+1)y=133x^6+294x^5+124x^4-25x^3+15x^2-25x-2$} \\
{\tiny $903=3\cdot7\cdot43$} & {\tiny $+\,+\,+$} & & & {\tiny $y^2+x^2y=x^5+8x^4+10x^3-34x^2-9x$} \\
{\tiny $909=3^2\cdot101$} & {\tiny $-\,-$} & & {\tiny \checkmark*}& {\tiny \href{https://www.lmfdb.org/Genus2Curve/Q/909/a/909/1}{$y^2+(x^2+1)y=x^5+x^4-x^2$}} \\
{\tiny $924=2^2\cdot3\cdot7\cdot11$} & {\tiny $-\,+\,-\,+$} & & & {\tiny $y^2+(x^3+x^2+x+1)y=-x^6+x^5+2x^4-3x^3-11x^2-4x+12$} \\
{\tiny $925=5^2\cdot37$} & {\tiny $-\,-$} & {\tiny \checkmark} & {\tiny \checkmark\phantom{*}}& {\tiny \href{https://www.lmfdb.org/Genus2Curve/Q/925/a/925/1}{$y^2+(x+1)y=x^5+2x^4+x^3-x^2-x$}} \\
{\tiny $932=2^2\cdot233$} & {\tiny $-\,+$} & & {\tiny \checkmark*}& {\tiny \href{https://www.lmfdb.org/Genus2Curve/Q/932/a/3728/1}{$y^2+(x^3+x^2+x+1)y=-x^5-x^2-x$}} \\
{\tiny $953=953$} & {\tiny $-$} & {\tiny \checkmark} & & {\tiny \href{https://www.lmfdb.org/Genus2Curve/Q/953/a/953/1}{$y^2+(x^3+x+1)y=x^3+x^2$}} \\
{\tiny $954=2\cdot3^2\cdot53$} & {\tiny $+\,-\,-$} & & {\tiny \checkmark\phantom{*}}& {\tiny $y^2+(x^2+x+1)y=-2x^6-6x^5-x^4-x^3+3x^2-2x$} \\
{\tiny $954=2\cdot3^2\cdot53$} & {\tiny $-\,-\,+$} & & {\tiny \checkmark\phantom{*}}& {\tiny $y^2+(x^2+x+1)y=-5x^6-3x^5-x^4+2x^3-2x$} \\
{\tiny $966=2\cdot3\cdot7\cdot23$} & {\tiny $-\,-\,-\,-$} & & & {\tiny \href{https://www.lmfdb.org/Genus2Curve/Q/966/a/834624/1}{$y^2+(x^2+x)y=x^6-x^5+x^4+x^3-x^2+x$}} \\
{\tiny $970=2\cdot5\cdot97$} & {\tiny $-\,-\,+$} & & & {\tiny \href{https://www.lmfdb.org/Genus2Curve/Q/970/a/1940/1}{$y^2+(x+1)y=-x^5+x^4-x^3+x^2-x$}} \\
{\tiny $970=2\cdot5\cdot97$} & {\tiny $-\,-\,+$} & & & {\tiny $y^2+x^2y=x^6-3x^5+3x^3+3x^2+x$} \\
{\tiny $971=971$} & {\tiny $-$} & {\tiny \checkmark} & {\tiny \checkmark\phantom{*}}& {\tiny \href{https://www.lmfdb.org/Genus2Curve/Q/971/a/971/1}{$y^2+(x^3+x^2+x+1)y=-2x^5-x^4+2x^3-2x^2-x$}} \\
{\tiny $975=3\cdot5^2\cdot13$} & {\tiny $-\,-\,+$} & & & {\tiny \href{https://www.lmfdb.org/Genus2Curve/Q/975/a/63375/1}{$y^2+(x^3+1)y=-x^6+x^5+2x^4+x^3-x$}} \\
{\tiny $976=2^4\cdot61$} & {\tiny $-\,-$} & & {\tiny \checkmark*}& {\tiny \href{https://www.lmfdb.org/Genus2Curve/Q/976/a/999424/1}{$y^2+(x+1)y=x^6+2x^5-2x^3-x^2-x$}} \\
{\tiny $988=2^2\cdot13\cdot19$} & {\tiny $-\,-\,+$} & & & {\tiny $y^2+y=16x^5+8x^4+13x^3+x^2+3x+1$} \\
{\tiny $997=997$} & {\tiny $+$} & {\tiny \checkmark} & & {\tiny \href{https://www.lmfdb.org/Genus2Curve/Q/997/a/997/2}{$y^2+(x+1)y=-x^5+x^4-x$}} \\
{\tiny $997=997$} & {\tiny $-$} & & {\tiny \checkmark*}& {\tiny \href{https://www.lmfdb.org/Genus2Curve/Q/997/b/997/1}{$y^2+y=x^5-2x^4+2x^3-x^2$}} \\
{\tiny $1012=2^2\cdot11\cdot23$} & {\tiny $+\,-\,-$} & & & {\tiny $y^2+(x^2+x+1)y=x^5+7x^4+13x^3+6x+1$} \\
{\tiny $1012=2^2\cdot11\cdot23$} & {\tiny $-\,-\,+$} & & {\tiny \checkmark*}& {\tiny \href{https://www.lmfdb.org/Genus2Curve/Q/1012/a/4048/1}{$y^2+(x^3+1)y=x^5+x^4+x^3+x^2$}} \\
{\tiny $1026=2\cdot3^3\cdot19$} & {\tiny $+\,+\,+$} & & {\tiny \checkmark*}& {\tiny $y^2+(x^3+1)y=-x^6+x^3-9x^2-9x-10$} \\
{\tiny $1038=2\cdot3\cdot173$} & {\tiny $+\,+\,+$} & & & {\tiny \href{https://www.lmfdb.org/Genus2Curve/Q/1038/a/1038/2}{$y^2+(x^3+1)y=x^6-x^5+2x^4-x^3+x^2$}} \\
{\tiny $1042=2\cdot521$} & {\tiny $+\,+$} & & & {\tiny \href{https://www.lmfdb.org/Genus2Curve/Q/1042/a/1042/1}{$y^2+(x^2+1)y=2x^6-2x^5-x^4+x^3-x^2$}} \\
{\tiny $1047=3\cdot349$} & {\tiny $-\,-$} & & & {\tiny \href{https://www.lmfdb.org/Genus2Curve/Q/1047/a/3141/1}{$y^2+(x^2+1)y=x^5$}} \\
{\tiny $1051=1051$} & {\tiny $+$} & {\tiny \checkmark} & & {\tiny \href{https://www.lmfdb.org/Genus2Curve/Q/1051/b/1051/1}{$y^2+(x+1)y=x^5-x^4-x$}} \\
{\tiny $1051=1051$} & {\tiny $-$} & & {\tiny \checkmark*}& {\tiny \href{https://www.lmfdb.org/Genus2Curve/Q/1051/a/1051/1}{$y^2+y=-x^5-x^4+x^2+x$}} \\
{\tiny $1055=5\cdot211$} & {\tiny $-\,-$} & & & {\tiny \href{https://www.lmfdb.org/Genus2Curve/Q/1055/a/1055/1}{$y^2+(x^3+1)y=-x^6+x^5+x^4-x^3-x^2$}} \\
{\tiny $1062=2\cdot3^2\cdot59$} & {\tiny $+\,+\,-$} & & & {\tiny \href{https://www.lmfdb.org/Genus2Curve/Q/1062/a/6372/1}{$y^2+(x^3+1)y=x^5+x^4-x^3-x^2-x$}} \\
{\tiny $1069=1069$} & {\tiny $+$} & {\tiny \checkmark} & & {\tiny \href{https://www.lmfdb.org/Genus2Curve/Q/1069/a/1069/1}{$y^2+(x^2+x+1)y=x^5+x^3$}} \\
{\tiny $1070=2\cdot5\cdot107$} & {\tiny $+\,-\,+$} & & {\tiny \checkmark*}& {\tiny \href{https://www.lmfdb.org/Genus2Curve/Q/1070/a/2140/1}{$y^2+(x^3+1)y=x^3-x$}} \\
{\tiny $1077=3\cdot359$} & {\tiny $+\,+$} & & & {\tiny \href{https://www.lmfdb.org/Genus2Curve/Q/1077/b/1077/1}{$y^2+(x^3+x^2+x+1)y=-x^5-x^4-x^2-2x-1$}} \\
{\tiny $1077=3\cdot359$} & {\tiny $+\,+$} & & & {\tiny $y^2=11x^6+8x^5+7x^4-8x^3-3x^2-2x+2$} \\
{\tiny $1077=3\cdot359$} & {\tiny $+\,-$} & & & {\tiny \href{https://www.lmfdb.org/Genus2Curve/Q/1077/a/1077/2}{$y^2+(x^2+x+1)y=x^6-2x^5+2x^4-2x^3-x$}} \\
{\tiny $1091=1091$} & {\tiny $-$} & & & {\tiny \href{https://www.lmfdb.org/Genus2Curve/Q/1091/a/1091/1}{$y^2+(x^2+x+1)y=-x^5+x^3-x^2-x$}} \\
{\tiny $1094=2\cdot547$} & {\tiny $+\,-$} & & {\tiny \checkmark*}& {\tiny \href{https://www.lmfdb.org/Genus2Curve/Q/1094/a/2188/1}{$y^2+(x^3+1)y=x^4-x^3-x^2$}} \\
{\tiny $1104=2^4\cdot3\cdot23$} & {\tiny $-\,+\,-$} & & & {\tiny $y^2=2x^5-8x^4-4x^3+8x^2-6x$} \\
{\tiny $1104=2^4\cdot3\cdot23$} & {\tiny $-\,-\,+$} & & {\tiny \checkmark*}& {\tiny \href{https://www.lmfdb.org/Genus2Curve/Q/1104/a/17664/1}{$y^2=-x^5-2x^4-4x^3-4x^2-3x-1$}} \\
{\tiny $1104=2^4\cdot3\cdot23$} & {\tiny $-\,-\,+$} & & & {\tiny $y^2=2x^5+8x^4-4x^3-8x^2-6x$} \\
{\tiny $1109=1109$} & {\tiny $+$} & {\tiny \checkmark} & & {\tiny \href{https://www.lmfdb.org/Genus2Curve/Q/1109/b/1109/1}{$y^2+(x^3+x^2+x+1)y=-x^6-x^5+x^4-x^3-x^2-x$}} \\
{\tiny $1109=1109$} & {\tiny $+$} & & & {\tiny \href{https://www.lmfdb.org/Genus2Curve/Q/1109/c/1109/1}{$y^2+(x+1)y=-x^6-x^5+x^4+x^3-x^2-x$}} \\
{\tiny $1109=1109$} & {\tiny $+$} & & & {\tiny $y^2+y=-2x^6-3x^5-3x^4+2x^3+9x^2+17x+8$} \\
{\tiny $1116=2^2\cdot3^2\cdot31$} & {\tiny $-\,+\,-$} & & {\tiny \checkmark\phantom{*}}& {\tiny \href{https://www.lmfdb.org/Genus2Curve/Q/1116/a/214272/1}{$y^2+(x^3+1)y=x^4+2x^3+x^2-x$}} \\
{\tiny $1122=2\cdot3\cdot11\cdot17$} & {\tiny $+\,-\,-\,+$} & & & {\tiny \href{https://www.lmfdb.org/Genus2Curve/Q/1122/b/2244/1}{$y^2+(x^2+x)y=x^5+4x^4+x^3-4x^2-x+1$}} \\
{\tiny $1123=1123$} & {\tiny $+$} & & & {\tiny \href{https://www.lmfdb.org/Genus2Curve/Q/1123/a/1123/1}{$y^2+(x^2+1)y=x^5-x^4-x^2$}} \\
{\tiny $1127=7^2\cdot23$} & {\tiny $-\,+$} & & & {\tiny \href{https://www.lmfdb.org/Genus2Curve/Q/1127/a/1127/1}{$y^2+(x^3+x+1)y=-x^4+x^3-x^2-x$}} \\
{\tiny $1136=2^4\cdot71$} & {\tiny $+\,+$} & & & {\tiny \href{https://www.lmfdb.org/Genus2Curve/Q/1136/a/9088/1}{$y^2+(x^2+1)y=x^6+x^5+2x^4+x^3+x^2$}} \\
{\tiny $1137=3\cdot379$} & {\tiny $-\,-$} & & & {\tiny \href{https://www.lmfdb.org/Genus2Curve/Q/1137/a/1137/1}{$y^2+(x^2+x+1)y=x^5+x^4+x^3$}} \\
{\tiny $1142=2\cdot571$} & {\tiny $-\,-$} & & & {\tiny \href{https://www.lmfdb.org/Genus2Curve/Q/1142/a/2284/1}{$y^2+(x+1)y=-2x^6+x^5+x^4+x^3-x^2-x$}} \\
{\tiny $1142=2\cdot571$} & {\tiny $-\,-$} & & & {\tiny \href{https://www.lmfdb.org/Genus2Curve/Q/1142/b/9136/1}{$y^2+(x^2+1)y=x^6+3x^5+2x^4+x^3+2x^2+x-1$}} \\
{\tiny $1145=5\cdot229$} & {\tiny $-\,+$} & & & {\tiny \href{https://www.lmfdb.org/Genus2Curve/Q/1145/a/1145/1}{$y^2+(x^2+x+1)y=-x^5+x^4+x^3-2x^2-x$}} \\
{\tiny $1146=2\cdot3\cdot191$} & {\tiny $-\,-\,+$} & & & {\tiny \href{https://www.lmfdb.org/Genus2Curve/Q/1146/a/2292/1}{$y^2+(x+1)y=-x^5-2x^4-3x^3-3x^2-2x-1$}} \\
{\tiny $1147=31\cdot37$} & {\tiny $+\,+$} & {\tiny \checkmark} & & {\tiny \href{https://www.lmfdb.org/Genus2Curve/Q/1147/a/35557/1}{$y^2+(x^2+1)y=-x^5+3x^4+5x^3-7x^2-11x-4$}} \\
{\tiny $1148=2^2\cdot7\cdot41$} & {\tiny $+\,-\,-$} & & & {\tiny \href{https://www.lmfdb.org/Genus2Curve/Q/1148/a/47068/1}{$y^2+(x^2+x+1)y=-x^5+2x^4+4x^3-2x$}} \\
{\tiny $1164=2^2\cdot3\cdot97$} & {\tiny $+\,-\,-$} & & & {\tiny \href{https://www.lmfdb.org/Genus2Curve/Q/1164/a/1164/1}{$y^2+(x^3+1)y=-x^6+x^4-x^3-x^2$}} \\
{\tiny $1164=2^2\cdot3\cdot97$} & {\tiny $-\,-\,+$} & & {\tiny \checkmark*}& {\tiny \href{https://www.lmfdb.org/Genus2Curve/Q/1164/b/670464/1}{$y^2+(x^2+x+1)y=-2x^5-2x^4-2x^3-x^2-x$}} \\
{\tiny $1168=2^4\cdot73$} & {\tiny $-\,-$} & & & {\tiny $y^2+(x^3+x^2+x+1)y=-x^4-3x^2-2x-2$} \\
{\tiny $1176=2^3\cdot3\cdot7^2$} & {\tiny $+\,-\,-$} & & {\tiny \checkmark*}& {\tiny $y^2+(x+1)y=14x^5-21x^3-2x^2-4x-9$} \\
{\tiny $1180=2^2\cdot5\cdot59$} & {\tiny $-\,-\,+$} & & & {\tiny \href{https://www.lmfdb.org/Genus2Curve/Q/1180/a/18880/1}{$y^2+(x^2+x+1)y=2x^5+4x^4-3x^2-x$}} \\
{\tiny $1184=2^5\cdot37$} & {\tiny $+\,+$} & & & {\tiny \href{https://www.lmfdb.org/Genus2Curve/Q/1184/a/2368/1}{$y^2+(x^3+x^2+x+1)y=-x^6-x^5-x^2-x$}} \\
{\tiny $1192=2^3\cdot149$} & {\tiny $+\,+$} & & & {\tiny \href{https://www.lmfdb.org/Genus2Curve/Q/1192/a/19072/1}{$y^2+(x^2+1)y=x^6-x^5-2x^4+x^3$}} \\
{\tiny $1197=3^2\cdot7\cdot19$} & {\tiny $+\,+\,+$} & & {\tiny \checkmark*}& {\tiny \href{https://www.lmfdb.org/Genus2Curve/Q/1197/a/10773/1}{$y^2+(x+1)y=2x^6+x^5-x^4+x^3-x$}} \\
{\tiny $1198=2\cdot599$} & {\tiny $+\,-$} & & & {\tiny \href{https://www.lmfdb.org/Genus2Curve/Q/1198/a/2396/1}{$y^2+(x^3+1)y=-x$}} \\
{\tiny $1205=5\cdot241$} & {\tiny $+\,-$} & {\tiny \checkmark} & & {\tiny \href{https://www.lmfdb.org/Genus2Curve/Q/1205/a/1205/1}{$y^2+(x^3+x^2+x+1)y=-2x^5+2x^4-2x^3-x^2-x$}} \\
{\tiny $1206=2\cdot3^2\cdot67$} & {\tiny $-\,-\,+$} & & {\tiny \checkmark*}& {\tiny $y^2+(x+1)y=-3x^5+4x^4+2x^3-2x^2-x$} \\
{\tiny $1206=2\cdot3^2\cdot67$} & {\tiny $-\,-\,+$} & & {\tiny \checkmark*}& {\tiny $y^2+(x+1)y=-3x^5-9x^4-6x^3-4x^2-5x-1$} \\
{\tiny $1207=17\cdot71$} & {\tiny $-\,+$} & {\tiny \checkmark} & & {\tiny \href{https://www.lmfdb.org/Genus2Curve/Q/1207/a/1207/1}{$y^2+(x^2+x+1)y=x^5-x^4-x^3-x$}} \\
{\tiny $1210=2\cdot5\cdot11^2$} & {\tiny $+\,-\,-$} & & {\tiny \checkmark*}& {\tiny $y^2+(x^2+1)y=11x^6+33x^5+41x^4+44x^3-61x^2+22x-3$} \\
{\tiny $1216=2^6\cdot19$} & {\tiny $-\,-$} & & & {\tiny \href{https://www.lmfdb.org/Genus2Curve/Q/1216/a/1216/1}{$y^2+(x+1)y=-x^6+x^4+x^3-x^2-x$}} \\
{\tiny $1225=5^2\cdot7^2$} & {\tiny $-\,-$} & & & {\tiny $y^2+(x+1)y=14x^6+35x^5+28x^4-14x^3-30x^2-25x-9$} \\
{\tiny $1230=2\cdot3\cdot5\cdot41$} & {\tiny $+\,-\,+\,-$} & & & {\tiny $y^2+(x^2+x)y=-8x^5+29x^4-2x^3-42x^2-3x$} \\
{\tiny $1231=1231$} & {\tiny $+$} & {\tiny \checkmark} & & {\tiny \href{https://www.lmfdb.org/Genus2Curve/Q/1231/a/1231/1}{$y^2+(x^2+x+1)y=-x^6-2x^5+x^4-2x^3+2x^2-2x$}} \\
{\tiny $1239=3\cdot7\cdot59$} & {\tiny $+\,+\,+$} & & & {\tiny \href{https://www.lmfdb.org/Genus2Curve/Q/1239/a/8673/1}{$y^2+(x^3+1)y=x^5+x^4-x^3-x^2-1$}} \\
{\tiny $1253=7\cdot179$} & {\tiny $+\,-$} & & & {\tiny \href{https://www.lmfdb.org/Genus2Curve/Q/1253/b/1253/1}{$y^2+(x^3+x+1)y=x^4-x^3+x^2-x$}} \\
{\tiny $1253=7\cdot179$} & {\tiny $-\,-$} & & & {\tiny $y^2+(x^3+x+1)y=-x^6-x^5-7x^4-10x^3-16x^2-11x-6$} \\
{\tiny $1254=2\cdot3\cdot11\cdot19$} & {\tiny $+\,+\,+\,+$} & & & {\tiny $y^2+(x^2+x)y=-x^5+9x^4-18x^3-23x^2-3x$} \\
{\tiny $1258=2\cdot17\cdot37$} & {\tiny $-\,-\,+$} & & & {\tiny \href{https://www.lmfdb.org/Genus2Curve/Q/1258/a/21386/1}{$y^2+x^2y=-x^6-5x^5-4x^4+5x^3+4x^2-x$}} \\
{\tiny $1264=2^4\cdot79$} & {\tiny $-\,-$} & & & {\tiny $y^2=-x^6+2x^5+7x^4+4x^3-12x^2-16x-4$} \\
{\tiny $1269=3^3\cdot47$} & {\tiny $+\,+$} & & {\tiny \checkmark\phantom{*}}& {\tiny \href{https://www.lmfdb.org/Genus2Curve/Q/1269/b/102789/2}{$y^2+x^2y=x^5+x^4-x^2+x$}} \\
{\tiny $1269=3^3\cdot47$} & {\tiny $+\,-$} & & & {\tiny \href{https://www.lmfdb.org/Genus2Curve/Q/1269/a/1269/1}{$y^2+(x^3+x^2+x+1)y=x^5+x^4$}} \\
{\tiny $1269=3^3\cdot47$} & {\tiny $-\,-$} & & {\tiny \checkmark\phantom{*}}& {\tiny $y^2+x^2y=3x^5-4x^4+3x^2+3x$} \\
{\tiny $1270=2\cdot5\cdot127$} & {\tiny $+\,-\,-$} & & & {\tiny \href{https://www.lmfdb.org/Genus2Curve/Q/1270/a/1270/1}{$y^2+(x^2+x+1)y=-x^6-3x^5-2x^4+2x^3+x^2-2x$}} \\
{\tiny $1272=2^3\cdot3\cdot53$} & {\tiny $-\,+\,-$} & & & {\tiny \href{https://www.lmfdb.org/Genus2Curve/Q/1272/a/122112/1}{$y^2+(x^2+1)y=3x^5+4x^4+2x^3-x^2-x$}} \\
{\tiny $1280=2^8\cdot5$} & {\tiny $-\,-$} & & & {\tiny \href{https://www.lmfdb.org/Genus2Curve/Q/1280/a/12800/1}{$y^2+(x^3+x^2+x+1)y=x^5+2x^4+x^3+x^2-1$}} \\
{\tiny $1284=2^2\cdot3\cdot107$} & {\tiny $+\,-\,-$} & & & {\tiny \href{https://www.lmfdb.org/Genus2Curve/Q/1284/a/5136/1}{$y^2+(x^2+x+1)y=x^5-2x^3+2x^2-2x$}} \\
{\tiny $1285=5\cdot257$} & {\tiny $+\,+$} & {\tiny \checkmark} & & {\tiny \href{https://www.lmfdb.org/Genus2Curve/Q/1285/a/1285/1}{$y^2+(x^3+x^2+x+1)y=x^6-3x^5+x^3-2x^2-x$}} \\
{\tiny $1290=2\cdot3\cdot5\cdot43$} & {\tiny $-\,-\,+\,+$} & & & {\tiny $y^2+(x^2+1)y=-2x^5+8x^4+35x^3-21x^2+8x-1$} \\
{\tiny $1299=3\cdot433$} & {\tiny $-\,-$} & & & {\tiny $y^2=2x^6-2x^5+x^4+3x^2-1$} \\
{\tiny $1309=7\cdot11\cdot17$} & {\tiny $-\,+\,-$} & {\tiny \checkmark} & & {\tiny \href{https://www.lmfdb.org/Genus2Curve/Q/1309/a/9163/1}{$y^2+(x^2+1)y=-x^6+2x^5-3x^4+x^3+4x^2+2x$}} \\
{\tiny $1311=3\cdot19\cdot23$} & {\tiny $+\,+\,+$} & & & {\tiny $y^2+(x^2+1)y=-x^6+2x^5-x^4+5x^3-5x^2-7$} \\
{\tiny $1311=3\cdot19\cdot23$} & {\tiny $-\,-\,+$} & & & {\tiny \href{https://www.lmfdb.org/Genus2Curve/Q/1311/a/814131/1}{$y^2+x^2y=x^5+4x^4+5x^3+5x^2+x$}} \\
{\tiny $1312=2^5\cdot41$} & {\tiny $+\,+$} & & & {\tiny \href{https://www.lmfdb.org/Genus2Curve/Q/1312/b/10496/1}{$y^2+(x+1)y=x^6+x^4-x^3+x^2-x$}} \\
{\tiny $1312=2^5\cdot41$} & {\tiny $+\,-$} & & & {\tiny \href{https://www.lmfdb.org/Genus2Curve/Q/1312/a/2624/1}{$y^2+(x+1)y=x^6-2x^5+3x^4-2x^3+x^2-x$}} \\
{\tiny $1312=2^5\cdot41$} & {\tiny $-\,-$} & & & {\tiny \href{https://www.lmfdb.org/Genus2Curve/Q/1312/c/671744/1}{$y^2+(x^2+1)y=x^6+3x^5+4x^4+4x^3+3x^2+x$}} \\
{\tiny $1314=2\cdot3^2\cdot73$} & {\tiny $+\,-\,-$} & & & {\tiny $y^2+(x^2+x)y=9x^5+17x^4+2x^3-7x^2-x$} \\
{\tiny $1327=1327$} & {\tiny $-$} & {\tiny \checkmark} & & {\tiny \href{https://www.lmfdb.org/Genus2Curve/Q/1327/a/1327/1}{$y^2+(x^2+x+1)y=-x^5+2x^4-2x^3-x$}} \\
{\tiny $1328=2^4\cdot83$} & {\tiny $+\,+$} & & & {\tiny \href{https://www.lmfdb.org/Genus2Curve/Q/1328/a/1328/1}{$y^2+x^2y=-x^5-3x^4+9x^3-5x^2+4x-5$}} \\
{\tiny $1333=31\cdot43$} & {\tiny $+\,+$} & & & {\tiny \href{https://www.lmfdb.org/Genus2Curve/Q/1333/a/41323/1}{$y^2+(x^2+1)y=-x^5+2x^3+3x^2-2x$}} \\
{\tiny $1335=3\cdot5\cdot89$} & {\tiny $-\,+\,+$} & & & {\tiny $y^2+(x^2+x+1)y=-x^5-2x^4+x^3+5x^2-3x$} \\
{\tiny $1338=2\cdot3\cdot223$} & {\tiny $+\,+\,+$} & & & {\tiny \href{https://www.lmfdb.org/Genus2Curve/Q/1338/b/72252/1}{$y^2+(x^2+x)y=x^5+7x^4+4x^3-12x^2-6x+5$}} \\
{\tiny $1338=2\cdot3\cdot223$} & {\tiny $+\,+\,-$} & & & {\tiny \href{https://www.lmfdb.org/Genus2Curve/Q/1338/a/2676/1}{$y^2+(x^2+x+1)y=x^6-x^5+2x^4-2x^3+x^2-x$}} \\
{\tiny $1343=17\cdot79$} & {\tiny $+\,+$} & & & {\tiny $y^2+(x^3+x+1)y=-22x^6-81x^5+31x^4+154x^3-79x^2-50x-172$} \\
{\tiny $1343=17\cdot79$} & {\tiny $+\,-$} & & & {\tiny \href{https://www.lmfdb.org/Genus2Curve/Q/1343/b/1343/1}{$y^2+(x^3+x+1)y=-3x^4-2x^3+2x^2-2x$}} \\
{\tiny $1343=17\cdot79$} & {\tiny $-\,+$} & {\tiny \checkmark} & & {\tiny \href{https://www.lmfdb.org/Genus2Curve/Q/1343/a/1343/1}{$y^2+(x^3+x+1)y=x^5+x^4+x^3-x$}} \\
{\tiny $1345=5\cdot269$} & {\tiny $-\,-$} & & & {\tiny \href{https://www.lmfdb.org/Genus2Curve/Q/1345/a/6725/1}{$y^2+(x^2+1)y=x^5+x^3-x$}} \\
{\tiny $1352=2^3\cdot13^2$} & {\tiny $-\,-$} & & & {\tiny $y^2=-2x^5+9x^4-6x^3-7x^2-2x$} \\
{\tiny $1360=2^4\cdot5\cdot17$} & {\tiny $-\,-\,+$} & & & {\tiny $y^2=x^6+2x^3-2x-1$} \\
{\tiny $1376=2^5\cdot43$} & {\tiny $+\,+$} & & & {\tiny \href{https://www.lmfdb.org/Genus2Curve/Q/1376/b/176128/1}{$y^2+y=4x^5+4x^4+x^3+2x^2$}} \\
{\tiny $1376=2^5\cdot43$} & {\tiny $-\,-$} & & & {\tiny \href{https://www.lmfdb.org/Genus2Curve/Q/1376/a/2752/1}{$y^2+y=2x^5+3x^4-2x^2$}} \\
{\tiny $1377=3^4\cdot17$} & {\tiny $+\,+$} & & & {\tiny \href{https://www.lmfdb.org/Genus2Curve/Q/1377/a/37179/1}{$y^2+(x^2+x+1)y=x^5+5x^4-2x^3-5x^2-2x+2$}} \\
{\tiny $1383=3\cdot461$} & {\tiny $-\,+$} & & & {\tiny \href{https://www.lmfdb.org/Genus2Curve/Q/1383/a/4149/1}{$y^2+y=x^5+x^4$}} \\
{\tiny $1385=5\cdot277$} & {\tiny $+\,-$} & & & {\tiny \href{https://www.lmfdb.org/Genus2Curve/Q/1385/a/6925/1}{$y^2+y=x^5-2x^4+x^3-x^2+x$}} \\
{\tiny $1387=19\cdot73$} & {\tiny $+\,+$} & & & {\tiny $y^2+x^2y=x^5+7x^4+7x^3-26x^2-x$} \\
{\tiny $1397=11\cdot127$} & {\tiny $+\,-$} & & & {\tiny \href{https://www.lmfdb.org/Genus2Curve/Q/1397/a/1397/1}{$y^2+y=-x^5+x^3$}} \\
{\tiny $1403=23\cdot61$} & {\tiny $+\,-$} & & & {\tiny \href{https://www.lmfdb.org/Genus2Curve/Q/1403/a/1403/1}{$y^2+y=-x^5+x^4+x^3-x^2$}} \\
{\tiny $1403=23\cdot61$} & {\tiny $-\,-$} & {\tiny \checkmark} & & {\tiny $y^2+y=-x^5+x^4+4x^3-14x^2-3x+1$} \\
{\tiny $1407=3\cdot7\cdot67$} & {\tiny $-\,-\,+$} & & & {\tiny $y^2=x^5-6x^4-13x^3+2x^2-7x$} \\
{\tiny $1408=2^7\cdot11$} & {\tiny $-\,-$} & & & {\tiny \href{https://www.lmfdb.org/Genus2Curve/Q/1408/b/180224/2}{$y^2=x^6-2x^5-x^4+4x^3-2x$}} \\
{\tiny $1408=2^7\cdot11$} & {\tiny $-\,-$} & & & {\tiny \href{https://www.lmfdb.org/Genus2Curve/Q/1408/a/180224/1}{$y^2+(x^3+x^2+x+1)y=-x^5+x^4-x^3+4x+1$}} \\
{\tiny $1415=5\cdot283$} & {\tiny $+\,-$} & {\tiny \checkmark} & & {\tiny \href{https://www.lmfdb.org/Genus2Curve/Q/1415/a/1415/1}{$y^2+(x^2+x+1)y=x^5+2x^4-2x^2-x$}} \\
{\tiny $1416=2^3\cdot3\cdot59$} & {\tiny $+\,-\,-$} & & & {\tiny \href{https://www.lmfdb.org/Genus2Curve/Q/1416/b/135936/1}{$y^2+(x+1)y=2x^5-2x^4+2x^2-2x$}} \\
{\tiny $1416=2^3\cdot3\cdot59$} & {\tiny $-\,+\,-$} & & & {\tiny \href{https://www.lmfdb.org/Genus2Curve/Q/1416/a/8496/1}{$y^2+(x^2+1)y=-x^6+x^3-x$}} \\
{\tiny $1424=2^4\cdot89$} & {\tiny $-\,-$} & & & {\tiny $y^2+y=-4x^6-8x^4+2x^3+4x^2-2x$} \\
{\tiny $1445=5\cdot17^2$} & {\tiny $+\,+$} & {\tiny \checkmark} & {\tiny \checkmark\phantom{*}}& {\tiny $y^2+(x^2+x)y=x^5-2x^4+x^3-26x^2-10x-75$} \\
{\tiny $1445=5\cdot17^2$} & {\tiny $-\,+$} & {\tiny \checkmark} & & {\tiny $y^2+(x^2+x+1)y=x^5+2x^4+3x^3-2x^2$} \\
{\tiny $1462=2\cdot17\cdot43$} & {\tiny $+\,-\,+$} & & & {\tiny $y^2+x^2y=-5x^6-35x^5+101x^4+10x^3-55x^2-35x-5$} \\
{\tiny $1462=2\cdot17\cdot43$} & {\tiny $-\,-\,+$} & & & {\tiny \href{https://www.lmfdb.org/Genus2Curve/Q/1462/a/11696/1}{$y^2+(x+1)y=-8x^6-17x^5-4x^4+12x^3+4x^2-3x$}} \\
{\tiny $1463=7\cdot11\cdot19$} & {\tiny $+\,-\,-$} & & & {\tiny $y^2+x^2y=-x^5-2x^4+4x^3+3x^2-7x$} \\
{\tiny $1468=2^2\cdot367$} & {\tiny $+\,-$} & & {\tiny \checkmark*}& {\tiny \href{https://www.lmfdb.org/Genus2Curve/Q/1468/a/2936/1}{$y^2+(x^3+x+1)y=x^5-x^3-x^2-x$}} \\
{\tiny $1468=2^2\cdot367$} & {\tiny $-\,-$} & & & {\tiny \href{https://www.lmfdb.org/Genus2Curve/Q/1468/b/5872/1}{$y^2+(x^2+x+1)y=2x^5-2x^4-x^3-x$}} \\
{\tiny $1468=2^2\cdot367$} & {\tiny $-\,-$} & & & {\tiny $y^2+(x^2+x+1)y=x^6+x^5+x^4-5x^3-3x^2+5x-2$} \\
{\tiny $1469=13\cdot113$} & {\tiny $+\,+$} & {\tiny \checkmark} & & {\tiny $y^2+y=-x^5+3x^4+5x^3-57x^2+13x-1$} \\
{\tiny $1472=2^6\cdot23$} & {\tiny $+\,+$} & & & {\tiny \href{https://www.lmfdb.org/Genus2Curve/Q/1472/a/5888/1}{$y^2=x^5+x^4-x^3-2x^2-x$}} \\
{\tiny $1473=3\cdot491$} & {\tiny $+\,+$} & & & {\tiny \href{https://www.lmfdb.org/Genus2Curve/Q/1473/a/1473/1}{$y^2+(x^2+x+1)y=x^5-x^4-x$}} \\
{\tiny $1476=2^2\cdot3^2\cdot41$} & {\tiny $+\,-\,-$} & & {\tiny \checkmark*}& {\tiny $y^2+(x^3+x+1)y=-x^6+3x^5-5x^4+4x^3-4x^2-5x+5$} \\
{\tiny $1488=2^4\cdot3\cdot31$} & {\tiny $+\,-\,-$} & & & {\tiny \href{https://www.lmfdb.org/Genus2Curve/Q/1488/a/71424/1}{$y^2=x^5-x^3-x^2-x$}} \\
{\tiny $1490=2\cdot5\cdot149$} & {\tiny $+\,+\,-$} & & & {\tiny \href{https://www.lmfdb.org/Genus2Curve/Q/1490/a/1490/1}{$y^2+(x^2+x+1)y=-x^6-x^5+2x^4+x^3-2x^2-x$}} \\
{\tiny $1490=2\cdot5\cdot149$} & {\tiny $+\,-\,-$} & & & {\tiny $y^2+(x^3+1)y=-82x^6-189x^5+36x^4+226x^3+18x^2-36x-22$} \\
{\tiny $1490=2\cdot5\cdot149$} & {\tiny $-\,+\,-$} & & & {\tiny $y^2+(x^2+x+1)y=12x^6+18x^5+2x^4+7x^3-3x^2-5x-1$} \\
{\tiny $1497=3\cdot499$} & {\tiny $+\,-$} & & & {\tiny \href{https://www.lmfdb.org/Genus2Curve/Q/1497/a/1497/1}{$y^2+(x^3+x+1)y=-x^4-2x^3-2x^2-2x-1$}} \\
{\tiny $1497=3\cdot499$} & {\tiny $-\,+$} & & & {\tiny \href{https://www.lmfdb.org/Genus2Curve/Q/1497/b/13473/1}{$y^2+(x^3+x+1)y=2x^5+3x^4-x^3-x^2-x$}} \\
{\tiny $1499=1499$} & {\tiny $-$} & {\tiny \checkmark} & & {\tiny \href{https://www.lmfdb.org/Genus2Curve/Q/1499/a/1499/1}{$y^2+(x^2+x+1)y=-x^5+x^4-x^2-x$}} \\
\hline\end{longtable}
 
\subsubsection{Pryms}
Each of our Prym varieties is associated to a genus $3$ cover $X\to C$ of a genus $1$ curve as in \S\ref{sec:search}.
The genus $3$ curve is given either as a list of coefficients
\[
c_{400},c_{310},c_{301},c_{220},c_{211},c_{202},c_{130},c_{121},c_{112},c_{103},c_{040},c_{031},c_{022},c_{013},c_{004}
\]
describing the smooth plane quartic curve
\[
\sum_{\substack{i,j,k\ge0\\i+j+k=4}}c_{ijk}x^iy^jz^k=0,
\]
or an equation $y^2+h(x)y=f(x)$ describing a hyperelliptic curve.
The degrees of the maps from the genus $3$ curves to the base genus $1$ curves
are given in Table~\ref{tab:notjacobian}.

For $N=1274$ the base curve is the genus $1$ curve $C$ of
\S\ref{sec:1274}, which has no rational points; its Jacobian is the quadratic
twist of
\href{https://www.lmfdb.org/EllipticCurve/Q/49a3/}{\texttt{49a3}} by $33$, of conductor
$3^2\cdot7^2\cdot11^2$. In this case the isogeny class of
conductor $1274$ is the quadratic twist of the Prym by $33$.

\begin{longtable}{lcccll}
$N$ & $(\epsilon_p)$ & mod.\ & unc.\ & genus $3$ curve & base\\ \hline
{\tiny $550=2\cdot5^2\cdot11$} & {\tiny $+\,+\,+$} & & {\tiny \checkmark*} & {\tiny $0, 0, 1, 1, 0, 0, 1, -1, 0, -2, 0, 0, -1, 0, -1$} & {\tiny \href{https://www.lmfdb.org/EllipticCurve/Q/11a3/}{\texttt{11a3}}} \\
{\tiny $561=3\cdot11\cdot17$} & {\tiny $-\,+\,-$} & & {\tiny \checkmark*} & {\tiny $0, 0, 1, 0, 1, 1, -1, 1, 0, 1, 0, 0, -1, 1, 0$} & {\tiny \href{https://www.lmfdb.org/EllipticCurve/Q/11a3/}{\texttt{11a3}}} \\
{\tiny $665=5\cdot7\cdot19$} & {\tiny $+\,+\,+$} & & & {\tiny $0, 0, 1, 0, 0, 2, 0, 0, 0, 0, 1, 2, 2, 1, -1$} & {\tiny \href{https://www.lmfdb.org/EllipticCurve/Q/35a3/}{\texttt{35a3}}} \\
{\tiny $702=2\cdot3^3\cdot13$} & {\tiny $-\,+\,-$} & & & {\tiny $0, 0, 1, 1, 2, -1, 2, -1, 0, -1, 0, 0, 0, -1, 0$} & {\tiny \href{https://www.lmfdb.org/EllipticCurve/Q/27a3/}{\texttt{27a3}}} \\
{\tiny $737=11\cdot67$} & {\tiny $-\,-$} & & & {\tiny $0, 0, 1, 1, 0, 0, 1, 0, 0, -2, 1, -2, 0, 0, 1$} & {\tiny \href{https://www.lmfdb.org/EllipticCurve/Q/335a1/}{\texttt{335a1}}} \\
{\tiny $945=3^3\cdot5\cdot7$} & {\tiny $-\,-\,+$} & & & {\tiny $y^2+(x^2+1)y=5x^7+4x^6-2x^5+x^4+2x^3-x^2$} & {\tiny \href{https://www.lmfdb.org/EllipticCurve/Q/15a3/}{\texttt{15a3}}} \\
{\tiny $969=3\cdot17\cdot19$} & {\tiny $-\,+\,-$} & & & {\tiny $y^2+(x^3+x)y=3x^8-14x^7-20x^6-6x^5+4x^4+8x^3-x^2-x$} & {\tiny \href{https://www.lmfdb.org/EllipticCurve/Q/19a1/}{\texttt{19a1}}} \\
{\tiny $1026=2\cdot3^3\cdot19$} & {\tiny $-\,-\,+$} & & & {\tiny $0, 0, 1, 1, 1, 1, 0, 1, 1, 1, 0, 1, 1, 1, 0$} & {\tiny \href{https://www.lmfdb.org/EllipticCurve/Q/27a3/}{\texttt{27a3}}} \\
{\tiny $1210=2\cdot5\cdot11^2$} & {\tiny $+\,+\,+$} & & & {\tiny $1, 3, -5, 3, 2, -6, 1, 1, 1, -1, 0, 2, -2, 2, -1$} & {\tiny \href{https://www.lmfdb.org/EllipticCurve/Q/550a1/}{\texttt{550a1}}} \\
{\tiny $1274=2\cdot7^2\cdot13$} & {\tiny $-\,-\,+$} & & & {\tiny $44, -22, 11, -65, -47, 38, 13, -65, -90, -6, 23, -18, -102, -36, 15$} & {\tiny \href{https://www.lmfdb.org/EllipticCurve/Q/49a3/}{\texttt{49a3}}$\times\bigl(\frac{33}{\cdot}\bigr)$} \\
{\tiny $1298=2\cdot11\cdot59$} & {\tiny $-\,+\,-$} & & & {\tiny $0, 0, 1, 0, 2, 0, 1, 2, -1, 0, 0, 0, 1, 2, 0$} & {\tiny \href{https://www.lmfdb.org/EllipticCurve/Q/11a3/}{\texttt{11a3}}} \\
{\tiny $1397=11\cdot127$} & {\tiny $-\,+$} & & & {\tiny $4, 0, 4, 1, 4, -2, -1, 3, 3, 1, 0, -1, 1, 0, 0$} & {\tiny \href{https://www.lmfdb.org/EllipticCurve/Q/11a1/}{\texttt{11a1}}} \\
{\tiny $1456=2^4\cdot7\cdot13$} & {\tiny $-\,-\,+$} & & & {\tiny $y^2+(x+1)y=2x^7-x^6-2x^4$} & {\tiny \href{https://www.lmfdb.org/EllipticCurve/Q/14a4/}{\texttt{14a4}}} \\\hline
\end{longtable}
 
\bibliographystyle{amsplain}
\providecommand{\bysame}{\leavevmode\hbox to3em{\hrulefill}\thinspace}
\providecommand{\MR}{\relax\ifhmode\unskip\space\fi MR }
\providecommand{\MRhref}[2]{\href{http://www.ams.org/mathscinet-getitem?mr=#1}{#2}
}
\providecommand{\href}[2]{#2}

\end{document}